\documentclass[11pt]{article}

\usepackage[a4paper,margin=1in]{geometry}
\usepackage[T1]{fontenc}
\usepackage{lmodern}
\usepackage{amsmath,amssymb}
\usepackage{booktabs}
\usepackage{array}
\usepackage{graphicx}
\usepackage{float}
\usepackage{subcaption}
\usepackage[ruled,vlined]{algorithm2e}
\usepackage{multirow}
\usepackage{url}
\usepackage{tikz}
\usetikzlibrary{arrows.meta,decorations.markings}
\tikzset{stream/.style={thick,postaction={decorate},
  decoration={markings,mark=at position 0.55 with {\arrow[scale=1.1]{Stealth}}}}}
\usepackage{pgfplots}
\pgfplotsset{compat=1.18}
\usepackage[numbers,sort]{natbib}
\usepackage{authblk}
\usepackage{hyperref}
\hypersetup{colorlinks=true,allcolors=blue,breaklinks=true}
\usepackage{xcolor}
\usepackage{xurl}
\usepackage{placeins}

\newtheorem{proposition}{Proposition}

\newcommand{\samethanks}[1][\value{footnote}]{\footnotemark[#1]}

\date{\normalsize (Accepted for publication in \emph{Chaos: An Interdisciplinary Journal of Nonlinear Science})}

\title{Institutional Interventions and the Evolutionary Dynamics of University–Enterprise Collaboration: An Asymmetric Coordination Game Analysis}

\author[1,2]{Toan Thang Nguyen}
\author[3,4]{The Anh Han\thanks{Corresponding authors: The Anh Han (\texttt{T.Han@tees.ac.uk}), Doanh Nguyen Ngoc (\texttt{doanhnn@vinuni.edu.vn}).}}
\author[5]{Manh Hong Duong}
\author[2,6]{Viet Long Bui}
\author[1,2]{Quang Nguyen Thanh}
\author[1,2]{Truong Nguyen Huu}
\author[2,7]{Doanh Nguyen Ngoc\samethanks}

\affil[1]{Faculty of Mathematics and Informatics, Hanoi University of Science and Technology, Hanoi, Vietnam}
\affil[2]{Center for Environmental Intelligence, VinUniversity, Hanoi, Vietnam}
\affil[3]{School of Computing, Engineering and Digital Technologies, Teesside University, Middlesbrough, UK}
\affil[4]{Center for Digital Innovation, Teesside University, Middlesbrough, UK}
\affil[5]{School of Mathematics, University of Birmingham, Birmingham, UK}
\affil[6]{Hanoi Medical University, Hanoi, Vietnam}
\affil[7]{College of Engineering and Computer Science, VinUniversity, Hanoi, Vietnam}

\begin{document}

\maketitle
\begingroup\renewcommand{\thefootnote}{}\footnotetext{The following article has been accepted by \emph{Chaos: An Interdisciplinary Journal of Nonlinear Science}. After it is published, it will be found at \url{https://pubs.aip.org/aip/cha}. Copyright 2026 Author(s). This article is distributed under a Creative Commons Attribution-NonCommercial-NoDerivs 4.0 International (CC BY-NC-ND) License.}\endgroup

\begin{abstract}
University–enterprise collaboration may fail to emerge even when it would benefit both parties: organisations bear the cost of searching for partners whether or not their approaches are reciprocated. We develop an evolutionary coordination model with two asymmetric populations to examine how public project funding and partner-matching support shape both collaboration incentives and the costs of initiating collaboration. We show that these interventions address distinct barriers. Funding sustains collaboration at higher levels of project risk, while matching support removes the cost of unanswered approaches and broadens the range of initial conditions from which collaboration can emerge. Comparing funding schemes at equal expected public expenditure, we find that advance funding is advantageous over success-contingent funding only when organisations must borrow to finance projects. We then extend the analysis to finite populations subject to stochastic imitation. In this setting, collaboration without full matching support persists in the long run only below a risk threshold lower than the deterministic critical risk, and escape from mutual abstention can take exponentially longer as population size increases unless matching support substantially reduces search costs. When its operating cost is sufficiently low, combining matching support with funding can sustain collaboration at lower public cost than funding alone. However, funding may also sustain collaboration that reduces social welfare, so more collaboration does not by itself mean higher welfare. These results show why evaluating collaboration policy requires considering not only project payoffs, but also search costs, coordination, and stochastic persistence.
\end{abstract}

\medskip
\noindent\textbf{Keywords:}
asymmetric coordination game, evolutionary game theory, incentives, replicator dynamics, triple helix,
stochastic finite populations.

\bigskip
\newpage

\noindent \textbf{University–enterprise collaborations can create valuable innovations, yet they often fail to begin because each side risks investing effort without a willing partner. This study develops an evolutionary game model to examine how public funding and collaboration-matching support affect both the emergence and persistence of these partnerships. By combining population dynamics with a stochastic analysis of finite populations, it shows that the two interventions work through different mechanisms: funding changes the incentives to collaborate, while matching support reduces the costs of unsuccessful searches and can help participants escape mutual inaction. The analysis also identifies conditions under which combining the interventions can sustain collaboration at lower public cost than funding alone—and cautions that privately attractive collaborations need not improve overall welfare. These results extend the analysis of collaboration policy beyond project payoffs to include coordination, search, and the long-run dynamics of participation.}

\section{Introduction}
\label{sec:intro}

Research collaboration between universities and enterprises is widely promoted as a mechanism of innovation policy \citep{etzkowitz2000,perkmann2021academic}, yet it can be difficult to initiate and sustain \citep{ankrah2015,rybnicek2019what}. A central obstacle is that collaboration requires coordination between universities and firms, which face distinct costs, incentives and opportunity costs \citep{tartari2012crossing,hall2001barriers}. Academics may divert staff time from publication, while firms commit technical staff and risk slowing their own development \citep{perkmann2013,banal2015double}. Trust can reduce contracting costs, but it cannot eliminate project risk \citep{bruneel2010}. Moreover, searching for a partner, negotiating terms and preparing a proposal all require effort before a joint project exists, even if the other side declines \citep{bodas2013finding,mindruta2013value,kim2013collaborative}. An organisation that remains with business as usual avoids these costs, whereas one that initiates contact bears the cost of an unanswered approach \citep{han2013}. These features make university–enterprise collaboration an \textit{asymmetric coordination problem} rather than simply a question of whether a project offers positive returns \citep{cooper1999coordination}. Each side must decide whether to participate while anticipating the decision of a partner with different payoffs and costs. Thus, even mutually beneficial collaboration may not begin if each side waits for the other \citep{harsanyi1988,ogbo2022}. Mutual abstention can consequently persist alongside mutual collaboration, so equilibrium selection becomes central to the policy problem \citep{kandori1993,young1993}. Much of the policy literature asks whether support makes collaboration more attractive \citep{su2021,hou2023,zhang2024}. This perspective also asks how policy can address the asymmetric costs of coordination and shift outcomes from abstention to collaboration \citep{hottenrott2014international}.

Policy can address different sources of the asymmetric coordination problem. Funding raises the return to a completed project, whereas matching services and standard agreements lower the cost of seeking a partner even when the approach is not reciprocated \citep{siegel2003commercial}. Intermediary organisations, such as technology transfer offices, provide such matching services \citep{howells2006intermediation,villani2017how}. These services rarely remove the whole cost of a failed search, so their value relative to funding must be judged at partial levels of support. The effect of funding also depends on how it is paid \citep{kremer2020}. Advance payment can ease financing constraints for organisations that cannot readily borrow against research, whereas payment on success requires them to finance the project until it delivers \citep{hall2010}. This effect is especially relevant for young and small organisations, which face high costs of external finance and have little collateral \citep{hall2002financing}. For the same committed amount, however, a research contract paid in advance costs the funder more in expectation than a prize paid only on success \citep{wright1983}. This expected cost matters for the assessment of public support, which may replace private activity that would have occurred anyway \citep{david2000,zuniga2014assessing}. A comparison of payment timing must therefore hold the expected expenditure fixed and represent the cost of borrowing explicitly. Studies of research contracts often take participation as given and focus on effort \citep{aghion1994management}, whereas we hold the probability of success fixed and let participation evolve.

Existing evolutionary models of collaboration among universities, enterprises and the state ask whether incentives make cooperation attractive and stable \citep{su2021,hou2023,zhang2024,hua2024coevolutionary,wang2019}. Yet the asymmetric coordination problem also concerns how collaboration begins, because an organisation may bear a search cost without knowing whether its potential partner will reciprocate. These models do not include the cost of an unanswered approach and rely on replicator dynamics \citep{jia2024,tu2025}. In finite populations, organisations may imitate with errors, so the outcome that persists can differ from the one predicted by stability alone due to stochastic factors \citep{nowak2004,traulsen2006,pacheco2026revenue}. Accounting for asymmetric participation incentives and the risk of failed coordination is therefore important for assessing whether collaboration can be stable and also whether it can emerge and persist. Bistability, dependence on the initial state and the difference between stability and long run selection are, however, well known features of coordination games \citep{kandori1993,young1993,ellison1993}. The open question is how mechanisms that act on different payoffs of such a game compare when they cost the state the same \citep{chen2015first,gois2019reward}.

Here, we analyse an evolutionary game between populations of universities and enterprises under alternative institutional  mechanisms \citep{sigmund2010,han2022}. The model captures the asymmetric coordination problem by allowing universities and enterprises to differ in their search costs and project returns, consistent with empirical evidence \citep{deste2007university,laursen2004searching}. We analyse the game using replicator dynamics for two populations \citep{taylor1979evolutionarily,hofbauer1998evolutionary,cressman2014,bashir2026co} and stochastic dynamics in finite populations \citep{traulsen2005coevolutionary,pacheco2026revenue}. We ask two questions. First, under what conditions is mutual collaboration stable, and how do funding and policy support change these conditions \citep{selten1980,hofbauer2003evolutionary}? We also examine whether the timing of funding matters at a fixed expected cost to the state, and whether state support raises social welfare \citep{wright1983,han2024evolutionary}. Second, how do finite population size and imitation errors affect the emergence of collaboration, and which combination of mechanisms secures it at the lowest public expenditure \citep{nowak2004,traulsen2006}?

Our main contributions are as follows. First, as in other coordination games \citep{cooper1999coordination}, mutual abstention and mutual collaboration can both be stable, and the initial shares of cooperators decide between them. Building on models of institutional incentives \citep{sun2021,duong2023}, we show that funding and policy support act on different terms of the payoff advantage of cooperation. Unlike earlier comparisons of research contracts and prizes \citep{wright1983}, we show that payment timing is neutral at a fixed expected expenditure unless the parties face financing costs.
Second, in finite populations in which organisations imitate with errors \citep{pacheco2026revenue,nowak2004}, collaboration {between parties with the same payoffs} persists in the long run only when it is risk dominant \citep{harsanyi1988,kandori1993}. {When the parties differ, we show that this condition also depends on how often organisations explore.} We derive the smallest level of policy support that makes it so, which lies well below full support. Populations also remain in abstention for a time that grows exponentially with their size unless support removes much of the search cost \citep{ellison1993}. Combined with the funding needed for stability, support then secures long run collaboration at a lower expenditure than funding alone when its operating cost is low \citep{chen2015first}.

\section{Model and Methods}
\label{sec:methods}

This section presents the model and the equations that describe its evolution. Section~\ref{sec:model} defines the payoffs and the two mechanisms of state support, and Section~\ref{sec:replicator} gives the replicator dynamics. Section~\ref{sec:special} defines the five scenarios. Section~\ref{sec:results-top} analyses these dynamics, and Section~\ref{sec:finite} introduces and analyses the stochastic dynamics in finite populations. The derivations and the numerical details are given in the supplementary material.

\subsection{Collaboration model for universities and enterprises}
\label{sec:model}

We model collaboration as an evolutionary game between two well-mixed populations, universities ($U$) and enterprises ($E$). The state is not a player. It acts as an external promoter that changes the payoffs of both populations \citep{sigmund2010,vasconcelos2013,wang2019,sun2021,fang2020incentive}. Each scenario of state support is a special case of one general payoff matrix (Section~\ref{sec:special}).

Each member of a population decides whether to seek collaboration, which we call cooperation ($C$), or to keep to business as usual, which we call defection ($D$). Collaboration forms only when both sides choose $C$. If only one side seeks collaboration, no match forms. If neither side seeks it, both keep the benefit of business as usual. The value of seeking collaboration therefore depends on whether a willing partner is present, which makes the game one of coordination.

Payoffs are defined per interaction. The parameters $b_U$ and $b_E$ are the benefits of business as usual. An organisation that seeks collaboration without meeting a willing partner pays a search cost, $c_U$ for a university and $c_E$ for an enterprise. When a collaboration forms, the two parties pay the full collaboration costs $c_U'\ge c_U$ and $c_E'\ge c_E$. These costs also cover negotiating and running the project. A successful project multiplies the benefits $b_U$ and $b_E$ by the factors $r_U$ and $r_E$. A project fails with probability $P_r$.

The collaboration cost is paid before the project delivers its return. A party that cannot cover this cost from its own funds borrows the missing amount. We write $\eta_U$ and $\eta_E$ for the financing cost per unit borrowed over the duration of a project. This cost is high for organisations with little collateral or with limited access to credit, such as young and small firms \citep{hall2002financing,hall2010}. When $\eta_X=0$, party $X$ finances the project at no extra cost.

The state intervenes through two mechanisms. The first is funding, a transfer of total size $\theta\ge0$ per collaboration. The enterprise receives the share $\alpha$ and the university the share $1-\alpha$. A fraction $\sigma$ of the fund is paid in advance and is therefore guaranteed. The remaining fraction $1-\sigma$ is paid only if the project succeeds. Since $\sigma+(1-P_r)(1-\sigma)=1-P_r(1-\sigma)$, the expected public expenditure on a formed collaboration is
\begin{equation}
  E=\theta\big[1-P_r(1-\sigma)\big].
  \label{eq:expenditure}
\end{equation}
We write $q$ for the share of a given party ($q=\alpha$ for an enterprise and $q=1-\alpha$ for a university). The expected transfers to the enterprise and to the university are then
\begin{equation}
  \Phi_E=\alpha E,
  \qquad
  \Phi_U=(1-\alpha)E.
  \label{eq:Phi}
\end{equation}
The advance part $\sigma q\theta$ of the transfer to a party arrives before the project starts. It therefore reduces the amount that the party must borrow, and we assume that it does not exceed the collaboration cost ($\sigma q\theta\le c'$). The expected payoff of party $X\in\{U,E\}$ in a formed collaboration is
\begin{equation}
  \Pi_X=(1-P_r)\,r_X b_X+\Phi_X-c_X'-\eta_X\big(c_X'-\sigma q_X\theta\big),
  \label{eq:Pi}
\end{equation}
Funding thus raises the payoff of a formed collaboration in two ways. It adds the expected transfer, and its advance part also saves financing cost when borrowing is costly. Section~\ref{sec:res-funding-design} separates these two effects by comparing funding policies with the same expected public expenditure.

The second mechanism is policy support for partner matching. Its level $s\in[0,1]$ is the share of the search cost of a lone cooperator that the state removes{, so that a lone cooperator receives $b-(1-s)c$}. Full support ($s=1$) removes the whole search cost, and no support ($s=0$) leaves it in place. {We take policy support to lower the real cost of search. For example, a shared database of expertise shows an organisation early whether a suitable partner is looking for collaboration, so that less effort is lost on an approach that finds none. Running such support costs the state $m$ per unit of support level in every interaction. Where no such infrastructure exists, the state can instead reimburse the removed part $sc$ of every unanswered approach. Both forms give the same payoffs and therefore the same dynamics. They differ only in their cost, which Section~\ref{sec:res-design} compares.} Policy support leaves the cost $c'$ of a formed collaboration unchanged. The two mechanisms therefore differ in the payoff they change. Funding changes the payoff of a matched pair, and policy support changes the payoff of a lone cooperator. A form of support that also lowered $c'$ would act partly as funding does.

\begin{table}[!htb]
\centering
\begin{tabular}{c c c}
\toprule
 & Enterprise: $C$ & Enterprise: $D$ \\
\midrule
University: $C$
&
$\big(\Pi_U,\; \Pi_E\big)$
&
$\big(b_U-(1-s)c_U,\; b_E\big)$
\\
University: $D$
&
$\big(b_U,\; b_E-(1-s)c_E\big)$
&
$\big(b_U,\; b_E\big)$
\\
\bottomrule
\end{tabular}
\caption{Payoff matrix of the collaboration game between universities and enterprises. The first entry in each cell is the payoff of the university, and the second is that of the enterprise.}
\label{tab:payoff}
\end{table}

Table~\ref{tab:payoff} gives the resulting payoffs, which already include the transfer and the support of the state. When both sides cooperate, a collaboration forms and the project succeeds with probability $1-P_r$. The university then receives the expected return $(1-P_r)r_Ub_U$ and the expected transfer $\Phi_U$. It pays $c_U'$ and the financing cost of the part of $c_U'$ that the advance does not cover, so its expected payoff is $\Pi_U$ in \eqref{eq:Pi}. The enterprise likewise receives $\Pi_E$. When only the university cooperates, no collaboration forms. The enterprise keeps $b_E$, whereas the university receives $b_U-(1-s)c_U$. The case in which only the enterprise cooperates is symmetric. When neither side cooperates, both keep the benefits of business as usual. This outcome carries no participation risk for either side. It may still be socially undesirable when a successful collaboration would give higher joint payoffs. Table~\ref{tab:parameters} lists the parameters of the model.

\begin{table}[!htb]
  \centering
  \caption{Parameters of the model ($U$ for university, $E$ for enterprise).}
  \label{tab:parameters}
  \footnotesize
  \begin{tabular}{c p{11.5cm}}
    \toprule
    Symbol & Meaning \\
    \midrule
    $b_U,\,b_E$   & benefits of business as usual (no collaboration) \\
    $c_U,\,c_E$   & search costs, borne by a lone cooperator \\
    $c_U',\,c_E'$ & full costs of a formed collaboration, at least as large as the search costs \\
    $r_U,\,r_E$   & multiplication factors of a successful collaboration \\
    $P_r$         & probability that a joint project fails, in which case both parties lose the return \\
    $\eta_U,\,\eta_E$ & financing costs per unit of the collaboration cost that a party borrows \\
    \midrule
    \midrule
    $\theta$      & total funding committed by the state per collaboration \\
    $\alpha$      & share of the fund received by the enterprise; the university receives $1-\alpha$ \\
    $\sigma$      & fraction of the fund paid in advance and therefore guaranteed \\
    $s$           & level of policy support, the expected share of the search cost of a lone cooperator that the state removes \\
    $m$           & operating cost of policy support per unit of support level and per interaction \\
    \midrule
    $Z_U,\,Z_E$   & numbers of universities and enterprises in the finite populations \\
    $\beta$       & intensity of selection in imitation \\
    $\mu$         & probability of a random change of strategy (exploration) \\
    \bottomrule
  \end{tabular}
\end{table}

\subsection{Replicator dynamics}
\label{sec:replicator}

We describe how the shares of the two strategies change with the replicator dynamics for two populations \citep{taylor1979evolutionarily,bauer2019stabilization,alalawi2026trust}. Let $x,y\in[0,1]$ be the fractions of universities and enterprises that play $C$. A university meets a cooperative enterprise with probability $y$. The fitness of a university that plays $C$ and of one that plays $D$ are therefore
\begin{align}
  f_U^{C}(y) &= y\,\Pi_U+(1-y)\big[b_U-(1-s)c_U\big],
    \label{eq:fUC}\\
  f_U^{D}(y) &= b_U.
    \label{eq:fUD}
\end{align}
The fitness of an enterprise that plays $C$ and of one that plays $D$ are likewise
\begin{align}
  f_E^{C}(x) &= x\,\Pi_E+(1-x)\big[b_E-(1-s)c_E\big],
    \label{eq:fEC}\\
  f_E^{D}(x) &= b_E.
    \label{eq:fED}
\end{align}
The share of cooperators in each population changes according to the payoff advantage of cooperation over defection,
\begin{align}
  \dot{x} &= x(1-x)\,\big[f_U^{C}(y)-f_U^{D}(y)\big], \label{eq:repU}\\
  \dot{y} &= y(1-y)\,\big[f_E^{C}(x)-f_E^{D}(x)\big]. \label{eq:repE}
\end{align}

Subtracting \eqref{eq:fUD} from \eqref{eq:fUC} gives the payoff advantage of a cooperative university,
\begin{equation}
  f_U^{C}(y)-f_U^{D}(y)
   = y\,\big(\Pi_U-b_U\big)-(1-y)(1-s)c_U .
  \label{eq:gapU}
\end{equation}
The first bracket in \eqref{eq:gapU} is the gain of a university in a formed collaboration over business as usual. It consists of the expected return and the transfer, minus the collaboration cost, its financing cost and the benefit of business as usual given up. The second term is the part of the search cost that a university loses when no partner is available and that policy support does not remove. Cooperation is therefore advantageous for a university when the expected gain exceeds the expected loss. For an enterprise,
\begin{equation}
  f_E^{C}(x)-f_E^{D}(x)
   = x\,\big(\Pi_E-b_E\big)-(1-x)(1-s)c_E .
  \label{eq:gapE}
\end{equation}
Inserting \eqref{eq:gapU} and \eqref{eq:gapE} into \eqref{eq:repU} and \eqref{eq:repE} gives the replicator system
\begin{align}
  \dot{x} &= x(1-x)\Big\{y\big(\Pi_U-b_U\big)-(1-y)(1-s)c_U\Big\}, \label{eq:Fx}\\
  \dot{y} &= y(1-y)\Big\{x\big(\Pi_E-b_E\big)-(1-x)(1-s)c_E\Big\}. \label{eq:Hy}
\end{align}
The dynamics are thus set by two quantities for each population: the gain of a formed collaboration over business as usual and the loss of a lone cooperator. Funding acts on the first quantity and policy support on the second. Each scenario of Section~\ref{sec:special} changes one or both of them.

\subsection{Model variants for different state support mechanisms}
\label{sec:special}
\label{sec:state}

Table~\ref{tab:cases} lists five reference scenarios, in which each mechanism is either absent or used in full. The last two columns of the table are the two terms of \eqref{eq:gapU}. Section~\ref{sec:res-partial} then lets the level of policy support vary between these extremes.

In the baseline scenario (I), the state uses neither mechanism. With $\theta=0$ there is no transfer, and with $s=0$ a lone cooperator pays the search cost. The payoff matrix then reduces to the baseline game (supplementary material, Table~\ref{tab:pure}), which serves as the reference for the other scenarios. Under full policy support only (II), no transfer is paid, and a lone cooperator loses nothing. Under funding only ($\theta>0$ and $s=0$), the state raises the payoff of a formed collaboration, whereas an unmatched cooperator still pays its search cost. The guaranteed fraction then separates two funding policies with different timing. Ex ante funding (III, $\sigma=1$) is paid in full whether or not the project succeeds. Ex post funding (IV, $\sigma=0$) is paid only on success, so for the same committed amount its expected value falls with the failure risk. Finally, the mixed intervention (V) combines a positive transfer with full policy support. The parameter values used in each figure are given in its caption and collected in Section~\ref{app:numbers} of the supplementary material. Section~\ref{sec:results-top} derives the equilibria of these scenarios and compares them.

\begin{table}[!htb]
  \centering
  \caption{The five reference scenarios, labelled I to V. The last two columns are the gain of a formed collaboration over business as usual and the search cost lost by a lone cooperator, the two terms of \eqref{eq:gapU}. Under ex ante funding, a party receives $\theta q$ in advance and saves the financing cost $\eta\theta q$. Under ex post funding, it receives $\theta q$ only on success.}
  \label{tab:cases}
  \footnotesize
  \setlength{\tabcolsep}{4pt}
  \begin{tabular}{clccc}
    \toprule
     & Scenario & State mechanisms & \shortstack{Gain of a formed\\collaboration} & \shortstack{Loss of a lone\\cooperator} \\
    \midrule
    I   & No state (baseline)   & $\theta=0,\ s=0$            & $(1-P_r)rb-b-(1+\eta)c'$        & $c$ \\
    II  & Policy support only   & $\theta=0,\ s=1$            & $(1-P_r)rb-b-(1+\eta)c'$        & $0$ \\
    III & Funding only, ex ante & $\theta>0,\ s=0,\ \sigma=1$ & $(1-P_r)rb-b-(1+\eta)c'+(1+\eta)\theta q$   & $c$ \\
    IV  & Funding only, ex post & $\theta>0,\ s=0,\ \sigma=0$ & $(1-P_r)rb-b-(1+\eta)c'+(1-P_r)\theta q$   & $c$ \\
    V   & Mixed intervention    & $\theta>0,\ s=1,\ \sigma=1$ & $(1-P_r)rb-b-(1+\eta)c'+(1+\eta)\theta q$   & $0$ \\
    \bottomrule
  \end{tabular}
\end{table}

\section{Equilibrium and stability analysis in replicator dynamics}
\label{sec:results-top}

This section uses replicator dynamics to examine how project risk and asymmetries between universities and enterprises shape collaboration, and how state support can influence its emergence and welfare consequences. It then compares the support mechanisms, including when the fund is paid and how it is split.
\subsection{Equilibria, stability and critical risk}
\label{sec:equilibria}
\label{sec:analysis}
\label{subsec:intstab}

We first derive the equilibria of the replicator dynamics and the conditions for their stability. Because of the factors $x(1-x)$ and $y(1-y)$ in \eqref{eq:Fx} and \eqref{eq:Hy}, the four vertices $(0,0)$, $(1,0)$, $(0,1)$ and $(1,1)$ are equilibria for every choice of parameters. At $(1,1)$, every university meets a cooperative enterprise. By \eqref{eq:gapU}, a university then keeps cooperating exactly when the gain of a formed collaboration is positive, and the same holds for enterprises. Mutual collaboration is therefore stable exactly when
\begin{equation}
  \Pi_X \;>\; b_X, \qquad X\in\{U,E\}.
  \label{eq:intcond-prim}
\end{equation}
At $(0,0)$, no partner is available and a lone cooperator loses the part of its search cost that is not removed. Mutual abstention is therefore stable whenever this part is positive. For $s<1$ and positive search costs, the two terms of \eqref{eq:gapU} and \eqref{eq:gapE} balance at the interior point
\begin{equation}
  x^\ast=\frac{(1-s)c_E}{\Pi_E-b_E+(1-s)c_E},\qquad
  y^\ast=\frac{(1-s)c_U}{\Pi_U-b_U+(1-s)c_U}.
  \label{eq:interior}
\end{equation}
This point lies in the unit square if and only if \eqref{eq:intcond-prim} holds for both sides. The level $y^\ast$ is the share of cooperative enterprises at which a university is indifferent between seeking a partner and keeping to business as usual. Below this share, the expected gain from a match does not cover the expected loss of an unanswered approach. Symmetrically, $x^\ast$ is the share of cooperative universities that an enterprise requires. This share depends on the search cost relative to the gain of a formed collaboration rather than on either quantity alone. It falls to zero as the level of policy support approaches one.

We classify the equilibria with the Jacobian and, where linearisation is inconclusive, with the nonlinear dynamics (supplementary material, Section~\ref{app:deterministic}). For every level of policy support below one and with positive search costs, $(0,0)$ is a stable equilibrium. The vertex $(1,1)$ is a stable equilibrium exactly when \eqref{eq:intcond-prim} holds for both sides, the vertices $(1,0)$ and $(0,1)$ never attract, and the interior point is a saddle. The system is then bistable. The stable manifold of the saddle, which we call the \emph{separatrix}, divides the square into the basins of mutual abstention and mutual collaboration. If \eqref{eq:intcond-prim} fails for either side, mutual abstention is the only attractor. Under full policy support ($s=1$), the axes $x=0$ and $y=0$ become lines of equilibria. Every interior trajectory then converges to $(1,1)$ whenever \eqref{eq:intcond-prim} holds for both sides (supplementary material, Section~\ref{subsec:degenerate}). Between these extremes, the basin of mutual collaboration grows with the level of policy support (supplementary material, Proposition~\ref{prop:graded}).

\paragraph{Critical risk.} When the two sides have the same parameter values, we drop the subscript $X$. A higher project risk lowers the expected return $(1-P_r)rb$ and the part of the transfer paid only on success, whereas $b$, $c'$ and the financing cost do not depend on $P_r$. The \emph{critical risk} of a scenario is the risk below which $(1,1)$ is asymptotically stable, that is, the risk at which the two sides of \eqref{eq:intcond-prim} are equal. Inserting \eqref{eq:expenditure}, \eqref{eq:Phi} and \eqref{eq:Pi} gives
\begin{equation}
  P_r=\frac{rb-b-(1+\eta)c'+\theta q(1+\eta\sigma)}{rb+\theta q(1-\sigma)}
  \label{eq:threshold-generic}
\end{equation}
when this value lies in $[0,1]$ (supplementary material, Section~\ref{app:critical}). When the parties differ, each has its own value, and the smaller one sets the critical risk. The expression holds with and without policy support, since policy support does not enter \eqref{eq:intcond-prim}. We write $P^{\mathrm{base}}$, $P^{\mathrm{pol}}$, $P^{\mathrm{fund}}$ and $P^{\mathrm{mix}}$ for the critical risks without the state, under policy support, under funding and under the mixed intervention (supplementary material, Equation~\eqref{eq:four-thresholds}). Without the state and for two sides with the same parameter values,
\begin{equation}
  P^{\mathrm{base}}=1-\frac{b+(1+\eta)c'}{rb},
  \label{eq:prstar}
\end{equation}
which lies in $(0,1)$ if and only if $rb>b+(1+\eta)c'$.

\paragraph{Social welfare.} To judge whether the collaboration sustained by a mechanism is worth having, we define \emph{social welfare} at a population state $(x,y)$ under random matching \citep{han2024evolutionary}. It is the total expected payoff $T(x,y)$ of the parties minus the expenditure $K(x,y)$ of the state, weighted by a factor $\lambda\ge0$,
\begin{equation}
  W(x,y)=T(x,y)-\lambda\,K(x,y).
  \label{eq:welfare-def}
\end{equation}
Here $\lambda$ is the social cost of a unit of public funds, which exceeds one when raising public money is itself costly. We set the financing costs to zero in the welfare analysis, so that funding is a pure transfer (supplementary material, Section~\ref{app:welfare}). At $\lambda=1$, the transfers then cancel term by term, and
\begin{equation}
  W(x,y)=B+xy\,(G-B)-{(1-s)\big[c_E\,y(1-x)+c_U\,x(1-y)\big]}-ms,
  \label{eq:welfare-closed}
\end{equation}
with $B:=b_E+b_U$ and $G:=(1-P_r)(r_Eb_E+r_Ub_U)-(c_E'+c_U')$. {The third term is the search cost lost on unanswered approaches, which policy support lowers.} The last term is the operating cost of policy support, which is a real cost rather than a transfer. Mutual collaboration yields more welfare than mutual abstention exactly when $G>B$, and we call the risk at which $G=B$ the welfare threshold $P^{W}$. Sections~\ref{sec:res-deterministic} and~\ref{sec:res-q2} use these conditions to answer the first question.

\subsection{Coordination, project risk and asymmetry}
\label{sec:res-deterministic}
\label{sec:res-asym}

\begin{figure}[t]
  \centering
  \includegraphics[width=0.99\textwidth,alt={Four phase portraits over the shares of cooperative universities and enterprises. At the two lower risks, a curve separates a small abstention basin near the origin from a large collaboration basin. At the two higher risks, all interior trajectories lead to mutual abstention.}]{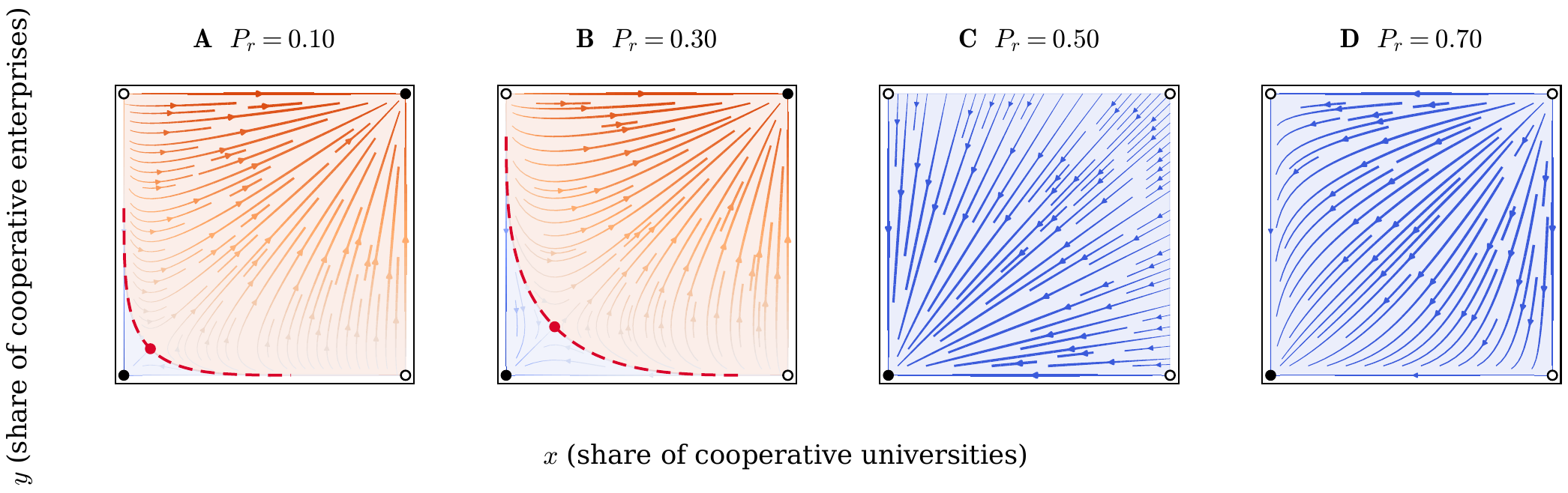}
  \caption{\textbf{Without state support, a higher project risk shrinks the basin of mutual collaboration.} Phase portraits of the baseline scenario ($\theta=0$, $s=0$) at four levels of project risk. Panels A and B show bistability, and in panels C and D every interior trajectory converges to mutual abstention. Orange: basin of $(1,1)$; blue: basin of $(0,0)$; filled black dots: stable equilibria; open dots: unstable equilibria; red dot: interior saddle; red dashed line: separatrix. Parameters: $b=4$, $c=0.5$, $c'=2$ and $r=3$ for both parties.}
  \label{fig:prsweep}
\end{figure}

We show the phase portraits of the game without the state at four levels of project risk in Figure~\ref{fig:prsweep}. We observe that mutual collaboration can be stable without being reached from every initial state. At low risk, mutual collaboration and mutual abstention are both stable. The stable manifold of an interior saddle separates their basins of attraction. Populations that start with too few cooperators therefore converge to abstention, even though a formed collaboration would benefit both parties.

Intuitively, each stable outcome comes from a different part of the payoff. An organisation that seeks collaboration without a cooperative partner pays the search cost, and this cost makes mutual abstention stable. Mutual collaboration is stable when the expected return of a project exceeds the cost of collaboration and the benefit of business as usual given up (Equation~\eqref{eq:intcond-prim}).

Higher project risk lowers the expected return but leaves the search cost unchanged. Each party therefore needs a larger share of cooperative partners before seeking collaboration pays, and the basin of collaboration shrinks (supplementary material, Table~\ref{tab:interior-num}). At the critical risk, which equals one half in Figure~\ref{fig:prsweep}, mutual collaboration loses its stability. Above this risk, every initial state converges to mutual abstention, so collaboration requires intervention. Sections~\ref{sec:res-instruments} and~\ref{sec:res-funding-design} therefore study state support mainly at a risk in this range ($P_r=0.55$).

Figure~\ref{fig:phase} of the supplementary material shows how differences in search costs and project returns affect collaboration. In this example, one party has both a lower search cost and a lower return. We observe that this party needs a larger share of cooperative partners than the other, despite its lower search cost. Its lower cost only partly compensates for its lower return, so the basin of collaboration is smaller than in the symmetric game.

The effect of this difference grows with project risk. Just below the critical risk, far fewer initial states lead to collaboration than at low risk. The party with the lower return also sets the critical risk, which falls in this example. A lower cost of taking part therefore does not make a party more willing to collaborate when its return is also lower. When the search cost of one party is held fixed, the basin shrinks steadily as its return falls, while both outcomes remain stable (supplementary material, Figure~\ref{fig:basin-asym}).

Without the state, the outcome thus depends both on the stability of collaboration and on the initial shares of cooperators. Section~\ref{sec:res-q2} examines how state support changes these conditions.

\subsection{Funding and policy support}
\label{sec:res-q2}

This section compares the five scenarios, then examines the timing and the allocation of the fund, and finally asks whether the collaboration sustained by the state raises social welfare.

\subsubsection{Comparison of the mechanisms}
\label{sec:res-instruments}

\begin{figure}[t]
  \centering
  \includegraphics[width=0.95\textwidth,alt={Eight phase portraits for four scenarios at two risks. At low risk, most or all trajectories lead to mutual collaboration in every scenario. At high risk, only ex ante funding keeps a collaboration basin, which covers a little under half of the square.}]{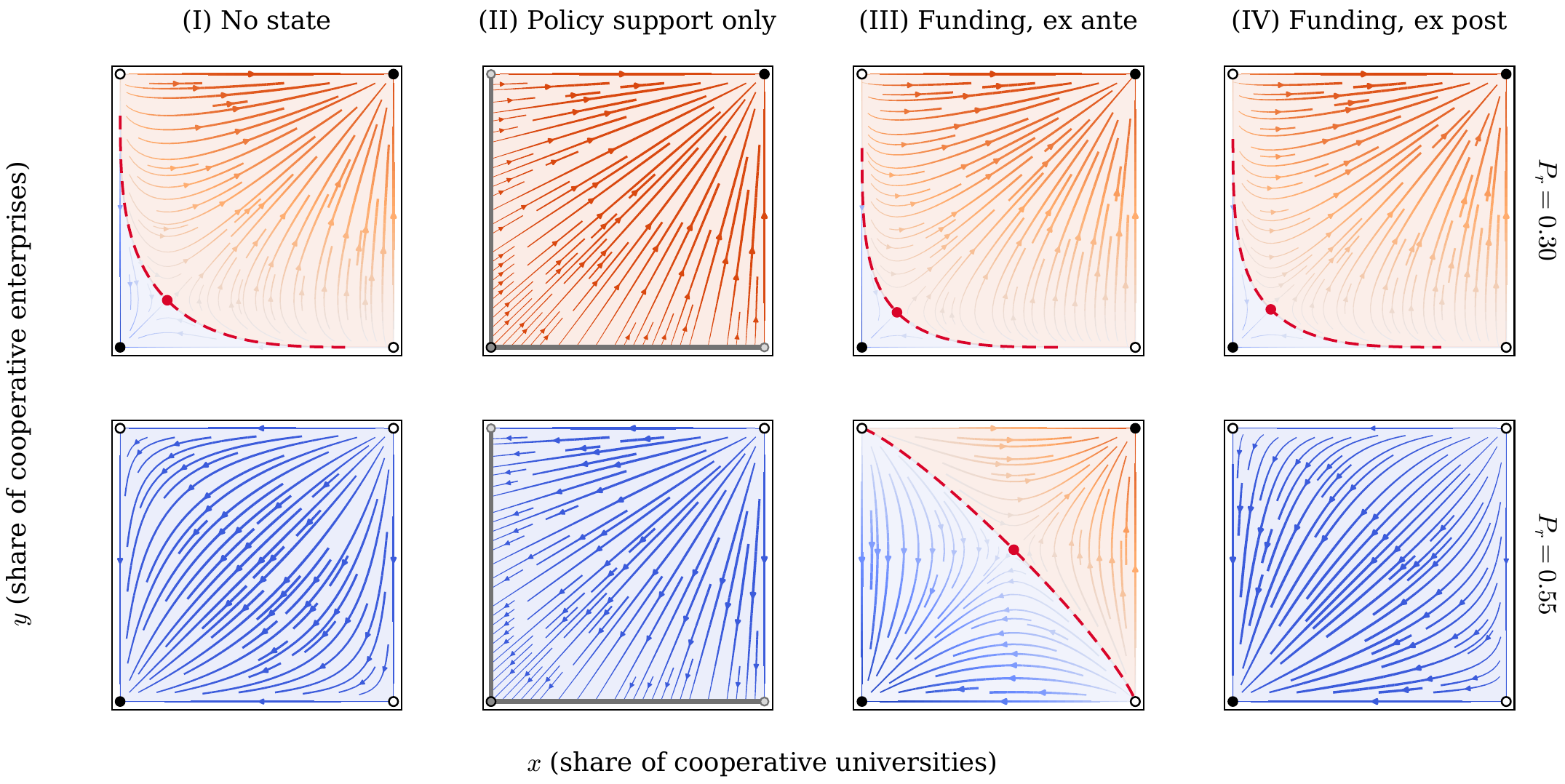}
  \caption{\textbf{At high risk, ex ante funding is the only one of scenarios I to IV that sustains mutual collaboration.} Phase portraits of scenarios I to IV at a low and a high project risk (rows). The high risk lies between the critical risks of ex post and ex ante funding. Orange: basin of $(1,1)$; blue: no persistent formed collaboration. In the panel with policy support at high risk, trajectories approach the axes of equilibria given by Equation~\eqref{eq:policy-negative-limit} of the supplementary material. Grey segments mark these axes, and the other markers follow Figure~\ref{fig:prsweep}. Parameters: $b=4$, $c=0.5$, $c'=2$ and $r=3$ for both parties; $\theta=2$ and $\alpha=0.5$ in the funded scenarios.}
  \label{fig:instruments}
\end{figure}

Figure~\ref{fig:instruments} compares the scenarios of Table~\ref{tab:cases} at a low and at a high project risk, and Figure~\ref{fig:state} of the supplementary material gives the basin area of all five. We observe that at low risk all five scenarios sustain mutual collaboration and differ little in the size of the basin. At the high risk ($P_r=0.55$), however, the outcomes differ strongly. Ex ante funding keeps a basin of a little under half of the initial states, and the mixed intervention brings every interior initial state to collaboration. The remaining scenarios lose collaboration altogether.

The two mechanisms act on different parts of the payoff. Funding raises the payoff of a formed collaboration, so it keeps mutual collaboration stable at higher risk and lowers the share of cooperative partners that each party needs. It leaves the search cost in place, however, so mutual abstention remains stable for any finite fund. Policy support removes this search cost, so every interior initial state converges to mutual collaboration whenever it is stable. Policy support does not raise the payoff of a formed collaboration, so it leaves the critical risk at its baseline level and fails at the high risk (supplementary material, Equation~\eqref{eq:four-thresholds}).

Intuitively, a payment made only on success is worth less as risk rises, so at the high risk only the committed amount paid in advance keeps collaboration stable. The state, however, also spends more in expectation when it pays in advance (supplementary material, Section~\ref{subsec:case-stability}).

These comparisons use full policy support or none, and Sections~\ref{sec:res-partial} and~\ref{sec:res-design} show that the effect of support persists when it is partial and costly. Section~\ref{sec:res-funding-design} asks whether ex ante funding keeps its advantage when the two timings cost the state the same.

\subsubsection{Timing and allocation of funding}
\label{sec:res-funding-design}
\label{subsec:state-num}

\begin{figure}[t]
  \centering
  \includegraphics[width=0.95\linewidth,alt={Two line graphs of critical risk against the guaranteed fraction. At a fixed expected expenditure, the line is flat without financing costs and rises when borrowing is costly. At a fixed committed amount, the lines rise for all three financing costs.}]{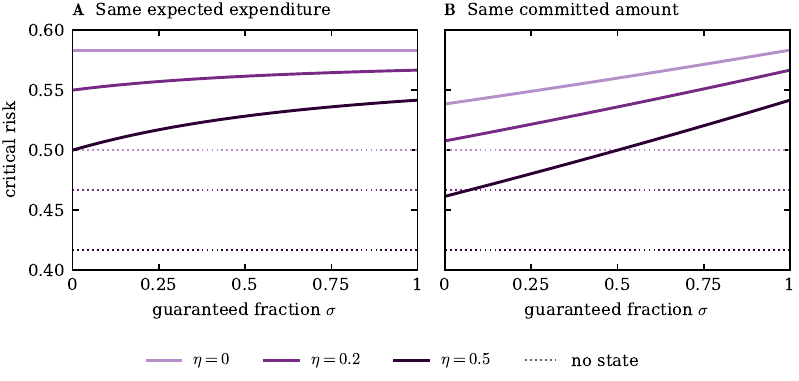}
  \caption{\textbf{At the same expected expenditure, paying in advance raises the critical risk only when borrowing is costly.} Critical risk under funding against the guaranteed fraction $\sigma$, for three financing costs $\eta$. (A)~Fixed expected expenditure per formed collaboration ($E=2$), so the committed amount rises as $\sigma$ falls. (B)~Fixed committed amount ($\theta=2$), so the expected expenditure rises with $\sigma$. Dotted lines: critical risk without the state at each financing cost. Parameters: $b=4$, $c=0.5$, $c'=2$ and $r=3$ for both parties; $\alpha=0.5$.}
  \label{fig:timing}
\end{figure}

The comparison of Section~\ref{sec:res-instruments} holds the committed amount fixed. Paying more of this amount in advance then also raises the expected public expenditure, because advance payments are made even when a project fails. We therefore separate the timing of the payment from its expected size. Figure~\ref{fig:timing} shows the critical risk as a function of the guaranteed fraction, for several financing costs, at a fixed expected expenditure and at a fixed committed amount.

We observe that, at a fixed expected expenditure and without financing costs, the critical risk does not depend on the guaranteed fraction. Timing is then neutral. Both the replicator dynamics and the stochastic dynamics depend on funding only through the expected transfer to each party, which a given expected expenditure fixes (supplementary material, Proposition~\ref{prop:timing}). The advantage of ex ante funding at a fixed committed amount therefore reflects only its larger expected expenditure in this case.

When borrowing is costly, in contrast, advance payment helps even at the same expected expenditure. The critical risk then rises with the guaranteed fraction, and this rise grows with the financing cost. Intuitively, an advance payment covers part of the collaboration cost before the project starts, so the party borrows less. This saving does not depend on whether the project succeeds. A payment made only on success gives no such saving, because the party must finance the whole project until it delivers.

At a fixed committed amount, both effects act together (Figure~\ref{fig:timing}B). The gap between the critical risks of ex ante and ex post funding then splits into an expenditure part and a financing part (supplementary material, Equation~\eqref{eq:timing-split} and Figure~\ref{fig:sigma}). Payment timing is therefore a question about the financing costs of the parties rather than about the probability of success alone.

The split of the fund also matters. An even split gives the highest critical risk when the two parties are alike (supplementary material, Table~\ref{tab:sensitivity} and Figure~\ref{fig:alpha-sigma}). An uneven split lowers the transfer to one party, whose stability condition then sets the critical risk. When the parties differ, {each party has its own critical risk, which rises with its share of the fund. The critical risk of the game is the smaller of the two, so it is highest at the split at which the two are equal (supplementary material, Equation~\eqref{eq:alpha-star}). This split gives the larger share to the party whose stability condition fails at the lower risk without the state. In our asymmetric example this is the party with the lower return. Moving funding towards it raises the critical risk from $0.500$ at an even split to $0.545$ (supplementary material, Section~\ref{subsec:split}).} The split should therefore follow the differences in the payoffs of the parties.

\subsubsection{Social welfare}
\label{sec:res-welfare}
\label{sec:welfare}
\label{subsec:welfare-wedge}

We finally ask whether the collaboration sustained by the state raises social welfare. When a unit of public spending costs society one unit ($\lambda=1$), transfers do not change total welfare at a given population state (Equation~\eqref{eq:welfare-closed}). {Funding} then affects welfare only through the outcome that the populations reach. {Policy support also lowers the search cost lost on unanswered approaches, at the cost of running it.} Under symmetry, mutual collaboration gives higher welfare than mutual abstention exactly below the critical risk without the state (supplementary material, Section~\ref{app:welfare}). Policy support therefore raises welfare whenever it brings populations to collaboration, because it never sustains collaboration beyond this risk.

Funding, however, also sustains collaboration beyond the welfare threshold, at every positive fund (supplementary material, Section~\ref{app:critical}). At the high risk, ex ante funding keeps mutual collaboration stable although its welfare lies below that of mutual abstention. The transfers make collaboration worthwhile for each party without raising its value to society. When public spending has an extra social cost ($\lambda>1$), state support also lowers welfare directly. A larger basin or a higher critical risk is then not enough to show that an intervention raises welfare. Section~\ref{sec:finite} examines whether these results hold in finite populations.

\section{Evolutionary dynamics in finite populations}
\label{sec:finite}
This section extends the analysis to finite populations, where organisations imitate successful behaviour but may make errors. This stochastic framework captures how population size and the intensity of selection shape the long run prevalence of collaboration. The replicator dynamics cannot represent either factor.

\subsection{Stochastic dynamics in finite populations}
\label{sec:finite-method}

This section introduces the stochastic counterpart of the model. Populations of universities and enterprises are finite, and their members imitate successful behaviour with errors \citep{nowak2004,traulsen2006}. We will compute the stationary distribution over all population states for any rate of exploration, following \citet{pacheco2026revenue}.

A population of $Z_U$ universities and a population of $Z_E$ enterprises interact, and $i$ and $j$ are the numbers of universities and enterprises that play $C$. The fitness of a university follows from \eqref{eq:fUC} and \eqref{eq:fUD} with $y=j/Z_E$, and that of an enterprise from \eqref{eq:fEC} and \eqref{eq:fED} with $x=i/Z_U$. At each time step, one of the two populations is chosen with probability one half. With probability $1-\mu$, a randomly chosen member of that population compares its fitness $f_{\mathrm{focal}}$ with the fitness $f_{\mathrm{model}}$ of another randomly chosen member. It adopts the strategy of that member with probability
\begin{equation}
  \left[1+e^{-\beta(f_{\mathrm{model}}-f_{\mathrm{focal}})}\right]^{-1},
  \label{eq:fermi}
\end{equation}
where $\beta\ge0$ is the intensity of selection. With probability $\mu$, the chosen member switches to the other strategy instead, which represents experimentation or error.

These rules define a Markov chain on the $(Z_U+1)(Z_E+1)$ population states $(i,j)$. Because $\mu>0$, the chain has a unique stationary distribution, which gives the fraction of time that the populations spend in each state in the long run. The gradient of selection is the expected change in the numbers of cooperators in one step. We report the long run fraction of time spent in states where more than half of each population cooperates. We also report the expected number of generations, each of $Z_U+Z_E$ steps, needed to reach these states from mutual abstention. We compute the stationary distribution with the algorithm of \citet{grassmann1985}, and Section~\ref{app:finite} of the supplementary material gives the transition probabilities, the numerical method and the checks against agent based simulations.

For large populations and rare exploration, the stationary distribution
concentrates on the outcome that is harder to leave. Under symmetry, mutual
collaboration is selected in the long run exactly when the gain of a formed
collaboration exceeds the search cost of a lone cooperator (supplementary material,
Proposition~\ref{prop:longrun}). Solving this condition for the project risk gives
the \emph{long run critical risk}
\begin{equation}
  P_r=\frac{rb-b-(1+\eta)c'-(1-s)c+\theta q(1+\eta\sigma)}{rb+\theta q(1-\sigma)}.
  \label{eq:threshold-longrun}
\end{equation}
This risk is lower than the critical risk \eqref{eq:threshold-generic} by
$(1-s)c/[rb+\theta q(1-\sigma)]$. The two risks coincide under full policy support
($s=1$), because such support removes the whole search cost. For a given gain of a formed collaboration, the same condition gives the smallest level of policy support at which collaboration is selected in the long run (supplementary material, Proposition~\ref{prop:graded}). In the terms of classical
game theory, mutual collaboration is risk dominant exactly below the long run
critical risk \citep{harsanyi1988,kandori1993,young1993}.

{Three properties of mutual collaboration therefore need to be kept apart. Stability is a property of the replicator dynamics. It means that the populations return to mutual collaboration after a small perturbation (Section~\ref{sec:equilibria}). Risk dominance is a property of the game alone. It compares the loss of an organisation that leaves mutual collaboration with the loss of one that leaves mutual abstention. Long run selection is a property of the stochastic dynamics in finite populations. It means that the stationary distribution concentrates near mutual collaboration, so that the populations spend most of their time there. A collaboration that is not stable cannot be selected in the long run. A stable collaboration, however, need not be selected, because the populations may leave it more easily than they reach it. Between the long run critical risk and the critical risk, mutual collaboration is therefore stable, yet it is neither risk dominant nor selected in the long run.

When the parties differ, the long run outcome also depends on how often organisations explore (supplementary material, Section~\ref{subsec:fin-moderate}). When exploration is rare, one population switches completely before the next exploration occurs. In populations of equal size, collaboration is then selected when the smaller of the two gains of a formed collaboration exceeds the smaller of the two search costs (supplementary material, Proposition~\ref{prop:longrun}). At the exploration rates of our figures, the two populations change together, and the long run outcome switches close to where collaboration stops being risk dominant. Both conditions reduce to the one above when the parties are alike. Every finite population result below concerns such parties.}

To compare the cost of the mechanisms, we also compute the long run public expenditure. It is the expected expenditure per interaction, averaged over the stationary distribution. At a population state, this expenditure consists of the expected transfer to formed collaborations and the operating cost of policy support (supplementary material, Section~\ref{subsec:fin-cost}).
Sections~\ref{sec:res-finite} to~\ref{sec:res-design} use these quantities to test the results of the
replicator dynamics and to compare the cost of the mechanisms.

\subsection{Stationary distribution and long run selection}
\label{sec:res-finite}

\begin{figure}[t]
  \centering
  \includegraphics[width=1\textwidth,alt={Five line graphs of long run time near collaboration against project risk. Each curve drops sharply from one to zero. The drop occurs below the critical risk in the three scenarios without policy support, and close to it in the two scenarios with support.}]{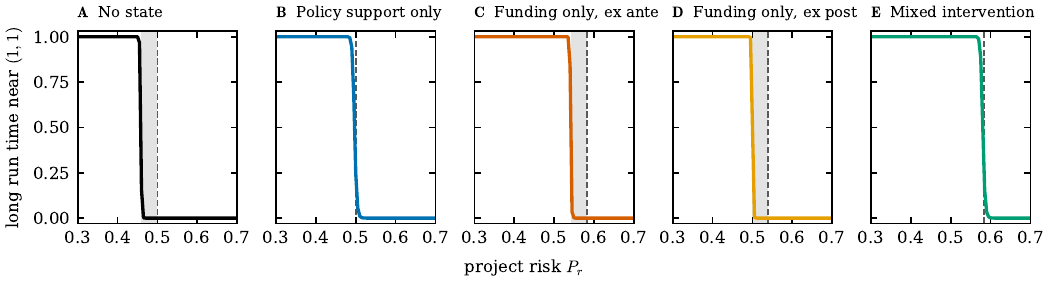}
  \caption{\textbf{Without policy support, collaboration persists in the long run only up to a risk below its critical risk.} Fraction of time that the populations spend in the long run in states where more than half of each population cooperates, against project risk, for the five scenarios of Table~\ref{tab:cases}. Grey band: risks at which mutual collaboration is stable but not selected in the long run, from the long run critical risk \eqref{eq:threshold-longrun} to the critical risk \eqref{eq:threshold-generic}. Dashed line: critical risk. Parameters: $Z_U=Z_E=100$, $\beta=1$, $\mu=0.01$; $b=4$, $c=0.5$, $c'=2$ and $r=3$ for both parties; $\theta=2$ and $\alpha=0.5$ in the funded scenarios.}
  \label{fig:finite-risk}
\end{figure}

Figure~\ref{fig:finite-risk} shows the long run fraction of time spent near mutual collaboration as a function of project risk for the five scenarios. We observe that the mechanisms keep the effects found with the replicator dynamics. At low risk, the populations spend almost all of their time near mutual collaboration in every scenario. As risk rises, each scenario switches to mutual abstention within a narrow range of risk. Funding raises the risk at which this switch occurs, and ex ante funding raises it more than ex post funding. As in Section~\ref{sec:res-instruments}, the mixed intervention keeps collaboration up to the highest risk.

Without policy support, however, the switch occurs below the critical risk of Section~\ref{sec:equilibria}. It occurs instead at the long run critical risk \eqref{eq:threshold-longrun}. Within the grey bands of Figure~\ref{fig:finite-risk}, mutual collaboration is stable, yet the populations spend almost no time near it. Ex ante funding at the high risk of Section~\ref{sec:res-instruments} lies in such a band. There it keeps mutual collaboration stable with a sizeable basin of attraction. In finite populations, by contrast, only the mixed intervention sustains collaboration at this risk. At this risk, the gradient of selection under ex ante funding still leads to collaboration from states with many cooperators, whereas the stationary distribution lies near mutual abstention (supplementary material, Figure~\ref{fig:finite-examples}).

Intuitively, exploration moves the populations from time to time between the two stable outcomes. The populations then spend most of their time at the outcome that is harder to leave. An organisation that leaves mutual collaboration gives up the gain of a formed collaboration. An organisation that leaves mutual abstention, in contrast, pays its search cost. Collaboration is thus the harder outcome to leave only when this gain exceeds the search cost, which is a stronger condition than stability (supplementary material, Proposition~\ref{prop:longrun}). Policy support waives the search cost, so under policy support the two conditions coincide.

This difference also lowers welfare. Without the state, the populations end in mutual abstention over a range of risk in which collaboration is both stable and efficient. Long run welfare in this range therefore falls below that of mutual collaboration (supplementary material, Figure~\ref{fig:finite-welfare}). Section~\ref{sec:res-zbeta} examines whether population size and the intensity of selection change the long run outcome and how long the populations need to reach it.

\subsection{Population size and intensity of selection}
\label{sec:res-zbeta}

Figure~\ref{fig:finite-zbeta} of the supplementary material shows how population size and the intensity of selection affect the long run outcome and the time needed to reach collaboration. We observe that neither quantity moves the long run switch, which depends on payoffs only, although larger populations and stronger selection make it more abrupt. The time needed to leave mutual abstention, in contrast, grows exponentially with both quantities unless the search cost is removed. Funding slows this growth, and under full policy support the populations leave abstention within a few tens of generations.

Intuitively, the first few cooperators pay the search cost and earn less than abstainers. Other organisations therefore imitate them less often, so the number of cooperators has to rise against selection before collaboration becomes advantageous. The difficulty of this rise grows with the product of population size and intensity of selection (supplementary material, Equation~\eqref{eq:escape-height}), and policy support removes it together with the search cost. The same mechanism keeps the populations near collaboration once they have reached it (supplementary material, Figure~\ref{fig:finite-stay}). In large populations, the outcome therefore depends on the initial state over long periods, as in the replicator dynamics.

Section~\ref{sec:res-partial} asks whether these results require the whole search cost to be removed.

\subsection{Partial and costly policy support}
\label{sec:res-partial}

The reference scenarios either remove the whole search cost or none of it. Figure~\ref{fig:graded} of the supplementary material relaxes this choice. It shows the basin of mutual collaboration, the long run fraction of time near it and the time needed to leave abstention against the level of support. We observe that every effect of full support appears gradually. The basin grows steadily with the level of support (supplementary material, Proposition~\ref{prop:graded}), and the time needed to leave abstention falls by several orders of magnitude before support is complete. The long run outcome, in contrast, switches within a narrow range of support. The switch occurs where the part of the search cost that remains equals the gain of a formed collaboration (supplementary material, Equation~\eqref{eq:s-longrun}). It lies well below full support whenever this gain is not small.

Intuitively, every part of the loss of an unanswered approach that support removes helps the first cooperators. Removing the loss completely is needed only for every interior initial state to reach collaboration. Long run selection requires only that collaboration be the outcome that is harder to leave, which holds once the remaining loss falls below the gain. Section~\ref{sec:res-design} weighs this effect against the cost of support.

\subsection{Combination of the mechanisms at the lowest expenditure}
\label{sec:res-design}

\begin{figure}[t]
  \centering
  \includegraphics[width=0.9\textwidth,alt={Two contour maps over policy support and expected expenditure per collaboration. Long run collaboration is rare below a falling threshold line and almost constant above it. The threshold falls from an expenditure of about 2.2 without support to 1.2 with full support.}]{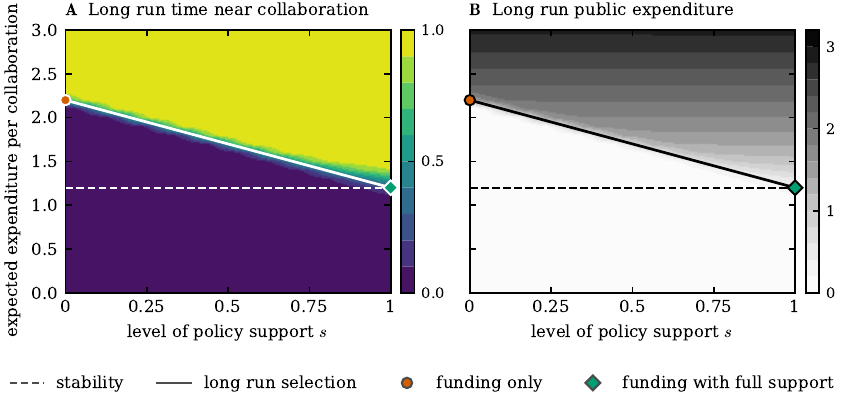}
  \caption{\textbf{Funding combined with policy support secures long run collaboration at a much lower public expenditure than funding alone.} (A)~Long run fraction of time in states where more than half of each population cooperates, against the level of policy support $s$ and the expected expenditure per formed collaboration $E$ under ex ante funding. (B)~Long run public expenditure per interaction, without operating cost ($m=0$). Dashed line: smallest expected expenditure at which mutual collaboration is stable. Solid line: long run selection threshold from Equation~\eqref{eq:s-longrun} of the supplementary material. Circle: funding alone at the lowest expenditure; diamond: funding with full support at the lowest expenditure. Parameters: $P_r=0.55$, $Z_U=Z_E=100$, $\beta=1$, $\mu=0.01$; $b=4$, $c=0.5$, $c'=2$, $r=3$ and $\eta=0$ for both parties; $\sigma=1$ and $\alpha=0.5$.}
  \label{fig:design}
\end{figure}

This section asks which combination of funding and policy support secures long run collaboration at the lowest public expenditure. Figure~\ref{fig:design} shows the long run fraction of time near mutual collaboration and the long run public expenditure at the high risk of Section~\ref{sec:res-instruments}. Both are shown against the level of support and the expected expenditure per formed collaboration.

We observe that the region of long run collaboration is bounded by two lines. Below the first line, the expected expenditure per formed collaboration is too small for collaboration to be stable, and no level of support helps. Above it, collaboration is selected in the long run once the level of support exceeds a threshold that falls as funding rises. Funding alone therefore needs a much larger expected expenditure than funding combined with full support.

Where collaboration is selected, the state spends almost exactly its expected expenditure per formed collaboration{, together with the operating cost of support}. Funding combined with full support therefore secures long run collaboration at about half the expenditure of funding alone.

Intuitively, funding is paid in every formed collaboration for as long as it lasts. {The operating cost of support, in contrast, does not grow with the number of formed collaborations.} The combination with the lowest expenditure uses funding only up to the level that makes collaboration stable and policy support for the rest (supplementary material, Proposition~\ref{prop:design}). This holds whenever the operating cost of a unit of support is below a threshold. The threshold is the search cost that the unit removes, divided by the gain in payoff that a unit of expected expenditure gives each party. Above this threshold, funding alone costs less.

{Where no infrastructure for partner matching exists, the state can deliver the same support by reimbursing the removed part of the search cost of every unanswered approach (Section~\ref{sec:model}). The dynamics are then unchanged, and only the cost differs. Infrastructure has a building cost and then an operating cost, whereas reimbursement has no building cost but pays for every unanswered approach. Building the infrastructure lowers the public expenditure and raises welfare exactly when its building cost is below the reimbursements that it saves over its life, net of its operating cost (supplementary material, Section~\ref{subsec:reimb}). These savings are small where support brings the populations to mutual collaboration, because few approaches then go unanswered. At the rate of exploration of our figures, unanswered approaches then lose at most a tenth of the search cost per interaction. Where full support fails to sustain collaboration, in contrast, a lone cooperator loses nothing. Many organisations then keep seeking partners without finding one, and unanswered approaches lose at least three times as much (supplementary material, Table~\ref{tab:ubar}). Reimbursement therefore suits support that is likely to bring collaboration, whereas infrastructure costs less where many approaches go unanswered.}

Finite populations thus add three results to the replicator analysis. Collaboration without {full} policy support persists in the long run only below a lower risk than its critical risk, and {within this range of risk} partial support is enough {for collaboration to be selected}. Leaving mutual abstention takes exponentially long unless much of the search cost is removed. {Because policy support does not pay for each formed collaboration,} policy support secures long run collaboration at a lower public expenditure than funding. Section~\ref{sec:discussion} discusses the implications of these results.

\section{Concluding remarks and discussion}
\label{sec:discussion}
\label{sec:conclusion}

This paper has examined why university–enterprise collaboration may fail to start and how public policy can help overcome that failure. The initiation problem is an asymmetric coordination game \citep{cooper1988coordinating}, in which the search cost of an unanswered approach can keep mutual abstention stable even when collaboration is also stable. As in other coordination games \citep{cooper1999coordination}, the initial composition of the two populations then determines which equilibrium is reached. Greater project risk narrows the set of initial states from which collaboration emerges.

The support mechanisms affect these dynamics in different ways. Funding allows collaboration to remain stable at higher levels of project risk, and advance payment extends that effect when the parties must borrow to finance a project. Policy support, for example through matching services \citep{siegel2003commercial}, instead expands the basin of attraction of collaboration. Combining the two mechanisms therefore does more than either alone, consistent with models of institutional incentives \citep{sun2021,duong2023,chen2015first,gois2019reward,flores2024evolution}. In finite populations, where organisations imitate with errors \citep{traulsen2006}, long run selection favours collaboration {without full policy support} over a narrower range of risk than stability suggests. Unless the search cost is removed, leaving abstention also takes exponentially long \citep{ellison1993}. {The collaboration that funding sustains, however, is not always worth having. Above a threshold of project risk it gives society less than mutual abstention, so a rise in collaboration alone does not show that a funding policy has raised welfare \citep{han2024evolutionary}.}

Our results have several implications for the design and assessment of interventions that address asymmetric coordination problems in evolving systems. First, failure to collaborate does not show that collaboration is unprofitable. In an asymmetric coordination game, mutual abstention and mutual collaboration can both be stable, even when collaboration yields higher payoffs. This possibility rests on a distinction between the costs of engaging and the costs of an unsuccessful approach, which empirical studies support \citep{perkmann2013,tartari2012crossing,ankrah2015}. Earlier evolutionary models of universities, enterprises and government largely ask whether incentives make cooperation attractive, but do not account for the sunk cost of an unanswered approach \citep{su2021,hou2023,zhang2024}. Once that search cost is included, cooperation may offer higher payoffs yet fail to emerge because evolutionary dynamics keep populations near mutual abstention. Policy should therefore be assessed not only by the payoff it attaches to collaboration, but also by how it changes the evolutionary prospects of the two outcomes. These prospects include the range of initial population states from which collaboration is reached and, in finite populations, the likelihood that collaboration is selected in the long run \citep{carlsson1993global}.

The second implication concerns which payoff a mechanism should change. Funding raises the return to a formed collaboration, whereas policy support removes the loss of an organisation whose approach goes unanswered. {Support can be built as infrastructure or paid as reimbursement. Reimbursement costs little where support brings collaboration, but it pays for every futile approach where support fails.} This contrast parallels the result that securing participation matters at least as much as enforcing compliance \citep{han2022}. Within funding, the weaker side limits collaboration \citep{hirshleifer1983}, so the fund should go to the party closest to losing its stability condition rather than to the more productive one {(supplementary material, Section~\ref{subsec:split})}. The choice between research contracts and payment for results is usually framed as one of incentives for effort \citep{wright1983,kremer2020}. Because our model holds the failure probability fixed, payment on success has no incentive role in it \citep{aghion1994management}, and timing matters for participation only through the cost of borrowing. At the same expected expenditure, a state that pays for results loses participation exactly where the parties face high financing costs \citep{hall2002financing}. This comparison is relevant to recent Vietnamese policy, which sets targets for research spending \citep{nq57}. {The Law on Science, Technology and Innovation of 2025 allows lump sum funding tied to the final products that the host organisation commits to deliver (Article~63(5)(a)). The same law accepts research risk. An organisation that has followed the required procedures need not repay funds spent as intended when a task misses its objectives (Article~9(3)(b)) \citep{law93}. Funds spent in this way are therefore kept whether or not the project succeeds, which corresponds to a large guaranteed fraction in our model. The model suggests that this acceptance of risk matters most for young firms and research groups without collateral, which would lose participation if funding were paid only on success. For organisations with ready access to credit, in contrast, the timing of payment matters little at the same expected expenditure.}

The welfare analysis adds that more collaboration is not always better. When public funds cost society exactly their value, state support raises welfare only by moving the populations to an efficient outcome \citep{han2024evolutionary}. Funding to both parties keeps collaboration stable over a range of risk in which collaboration lowers welfare. Policy support, in contrast, sustains collaboration only where collaboration is efficient. Funded mechanisms should therefore be limited to risks at which collaboration is worth having. This limit tightens when raising public funds is itself costly \citep{ballard1992distortionary}.

The third implication comes from finite populations. When organisations imitate with errors {and the two sides are alike}, the outcome that persists in the long run is the risk dominant one \citep{harsanyi1988}. This outcome is also the stochastically stable one in the models of \citet{kandori1993} and \citet{young1993}. {When the sides differ, the outcome that persists also depends on how often organisations explore. With rare exploration it is set by the side that is easiest to move, so it can differ from the risk dominant one.} Stability therefore overstates the range of risk over which funding alone sustains collaboration. The time needed to leave abstention gives a further reason to value policy support. As in models of learning in large populations \citep{ellison1993}, this time grows exponentially with population size unless the search cost is waived. Analyses of institutional incentives in finite populations have mostly compared long run levels of cooperation and welfare \citep{han2024evolutionary,pacheco2026revenue}. The time needed to reach these levels deserves the same attention. In large research systems, lowering the cost of an unanswered approach may matter more for the speed of change than raising the return to collaboration. The two mechanisms also differ in {how their cost grows}. Funding is paid for as long as a collaboration lasts, {whereas the operating cost of support does not depend on how many collaborations form. Funding therefore behaves like reward, which costs most once cooperators are common \citep{chen2015first}. This difference makes} partial policy support, combined with the funding needed for stability, the least costly way to reach long run collaboration unless running the support service is itself expensive.

Our analysis has several limitations that point to future work. First, the state is an exogenous policymaker without a budget or payoffs of its own. Making the state a player would show how reputation costs shape its choice of mechanism \citep{alalawi2026trust,chiba2024can,powers2023playing,balabanova2025media}, and a framework with two timescales could describe how it revises its policy \citep{borkar1999}. {Where many public bodies, such as regional governments or funding agencies, support collaboration, they could form a third population, in which successful policies spread by imitation.} Second, letting effort affect project failure would show how payment on success shapes incentives \citep{hua2026governing,liu2026tripartite}. Third, actual collaboration networks are sparse and heterogeneous rather than well-mixed \citep{perc2013evolutionary,cimpeanu2023does,szolnoki2010reward,liu2022conditional,flores2024evolution,perc2017statistical,han2025cooperation}, and targeting highly connected organisations may reach the same effect at lower cost \citep{cimpeanu2022,cimpeanu2021cost}.  {Fourth, organisations in our model either seek collaboration or keep to business as usual whatever their partners do. Conditional strategies, which cooperate only when enough others do, change the evolutionary dynamics of collective risk dilemmas that share the coordination structure of our game \citep{hua2023evolution}. Allowing such strategies would show whether they help collaboration to start or keep populations longer in abstention.} Finally, the numerical examples are not calibrated. Since universities and enterprises differ systematically in their costs and returns \citep{perkmann2013,bruneel2010}, calibration {with data and with surveys of universities and enterprises} would turn these results into practical recommendations.

Overall, our analysis has shown that asymmetric coordination problems can lead populations to remain in mutually unfavourable states \citep{cooper1988coordinating}, even when coordination would benefit all parties. Because actors face different costs, risks and incentives, the willingness of one side to act may depend on the expected response of the other. Effective intervention should therefore do more than improve the immediate payoffs from coordination. It should also shift the evolutionary dynamics that determine which outcomes persist. By lowering the cost of engagement, policy can help move the system towards more efficient and durable outcomes.

\section*{Supplementary Material}
See the supplementary material for the parameter values, the stability calculations, the welfare derivation, the analysis of finite populations and additional figures.

\section*{Acknowledgements }
This work is financially supported by VinUniversity, Center for
Environmental Intelligence under Grant No. VUNI.CEI.FS\_0015.

\section*{Author Declarations}
\subsection*{Conflict of Interest}
The authors have no conflicts to disclose.

\subsection*{Author Contributions}
\textbf{Toan Thang Nguyen:} Conceptualization (equal); Formal analysis (lead); Investigation (lead); Methodology (equal); Software (lead); Validation (equal); Visualization (lead); Writing -- original draft (equal); Writing -- review \& editing (equal).
\textbf{The Anh Han:} Conceptualization (equal); Formal analysis (equal); Investigation (equal); Methodology (lead); Supervision (lead); Validation (equal); Writing -- original draft (equal); Writing -- review \& editing (lead).
\textbf{Manh Hong Duong:} Conceptualization (supporting); Formal analysis (supporting); Investigation (equal); Methodology (equal); Supervision (equal); Validation (equal); Writing -- original draft (equal).
\textbf{Viet Long Bui:} Investigation (equal); Validation (equal); Writing -- original draft (supporting).
\textbf{Quang Nguyen Thanh:} Investigation (equal); Software (supporting); Writing -- original draft (supporting).
\textbf{Truong Nguyen Huu:} Investigation (equal); Validation (equal); Writing -- original draft (supporting).
\textbf{Doanh Nguyen Ngoc:} Conceptualization (equal); Funding acquisition (equal); Investigation (equal); Methodology (equal); Resources (equal); Supervision (equal); Validation (equal); Writing -- original draft (equal); Writing -- review \& editing (equal).

\section*{Data Availability}
The data that support the findings of this study are available from the corresponding authors upon reasonable request.

 \renewcommand{\bibfont}{\small}
 \setlength{\bibsep}{0pt}

\clearpage
\setcounter{section}{0}\setcounter{subsection}{0}\setcounter{equation}{0}
\setcounter{figure}{0}\setcounter{table}{0}\setcounter{proposition}{0}
\renewcommand{\thesection}{S\arabic{section}}
\renewcommand{\theequation}{S\arabic{equation}}
\renewcommand{\thefigure}{S\arabic{figure}}
\renewcommand{\thetable}{S\arabic{table}}
\renewcommand{\theHsection}{S\arabic{section}}
\renewcommand{\theHequation}{S\arabic{equation}}
\renewcommand{\theHfigure}{S\arabic{figure}}
\renewcommand{\theHtable}{S\arabic{table}}
\let\mainsection\section
\renewcommand{\section}{\FloatBarrier\mainsection}

\begin{center}
{\LARGE Supplementary Material\par}
\end{center}
\bigskip

\noindent Sections, equations, figures and tables whose numbers do not begin with S are those of the
main text.

\section{Parameter values and numerical values}
\label{app:numbers}

This section gives the parameter values used in every figure and the numbers that follow from them. The sections after it derive the stability conditions, the welfare and the finite population results that these numbers illustrate.

\subsection{Parameter values}
\label{app:numbers-values}

Except in the asymmetric examples, the figures use one symmetric set of parameter values ($U\equiv E$) for the model of Section~\ref{sec:model},
\begin{equation}
  c_E=c_U=c=0.5,\quad c_E'=c_U'=c'=2,\quad b_E=b_U=b=4,\quad r_E=r_U=r=3 .
  \label{eq:params}
\end{equation}
Every figure except Figure~\ref{fig:timing} uses zero financing costs ($\eta_U=\eta_E=0$), and every figure uses zero operating cost of policy support ($m=0$). Table~\ref{tab:fig-values} lists the remaining values used in each figure. With \eqref{eq:params} and zero financing costs, $rb=12$ and $P^{\mathrm{base}}=1/2$.

\begin{table}[!htb]
  \centering
  \caption{Parameter values used in each figure, in addition to \eqref{eq:params}. Funded scenarios use $\theta=2$ and $\alpha=0.5$ unless the row states otherwise.}
  \label{tab:fig-values}
  \small
  \begin{tabular}{p{3.2cm} >{\raggedright\arraybackslash}p{11.4cm}}
    \toprule
    Figure & Values \\
    \midrule
    Figure~\ref{fig:prsweep} & no state; $P_r\in\{0.1,0.3,0.5,0.7\}$ \\
    Figure~\ref{fig:phase} & no state; $b=4$ and $c'=2$ for both parties; $c=0.3$ and $r=2.5$ for the party with the lower return; $c=0.5$ and $r=3$ for the other; $P_r\in\{0.3,0.39\}$ \\
    Figure~\ref{fig:basin-asym} & as Figure~\ref{fig:phase}, with $P_r=0.3$ and $r$ of the weak party from $2.2$ to $3.0$ \\
    Figures~\ref{fig:instruments} and~\ref{fig:state} & $P_r\in\{0.30,0.55\}$; $\sigma=1$ in III and V, $\sigma=0$ in IV \\
    Figure~\ref{fig:timing} & $\sigma$ from $0$ to $1$ in steps of $0.025$; $\eta_U=\eta_E=\eta\in\{0,0.2,0.5\}$; panel (A): $E=2$; panel (B): $\theta=2$ \\
    Figure~\ref{fig:sigma} & $\sigma$ from $0$ to $1$; panel (a): $P_r$ from $0.25$ to $0.62$; panel (b): $P_r\in\{0.30,0.45,0.55\}$ \\
    Figure~\ref{fig:alpha-sigma} & $\alpha$ and $\sigma$ from $0$ to $1$ \\
    Figure~\ref{fig:graded} & $Z_U=Z_E=100$, $\beta=1$, $\mu=0.01$; $s$ from $0$ to $1$ in steps of $0.025$; no funding at $P_r=0.48$; $\theta=2$ and $\sigma=1$ at $P_r\in\{0.55,0.58\}$ \\
    Figure~\ref{fig:design} & $Z_U=Z_E=100$, $\beta=1$, $\mu=0.01$; $P_r=0.55$; $\sigma=1$; $s$ from $0$ to $1$ in steps of $0.04$ and $E$ from $0$ to $3$ in steps of $0.1$ ($806$ combinations) \\
    Figure~\ref{fig:finite-examples} & $Z_U=Z_E=100$, $\beta=1$, $\mu=0.01$; $P_r\in\{0.30,0.55\}$; scenarios I, III and V \\
    Figure~\ref{fig:finite-risk} & $Z_U=Z_E=100$, $\beta=1$, $\mu=0.01$; $P_r$ from $0.30$ to $0.70$ in steps of $0.005$ \\
    Figure~\ref{fig:finite-zbeta} & $\mu=0.01$; panels (a,b): $P_r$ from $0.36$ to $0.64$ in steps of $0.01$, with $Z\in\{10,25,100,200\}$ at $\beta=1$ and $\beta\in\{0.1,0.25,1,2\}$ at $Z=100$; panels (c,d): $P_r=0.40$, with $Z$ from $10$ to $300$ at $\beta=1$ and $\beta$ from $0.1$ to $2$ at $Z=100$ \\
    Figure~\ref{fig:finite-welfare} & as Figure~\ref{fig:finite-risk}, with $\lambda=1$ \\
    Figure~\ref{fig:finite-stay} & $P_r=0.55$, $\mu=0.01$; $Z$ from $10$ to $300$ at $\beta=1$ and $\beta$ from $0.1$ to $2$ at $Z=100$ \\
    Figure~\ref{fig:finite-chain} & $Z_U=Z_E=100$, $\beta=1$, rare exploration; $P_r=0.55$; scenarios I, III and V \\
    \bottomrule
  \end{tabular}
\end{table}

From \eqref{eq:effcoef}, $\gamma^{0}(P_r)=12(1-P_r)-5.5=6.5-12P_r$, and the search
cost is $\kappa=c=0.5$ without policy support. Funded scenarios take $\theta=2$, so the
transfer \eqref{eq:Phi} with share $q$ is $\Phi=2q[1-P_r(1-\sigma)]$. At
$\alpha=0.5$, and hence $q=0.5$, this transfer is $\Phi=1$ under ex ante funding
($\sigma=1$) and $\Phi=1-P_r$ under ex post funding ($\sigma=0$). At $P_r=0.3$, these
values are $1.00$ and $0.70$. Inserting them into \eqref{eq:affine}, the five scenarios of
Table~\ref{tab:cases} give the values of $\gamma$
\begin{equation}
\begin{aligned}
  \text{I:}\ &\gamma=6.5-12P_r, & \text{II:}\ &\gamma=6-12P_r, & \text{III:}\ &\gamma=7.5-12P_r,\\
  \text{IV:}\ &\gamma=7.5-13P_r, & \text{V:}\ &\gamma=7-12P_r, & &
\end{aligned}
  \label{eq:four-betas}
\end{equation}
with $\kappa=c=0.5$ for I, III and IV and $\kappa=0$ for II and V (Scenario V with
$\sigma=1$). At $P_r=0.3$, they give $\gamma=2.9,\,2.4,\,3.9,\,3.6,\,3.4$ respectively.

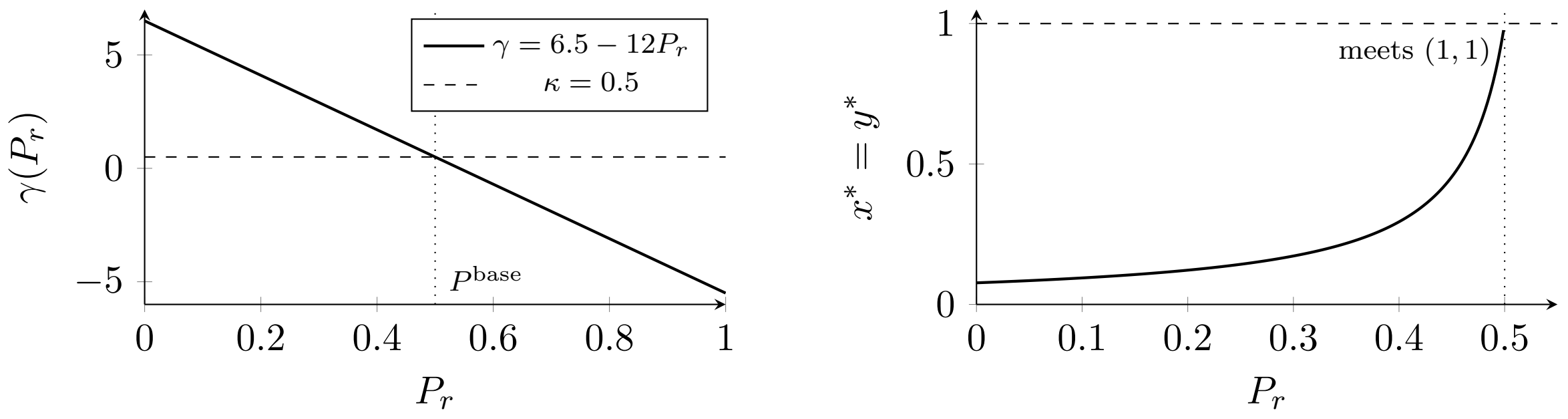
\begin{figure}[!htb]
  \centering
  \begin{minipage}[t]{0.48\linewidth}
  \begin{tikzpicture}
    \begin{axis}[width=0.96\linewidth,height=4.5cm,
      xlabel=$P_r$, ylabel={$\gamma(P_r)$},
      xmin=0,xmax=1, ymin=-6,ymax=7,
      axis lines=left, samples=2, domain=0:1,
      legend pos=north east, legend style={font=\scriptsize}]
      \addplot[thick] {6.5-12*x}; \addlegendentry{$\gamma=6.5-12P_r$}
      \addplot[dashed,domain=0:1] {0.5}; \addlegendentry{$\kappa=0.5$}
      \draw[dotted] (axis cs:0.5,-6) -- (axis cs:0.5,7);
      \node[anchor=south west,font=\scriptsize] at (axis cs:0.5,-6)
        {$P^{\mathrm{base}}$};
    \end{axis}
  \end{tikzpicture}
  \end{minipage}\hfill
  \begin{minipage}[t]{0.48\linewidth}
  \begin{tikzpicture}
    \begin{axis}[width=0.96\linewidth,height=4.5cm,
      xlabel=$P_r$, ylabel={$x^\ast=y^\ast$},
      xmin=0,xmax=0.55, ymin=0,ymax=1.05,
      axis lines=left, samples=200, domain=0:0.499]
      \addplot[thick] {0.5/(6.5-12*x)};
      \draw[dotted] (axis cs:0.5,0) -- (axis cs:0.5,1.05);
      \draw[dashed] (axis cs:0,1) -- (axis cs:0.55,1);
      \node[anchor=north east,font=\scriptsize] at (axis cs:0.5,1)
        {meets $(1,1)$};
    \end{axis}
  \end{tikzpicture}
  \end{minipage}
  \caption{\textbf{In the baseline, mutual collaboration loses stability at $P_r=0.5$,
    where the interior point reaches $(1,1)$.} \emph{Left:} $\gamma(P_r)$ crosses the search
    cost $\kappa=0.5$ at $P^{\mathrm{base}}=0.5$. \emph{Right:} the interior coordinate
    $x^\ast=y^\ast=0.5/\gamma$ rises from $0.077$ to $1$ as $P_r\to P^{\mathrm{base}}$.}
  \label{fig:sweep}
\end{figure}

By \eqref{eq:interior} the interior equilibrium of the baseline sits on the diagonal
at
\begin{equation}
  x^\ast=y^\ast=\frac{\kappa}{\gamma(P_r)}=\frac{0.5}{6.5-12\,P_r},
  \label{eq:xstar-num}
\end{equation}
whose values are listed in Table~\ref{tab:interior-num}. Figure~\ref{fig:sweep} plots
$\gamma(P_r)$ crossing $\kappa=0.5$ at $P^{\mathrm{base}}=0.5$ together with $x^\ast(P_r)$
climbing toward $1$. Figure~\ref{fig:prsweep} in Section~\ref{sec:res-deterministic} draws the baseline phase portraits
at four risk levels. The basin of mutual abstention widens as $P_r$ rises until it
fills the square at the threshold.

\begin{table}[!htb]
  \centering
  \caption{Interior equilibrium coordinates for the baseline symmetric example
    ($b=4$, $c=0.5$, $c'=2$, $r=3$). For $P_r>P^{\mathrm{base}}=0.5$ the root of \eqref{eq:xstar-num} lies
    outside $[0,1]$, so there is no interior equilibrium.}
  \label{tab:interior-num}
  \small
  \begin{tabular}{cccl@{\qquad}cccl}
    \toprule
    $P_r$ & $\gamma$ & $x^\ast=y^\ast$ & Regime & $P_r$ & $\gamma$ & $x^\ast=y^\ast$ & Regime \\
    \midrule
    0.0 & $6.50$ & $0.0769$ & bistable  & 0.6 & $-0.70$ & $-0.714$  & $(0,0)$ sole attractor \\
    0.1 & $5.30$ & $0.0943$ & bistable  & 0.7 & $-1.90$ & $-0.263$  & $(0,0)$ sole attractor \\
    0.2 & $4.10$ & $0.1220$ & bistable  & 0.8 & $-3.10$ & $-0.161$  & $(0,0)$ sole attractor \\
    0.3 & $2.90$ & $0.1724$ & bistable  & 0.9 & $-4.30$ & $-0.116$  & $(0,0)$ sole attractor \\
    0.4 & $1.70$ & $0.2941$ & bistable  & 1.0 & $-5.50$ & $-0.0909$ & $(0,0)$ sole attractor \\
    0.5 & $0.50$ & $1.0000$ & threshold &     &         &           & \\
    \bottomrule
  \end{tabular}
\end{table}

\begin{figure}[!htb]
  \centering
  \includegraphics[width=0.85\textwidth,alt={Eight phase portraits over the shares of cooperators. At low risk, trajectories lead to mutual collaboration for every guaranteed fraction. At high risk, they do so for the two larger fractions, and they approach the axes for the two smaller ones.}]{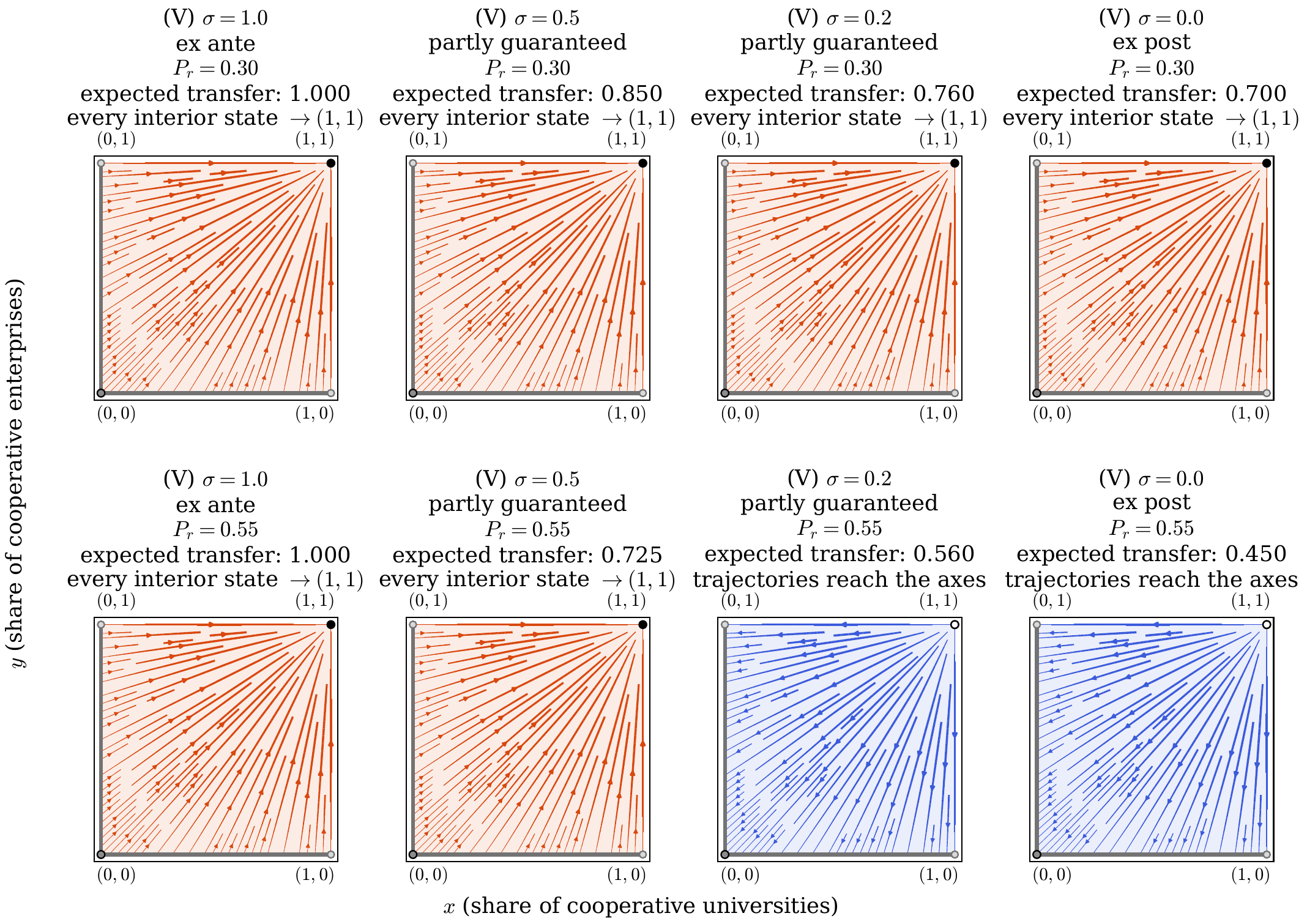}
  \caption{\textbf{Under combined state support, every interior state reaches mutual collaboration
exactly when mutual collaboration is stable.} Four guaranteed fractions (columns) and two project risks
(rows), with $\theta=2$, $\alpha=0.5$, $s=1$ and
$b=4$, $c=0.5$, $c'=2$ and $r=3$ for both parties. Orange: all interior initial states reach mutual
collaboration; blue: trajectories approach the axes and the frequency of
formed collaborations tends to zero. Grey segments are equilibrium axes. At high risk,
the change occurs at $\sigma\approx0.27$. Panel titles report the
expected transfer to each party.}
  \label{fig:mix-sigma}
\end{figure}

\paragraph{The mixed intervention across the guaranteed fraction.}
Scenario~V has zero search cost. For the symmetric parameters,
all interior initial states converge to mutual collaboration when the
coefficient $\gamma$ is positive. When it is negative, trajectories approach
the axes and the frequency of formed collaborations tends to zero, as
shown in \eqref{eq:policy-negative-limit}. At the low risk in
Figure~\ref{fig:mix-sigma}, the coefficient remains positive for every
guaranteed fraction. At the high risk, it changes sign when approximately
$27\%$ of the fund is guaranteed. The basin of mutual collaboration is therefore the
entire open square above this threshold and empty below it. At the
threshold itself, the vector field is zero.

\begin{figure}[!htb]
  \centering
  \includegraphics[width=0.92\linewidth,alt={Contour map and line graph of basin area. The area rises only slightly with the guaranteed fraction at low and intermediate risk. At high risk it is zero for small fractions and then rises to about 0.4 under funding alone.}]{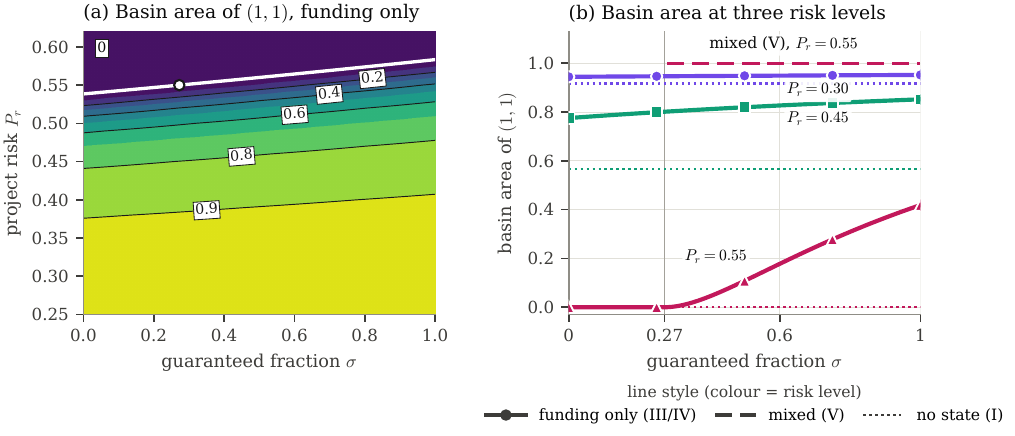}
  \caption{\textbf{At a fixed committed amount, guaranteeing more of the fund matters only when project risk is high.} The guaranteed fraction $\sigma$ ranges from fully contingent funding ($\sigma=0$) to fully guaranteed funding ($\sigma=1$). (a)~Area of the basin of mutual collaboration under funding alone. The numbers on the lines give the basin area, the white line is the critical risk above which the basin is empty, and the circle marks $\sigma\approx0.27$ at $P_r=0.55$. (b)~Basin area under funding alone (solid), without the state (dotted) and under the mixed intervention (dashed). The mixed intervention is shown only at $P_r=0.55$, because at the two lower risks its basin is the whole interior. The grey vertical line marks the smallest guaranteed fraction that satisfies \eqref{eq:sigma-star} at $P_r=0.55$. Parameters: $b=4$, $c=0.5$, $c'=2$, $r=3$ and $\eta=0$ for both parties; $\theta=2$ and $\alpha=0.5$.}
  \label{fig:sigma}
\end{figure}

\paragraph{The guaranteed fraction at a fixed committed amount.}
Figure~\ref{fig:sigma} shows how the guaranteed fraction of a fixed committed fund changes the basin of mutual collaboration. Guaranteeing more of the fund matters little at low risk. It becomes decisive when payments made only on success no longer sustain collaboration. At $P_r=0.55$, mutual collaboration becomes stable once a little more than a quarter of the fund is guaranteed. Above this fraction, funding alone enlarges the basin gradually, whereas the mixed intervention brings every interior initial state to collaboration. At a fixed committed amount, a larger guaranteed fraction also raises the expected expenditure \eqref{eq:expenditure}, so this figure combines the two effects that Section~\ref{subsec:timing} separates.

\subsection{Choice of risk levels}
\label{app:risk-levels}

\begin{figure}[!htb]
  \centering
  \includegraphics[width=\textwidth,alt={Four phase portraits with a curve between the basins of abstention and collaboration. At the lower risk, the abstention basin is a small region near the origin. At the higher risk, it covers a much larger part of the square. Exchanging the two parties mirrors the portrait.}]{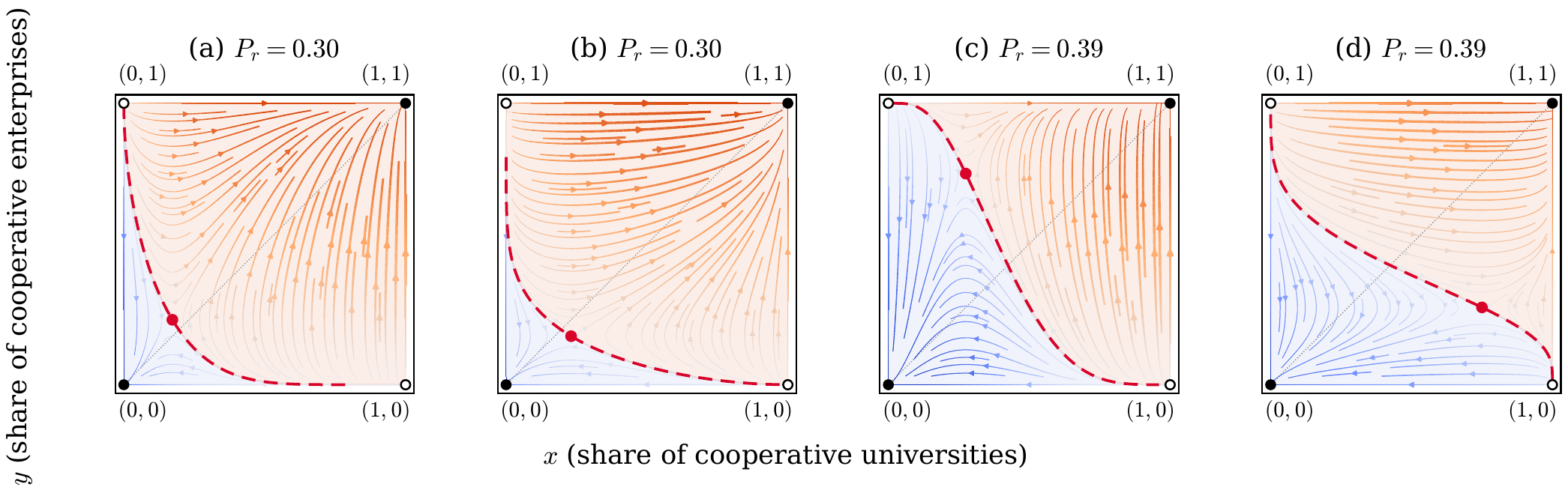}
  \caption{\textbf{When one party has a lower return, the basin of mutual collaboration shrinks faster as project risk rises.} Phase portraits with universities having the lower return in (a,c) and enterprises in (b,d). Colours and equilibrium markers follow Figure~\ref{fig:prsweep}; the dotted line is $x=y$. Parameters: $b=4$ and $c'=2$ for both parties; $c=0.3$ and $r=2.5$ for the party with the lower return; $c=0.5$ and $r=3$ for the other party.}
  \label{fig:phase}
\end{figure}

\begin{figure}[!htb]
  \centering
  \includegraphics[width=0.5\linewidth,alt={Line graph in which the basin area rises from about 0.76 to 0.94 as the multiplication factor grows from 2.2 to 3. The rise slows at larger factors, and the curve crosses the symmetric baseline near a factor of 2.7.}]{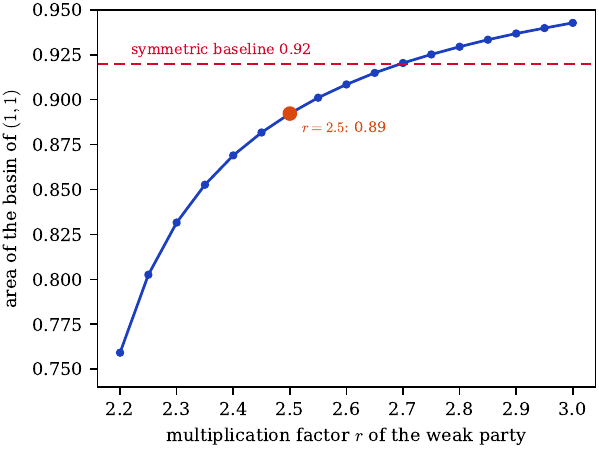}
  \caption{\textbf{A lower return for one party shrinks the basin of mutual collaboration while both outcomes stay stable.} Area of the basin of $(1,1)$ against the multiplication factor $r$ of the party labelled weak, obtained by forward integration of Equations~\eqref{eq:Fx} and~\eqref{eq:Hy}. Dashed line: symmetric baseline; orange point: the example of Figure~\ref{fig:phase}(a,b). Parameters: $P_r=0.3$; $c=0.3$ for the weak party; $b=4$ and $c'=2$ for both parties; $c=0.5$ and $r=3$ for the other party.}
  \label{fig:basin-asym}
\end{figure}

\begin{figure}[!htb]
  \centering
  \begin{tikzpicture}[xscale=7,yscale=0.33]
    \draw[->] (0,0) -- (1.12,0) node[below right,font=\scriptsize]{basin area of $(1,1)$};
    \foreach \p/\l in {0/0,0.2/0.2,0.4/0.4,0.6/0.6,0.8/0.8,1.0/1.0}
       \draw (\p,-0.15)--(\p,0.15) node[below=1pt,font=\scriptsize]{$\l$};
    \foreach \y/\lo/\hi/\tlo/\thi/\rom/\name in {
        8.4/0.917/0.000/92/0/I/No state,
        6.6/1.000/0.000/100/0/II/Policy support only,
        4.8/0.952/0.419/95/42/III/{Funding, ex ante},
        3.0/0.945/0.000/94/0/IV/{Funding, ex post},
        1.2/1.000/1.000/100/100/V/Mixed intervention} {
      \fill[orange!30] (0,\y+0.05) rectangle (\lo,\y+0.75);
      \fill[orange!85!black] (0,\y-0.75) rectangle (\hi,\y-0.05);
      \draw[orange!85!black,thick] (0,\y-0.75) -- (0,\y-0.05);
      \node[right,font=\scriptsize] at (\lo,\y+0.4){$\tlo\%$};
      \node[right,font=\scriptsize] at (\hi,\y-0.4){$\thi\%$};
      \node[anchor=west,font=\scriptsize] at (-0.52,\y){\rom};
      \node[anchor=west,font=\scriptsize] at (-0.43,\y){\name};
    }
    \fill[orange!30] (0.52,10.1) rectangle (0.57,10.6);
    \node[anchor=west,font=\scriptsize] at (0.58,10.35){$P_r=0.30$};
    \fill[orange!85!black] (0.82,10.1) rectangle (0.87,10.6);
    \node[anchor=west,font=\scriptsize] at (0.88,10.35){$P_r=0.55$};
  \end{tikzpicture}
  \caption{\textbf{Combining funding with policy support brings every interior state to mutual collaboration at both levels of risk.} Percentage of interior initial states that converge to mutual collaboration in the five scenarios of Table~\ref{tab:cases}. Light bars: $P_r=0.30$; dark bars: $P_r=0.55$. Figure~\ref{fig:instruments} shows the corresponding phase portraits for scenarios I to IV. Parameters: $b=4$, $c=0.5$, $c'=2$ and $r=3$ for both parties; $\theta=2$ and $\alpha=0.5$ in the funded scenarios, and $\sigma=1$ in the mixed intervention.}
  \label{fig:state}
\end{figure}
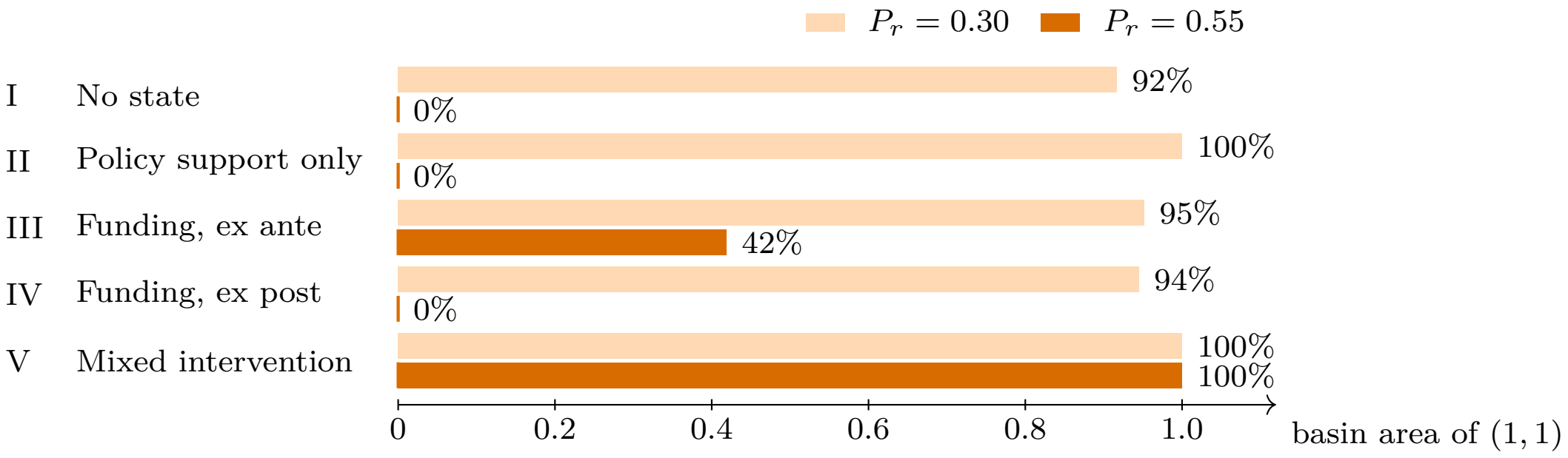

With the parameter values \eqref{eq:params}, the critical risks
\eqref{eq:four-thresholds} are $P^{\mathrm{base}}=P^{\mathrm{pol}}=0.5$ and
$P^{\mathrm{fund}}=P^{\mathrm{mix}}=7/13\approx0.538$ under ex post funding and
$7/12\approx0.583$ under ex ante funding. Each risk level shown in the figures is
chosen by its position relative to these values.
Figure~\ref{fig:prsweep} shows the baseline at four levels. The levels $P_r=0.1$
and $0.3$ lie below $P^{\mathrm{base}}$, and $P_r=0.7$ lies above it. At $P_r=0.5$,
the risk equals $P^{\mathrm{base}}$, so mutual collaboration is no longer stable.
The level $P_r=0.3$ lies below every critical risk, so all five scenarios keep mutual
collaboration stable. It is the reference level used in
Figures~\ref{fig:phase}(a,b) and~\ref{fig:basin-asym}, in the upper row of
Figure~\ref{fig:instruments} and in the light bars of Figure~\ref{fig:state}. In the asymmetric example of
Figure~\ref{fig:phase}, the party with the lower return ($r=2.5$) has critical risk
$1-(b+c')/rb=0.4$. Panels (c,d) use the slightly lower risk $P_r=0.39$. There, mutual
collaboration is still stable but its basin is much smaller than at $P_r=0.3$.
Figures~\ref{fig:instruments} and~\ref{fig:state} add $P_r=0.55$, which lies
between the ex post and the ex ante critical risks. This is the only range in which
the two payment timings lead to different outcomes at a fixed committed amount. Figure~\ref{fig:sigma} adds
$P_r=0.45$, which lies between $0.3$ and $0.55$ and below $P^{\mathrm{base}}$. Mutual
collaboration is still stable at this level without the state, so the three levels of
the figure show how the effect of payment timing grows with risk. Panel (a) of the
figure also covers the whole range of risk. The figures in this supplementary material either reuse $P_r=0.3$ and
$0.55$ or vary $P_r$ continuously.

\subsection{\texorpdfstring{Worked derivation of the baseline portrait at $P_r=0.3$}{Worked derivation of the baseline portrait at Pr = 0.3}}
\label{app:worked}
\label{subsec:worked-steps}

We solve \eqref{eq:Fx} and \eqref{eq:Hy} \emph{explicitly} for the baseline example at
$P_r=0.3$, so that every feature of the baseline portrait
(Figure~\ref{fig:prsweep}, panel~(b)) is derived rather than asserted. Here
$\gamma=2.9$ and $\kappa=0.5$.

\paragraph{Step 1: the explicit vector field.}
\begin{align}
  \dot x &= x(1-x)\,(2.9\,y-0.5), \label{eq:Fx-num}\\
  \dot y &= y(1-y)\,(2.9\,x-0.5). \label{eq:Hy-num}
\end{align}

\paragraph{Step 2: nullclines and rest points.}
$\dot x=0$ on $x=0$, $x=1$, $y=y^\ast=0.5/2.9=0.1724$; $\dot y=0$ on $y=0$, $y=1$,
$x=x^\ast=0.1724$. The five rest points are the four vertices and the interior
crossing
\begin{equation}
  (x^\ast,y^\ast)=(0.1724,\,0.1724).
  \label{eq:saddle-num}
\end{equation}

\paragraph{Step 3: vertex stability with numbers.}
At each vertex $J$ is diagonal, so its two entries are the eigenvalues. Using
$\gamma-\kappa=2.4$,
\begin{align*}
  J(0,0)&=\operatorname{diag}(-0.5,-0.5) &&\textbf{stable node},\\
  J(1,1)&=\operatorname{diag}(-2.4,-2.4) &&\textbf{stable node},\\
  J(1,0)&=\operatorname{diag}(0.5,2.4)   &&\textbf{source},\\
  J(0,1)&=\operatorname{diag}(2.4,0.5)   &&\textbf{source},
\end{align*}
so mutual abstention and mutual collaboration both attract and the corners $(1,0)$ and $(0,1)$
repel. This is the bistable regime.

\paragraph{Step 4: the interior saddle and its eigendirections.}
Inserting \eqref{eq:saddle-num} into \eqref{eq:jacobian} gives
\begin{equation}
  J^\ast=\begin{bmatrix} 0 & 0.4138\\ 0.4138 & 0\end{bmatrix},\qquad
  \nu_\pm=\pm0.4138,
\end{equation}
The corresponding eigenvectors are
\begin{equation}
  v_+=(1,1)^\top\ (\text{unstable}),\qquad v_-=(1,-1)^\top\ (\text{stable}),
  \label{eq:eigvec}
\end{equation}
so the unstable manifold is tangent to the diagonal and the stable manifold (the
separatrix) crosses the saddle with slope $-1$.

\begin{figure}[!htb]
  \centering
  \includegraphics[width=0.52\linewidth,alt={Phase portrait with stable corners at mutual abstention and mutual collaboration. A curve through the interior saddle, which lies close to the abstention corner, divides the square. Trajectories below the curve lead to abstention, and those above it lead to collaboration.}]{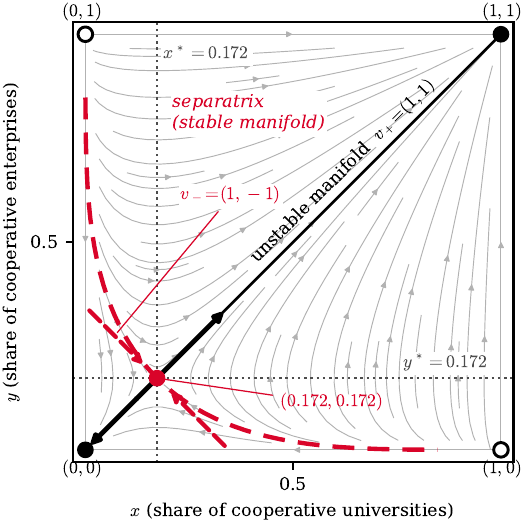}
  \caption{\textbf{At $P_r=0.3$, the stable manifold of the interior saddle separates the
two basins of attraction.} Grey curves: trajectories; dotted lines: nullclines;
black arrows: unstable manifold along the diagonal $x=y$; red dashed curve: stable
manifold, tangent to the direction $(1,-1)$.}
  \label{fig:saddle-eig}
\end{figure}

\paragraph{Step 5: separatrix and basins.}
The separatrix enters the saddle along $v_-$, emanates from the sources
$(1,0),(0,1)$, and partitions the square. Since the saddle sits near the origin, the
basin of $(1,1)$ is the larger one. The unstable manifold is the diagonal $x=y$.
Figure~\ref{fig:saddle-eig} records this local structure, matching the baseline
portrait (Figure~\ref{fig:prsweep}, panel~(b)).

\section{Deterministic stability calculations}
\label{app:deterministic}

This section derives the classification of equilibria stated in
Section~\ref{sec:equilibria} of the main text. It gives the Jacobian and the stability
of every equilibrium for every level of policy support below one ($s<1$) and under full support ($s=1$).
It then shows how the basin and the long run outcome change with the level of support.
It then applies these results to each of the four dynamical cases underlying
Table~\ref{tab:cases}. Section~\ref{app:critical} then
derives $\gamma$ as a function of $P_r$ \eqref{eq:affine} and the
critical risks used in Sections~\ref{sec:res-instruments} to~\ref{sec:res-welfare}.

To shorten the algebra, we group the terms of \eqref{eq:gapU} in $y$.
Since $-(1-y)(1-s)c_U=-(1-s)c_U+y(1-s)c_U$, the fitness difference of a university is
$f_U^{C}-f_U^{D}=\gamma_U\,y-\kappa_U$, where
\begin{equation}
  \gamma_U=\Pi_U-b_U+(1-s)c_U,\qquad \kappa_U=(1-s)c_U,
  \label{eq:effcoef}
\end{equation}
with $\Pi_U$ from \eqref{eq:Pi},
and likewise for enterprises. Here $\kappa_U$ is the search cost of a lone
cooperator and $\gamma_U-\kappa_U$ is the gain of a formed collaboration, so
$\gamma_X>\kappa_X$ is \eqref{eq:intcond-prim}. We write $\gamma^{0}$ for $\gamma$
without the state ($\theta=0$, $s=0$). The system \eqref{eq:Fx} and \eqref{eq:Hy}
becomes
\begin{equation}
  \dot x=x(1-x)\,(\gamma_U\,y-\kappa_U),\qquad \dot y=y(1-y)\,(\gamma_E\,x-\kappa_E),
  \label{eq:FxHy-short}
\end{equation}
the interior point \eqref{eq:interior} is $x^\ast=\kappa_E/\gamma_E$,
$y^\ast=\kappa_U/\gamma_U$, and it lies in the unit square exactly when
\begin{equation}
  \gamma_E>\kappa_E>0 \quad\text{and}\quad \gamma_U>\kappa_U>0.
  \label{eq:intcond}
\end{equation}

\subsection{The Jacobian matrix}
\label{app:jacobian}

Differentiating \eqref{eq:FxHy-short}, we obtain the Jacobian matrix
\begin{equation}
  J(x,y)=
  \begin{bmatrix}
    (1-2x)(\gamma_U y-\kappa_U) & \gamma_U\,x(1-x) \\[4pt]
    \gamma_E\,y(1-y)            & (1-2y)(\gamma_E x-\kappa_E)
  \end{bmatrix}.
  \label{eq:jacobian}
\end{equation}
At a vertex, since $x,y\in\{0,1\}$, we have $x(1-x)=y(1-y)=0$, so $J$ is diagonal and its entries are the
eigenvalues. At the interior point, both diagonal entries are zero.

\subsection{\texorpdfstring{Regime 1: partial or no policy support ($s<1$)}{Regime 1: partial or no policy support (s < 1)}}
\label{subsec:vertexstab}

A vertex is not hyperbolic when one of its eigenvalues is zero. When
$\kappa_U,\kappa_E>0$, the vertex Jacobians are
\begin{align*}
  J(0,0)&=\operatorname{diag}(-\kappa_U,-\kappa_E)
    &&\textbf{stable node},\\
  J(1,1)&=\operatorname{diag}(\kappa_U-\gamma_U,\,\kappa_E-\gamma_E)
    &&\text{stable iff \eqref{eq:intcond}},\\
  J(1,0)&=\operatorname{diag}(\kappa_U,\,\gamma_E-\kappa_E)
    &&\text{source / saddle},\\
  J(0,1)&=\operatorname{diag}(\gamma_U-\kappa_U,\,\kappa_E)
    &&\text{source / saddle}.
\end{align*}
So $(0,0)$ is a stable node for every parameter configuration, $(1,1)$ is a stable
node exactly under the condition for an interior equilibrium \eqref{eq:intcond}, and the
corners $(1,0)$ and $(0,1)$ never attract. At the interior point \eqref{eq:interior} the
diagonal of \eqref{eq:jacobian} is zero and
\begin{equation}
  J^\ast=
  \begin{bmatrix}
    0 & \gamma_U x^\ast(1-x^\ast) \\[2pt]
    \gamma_E y^\ast(1-y^\ast) & 0
  \end{bmatrix},
  \label{eq:jstar}
\end{equation}
so $\operatorname{tr}J^\ast=0$ and the eigenvalues are
\begin{equation}
  \nu_\pm=\pm\sqrt{\gamma_U\gamma_E\,x^\ast(1-x^\ast)\,y^\ast(1-y^\ast)},
  \label{eq:intlambda}
\end{equation}
which are real and of opposite sign. The interior point $(x^\ast,y^\ast)$ is therefore a \textbf{saddle}. When the interior equilibrium exists, Regime~1 is
therefore bistable coordination. The stable manifold of the saddle, called the
separatrix, divides the two basins.

\subsection{\texorpdfstring{Regime 2: full policy support ($s=1$)}{Regime 2: full policy support (s = 1)}}
\label{subsec:degenerate}

Under full policy support, $\kappa_U=\kappa_E=0$, the fitness difference loses its constant term,
$f_U^{C}(y)-f_U^{D}(y)=\gamma_U y$, and
\begin{equation}
  \dot x=x(1-x)\,\gamma_U\,y,\qquad \dot y=y(1-y)\,\gamma_E\,x.
  \label{eq:s0-dyn}
\end{equation}
Now $\dot x=0$ on $\{x=0\}\cup\{x=1\}\cup\{y=0\}$ and $\dot y=0$ on
$\{y=0\}\cup\{y=1\}\cup\{x=0\}$, so the \emph{entire} edges $x=0$ and $y=0$ are
lines of equilibria that are not isolated. The corners $(1,0)$ and $(0,1)$ belong
to these lines. When both coefficients are positive, the interior saddle
approaches the origin as the search costs tend to zero. At the origin
\begin{equation}
  J(0,0)=\operatorname{diag}(-\kappa_U,-\kappa_E)\big|_{\kappa=0}
        =\begin{bmatrix}0&0\\0&0\end{bmatrix}
\end{equation}
is the zero matrix, so $(0,0)$ is not hyperbolic and linearisation is inconclusive.
Stability must therefore be read off the nonlinear flow. For any interior $x,y\in(0,1)$ with
$\gamma_U,\gamma_E>0$, \eqref{eq:s0-dyn} gives $\dot x,\dot y>0$, so every interior
trajectory increases monotonically to $(1,1)$. Hence $(0,0)$ is no longer an attractor. It is one point of the lines of
equilibria on the axes, and every trajectory that starts in the interior near it
moves away from it. The vertex
$(1,1)$ remains hyperbolic with $J(1,1)=\operatorname{diag}(-\gamma_U,-\gamma_E)$, and it is a
stable node that attracts the whole open square. Thus full policy support removes dependence on the interior initial state
when both coefficients are positive.

When the parties are symmetric with $\gamma_U=\gamma_E=\gamma<0$, both cooperation
shares decrease, but they do not generally converge to $(0,0)$. Dividing
the two equations in \eqref{eq:s0-dyn} shows that
$ (1-y)/(1-x)=(1-y_0)/(1-x_0) $ is constant along an interior trajectory.
Consequently,
\begin{equation}
 (x_\infty,y_\infty)=
 \begin{cases}
 ((x_0-y_0)/(1-y_0),\,0), & x_0>y_0,\\
 (0,\,(y_0-x_0)/(1-x_0)), & y_0>x_0,\\
 (0,0), & x_0=y_0.
 \end{cases}
 \label{eq:policy-negative-limit}
\end{equation}
At least one population therefore ceases to cooperate and the frequency
of formed collaborations tends to zero. When $\gamma=0$, the vector field
is zero and every population state is an equilibrium.

\subsection{Partial policy support}
\label{subsec:graded}

The two regimes describe the extremes of policy support. This subsection shows how the
dynamics change between them. Throughout, we write $g_X=\Pi_X-b_X$ for the gain of a formed
collaboration of party $X$, which does not depend on $s$, so that
$\gamma_X=g_X+\kappa_X$ with $\kappa_X=(1-s)c_X$.

\begin{proposition}
\label{prop:graded}
Let $g_U,g_E>0$ and $c_U,c_E>0$.
\begin{enumerate}
\item[(i)] For every $s<1$, the interior saddle $(x^\ast,y^\ast)$ of \eqref{eq:interior}
moves strictly towards $(0,0)$ as $s$ rises, and it reaches $(0,0)$ as $s\to1$.
\item[(ii)] If $s_1<s_2\le1$, every interior initial state that converges to $(1,1)$ at
$s_1$ also converges to $(1,1)$ at $s_2$. The basin of mutual collaboration therefore
grows with the level of policy support.
\item[(iii)] Let the two sides have the same parameter values, $Z_U=Z_E=Z$, and let
exploration be rare. For large $\beta Z$, mutual collaboration is selected in the long run
exactly when
\begin{equation}
  s>1-\frac{\Pi-b}{c}.
  \label{eq:s-longrun}
\end{equation}
\end{enumerate}
\end{proposition}

\noindent\textit{Proof.} \emph{(i)} By \eqref{eq:interior},
$x^\ast=\kappa_E/(g_E+\kappa_E)$. Differentiating with respect to $\kappa_E$ gives
\begin{equation}
  \frac{\partial x^\ast}{\partial\kappa_E}=\frac{g_E}{(g_E+\kappa_E)^2}>0 .
\end{equation}
Since $\kappa_E=(1-s)c_E$ falls strictly as $s$ rises and $g_E$ does not depend on $s$,
$x^\ast$ falls strictly as $s$ rises. As $s\to1$, $\kappa_E\to0$ and therefore
$x^\ast\to0$. The same argument applies to $y^\ast$.

\emph{(ii)} Write the right hand side of \eqref{eq:Fx} and \eqref{eq:Hy} as
$F_s(x,y)=(F_{s,1},F_{s,2})$. Its off diagonal derivatives are
\begin{equation}
  \frac{\partial F_{s,1}}{\partial y}=x(1-x)\,(g_U+\kappa_U)\ge0,\qquad
  \frac{\partial F_{s,2}}{\partial x}=y(1-y)\,(g_E+\kappa_E)\ge0 ,
\end{equation}
so the system is cooperative on the unit square. For $s_1<s_2$, the loss term
$-(1-y)(1-s)c_U$ in $F_{s,1}$ is larger at $s_2$ than at $s_1$, and the same holds for
$F_{s,2}$. Hence $F_{s_2}\ge F_{s_1}$ componentwise on the square. By the comparison
theorem of Kamke for cooperative systems, the solutions from the same initial state then
satisfy $\phi_{s_2}(t)\ge\phi_{s_1}(t)$ componentwise for all $t\ge0$. Every solution
also satisfies $\phi_{s_2}(t)\le(1,1)$. If $\phi_{s_1}(t)\to(1,1)$, the solution
$\phi_{s_2}(t)$ therefore lies between $\phi_{s_1}(t)$ and $(1,1)$ and converges to
$(1,1)$ as well.

\emph{(iii)} By Proposition~\ref{prop:longrun}, mutual collaboration is selected in the
long run when $\gamma-2\kappa>0$. Inserting $\gamma=g+\kappa$ gives
\begin{equation}
  \gamma-2\kappa=g-\kappa=\Pi-b-(1-s)c>0 .
\end{equation}
Dividing by $c>0$ keeps the direction of the inequality and gives \eqref{eq:s-longrun}.
$\square$

\begin{figure}[!htb]
  \centering
  \includegraphics[width=\textwidth,alt={Three line graphs against the level of policy support. Basin area and time near collaboration rise with support, and the time to leave abstention falls by many orders of magnitude. At the highest risk, most of the rise occurs close to full support.}]{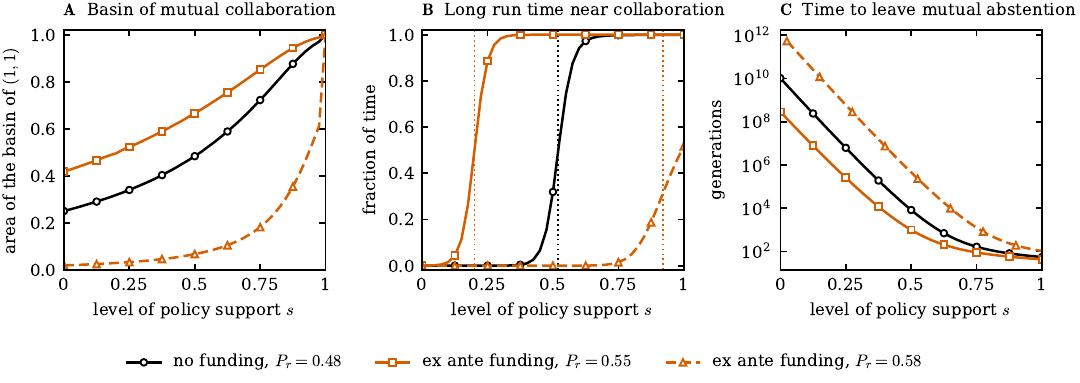}
  \caption{\textbf{Partial policy support enlarges the basin of mutual collaboration gradually, and it secures long run collaboration well before the search cost is fully removed.} (A)~Area of the basin of $(1,1)$ in the replicator dynamics. (B)~Long run fraction of time in states where more than half of each population cooperates. Dotted vertical lines: threshold level of support from Equation~\eqref{eq:s-longrun}. (C)~Expected number of generations needed to reach this region from mutual abstention. Values above $10^{12}$ generations are not shown. Parameters: $Z_U=Z_E=100$, $\beta=1$, $\mu=0.01$; $b=4$, $c=0.5$, $c'=2$, $r=3$ and $\eta=0$ for both parties; $\theta=2$, $\sigma=1$ and $\alpha=0.5$ in the funded cases.}
  \label{fig:graded}
\end{figure}

The threshold \eqref{eq:s-longrun} lies below one whenever mutual collaboration is
stable ($\Pi>b$). It is zero or negative when the gain of a formed collaboration already
exceeds the search cost, in which case no support is needed for long run selection. In
the three cases of Figure~\ref{fig:graded}, the gain of a formed collaboration is
$0.24$, $0.40$ and $0.04$, so the threshold is $0.52$, $0.20$ and $0.92$. The height
\eqref{eq:escape-height} that governs the time to leave mutual abstention is
$\beta Z\kappa^2/(g+\kappa)$. It rises with $\kappa$, so it falls continuously as the
level of support rises and vanishes under full support.

\subsection{The four dynamical cases, step by step}
\label{subsec:case-stability}

Each scenario of Section~\ref{sec:special} inherits the results above. We read its
$(\gamma,\kappa)$ from \eqref{eq:effcoef}, insert them into the interior point
\eqref{eq:interior} and into the vertex Jacobians, and read off the type. The five
scenarios I to V of Table~\ref{tab:cases} reduce to four dynamical cases, because
Scenarios~III and IV share the same $(\gamma,\kappa)$ structure and differ only in the
value of $\Phi$. We use the symmetric numbers \eqref{eq:params} at $P_r=0.3$, which give
$\gamma^{0}=2.9$ and $c=0.5$ (Section~\ref{app:numbers}). The funded scenarios add
$\Phi=1.00$ under ex ante funding ($\sigma=1$) and $\Phi=0.70$ under ex post funding
($\sigma=0$). Figure~\ref{fig:instruments} draws the phase
portraits of Scenarios I to IV, and Section~\ref{app:numbers-values} draws those of Scenario V.
The baseline recovers the pure game between $U$ and $E$ of
Table~\ref{tab:pure}, obtained from Table~\ref{tab:payoff} by switching off both
state mechanisms.

\begin{table}[!htb]
  \centering
  \caption{The pure game between $U$ and $E$, recovered from Table~\ref{tab:payoff} at
    $\theta=0,\,s=0$, that is, without state intervention. As in Table~\ref{tab:payoff},
    the first entry in each cell is the payoff to the university.}
  \label{tab:pure}
  \begin{tabular}{c c c}
    \toprule
     & Enterprise: $C$ & Enterprise: $D$ \\
    \midrule
    University: $C$ & $\big((1-P_r)r_U b_U-c_U',\; (1-P_r)r_E b_E-c_E'\big)$ & $\big(b_U-c_U,\; b_E\big)$ \\
    University: $D$ & $\big(b_U,\; b_E-c_E\big)$ & $\big(b_U,\; b_E\big)$ \\
    \bottomrule
  \end{tabular}
\end{table}

\paragraph{Scenario I, baseline ($\theta=0,\,s=0$): bistable.}
\emph{(i)}~\eqref{eq:effcoef} gives $\gamma=\gamma^{0}=2.9$, $\kappa=(1-0)c=0.5$.
\emph{(ii)}~the interior point \eqref{eq:interior} is $y^\ast=\kappa/\gamma=0.5/2.9=0.172\in(0,1)$,
so the interior equilibrium exists. \emph{(iii)}~inserting into Regime~1
(Section~\ref{subsec:vertexstab}),
$J(0,0)=\operatorname{diag}(-\kappa,-\kappa)=\operatorname{diag}(-0.5,-0.5)$ (stable
node), $J(1,1)=\operatorname{diag}(\kappa-\gamma,\kappa-\gamma)=\operatorname{diag}(-2.4,-2.4)$
(stable node), and the interior point is a saddle by \eqref{eq:intlambda}.
\emph{(iv)}~hence \textbf{bistable}. Section~\ref{app:worked} works out the full
solution for trajectories.

\paragraph{Scenario II, policy support only ($\theta=0,\,s=1$): no interior equilibrium.}
\emph{(i)}~\eqref{eq:effcoef} gives $\gamma=\gamma^{0}-c=2.4$, $\kappa=(1-1)c=0$.
\emph{(ii)}~since $\kappa=0$ the interior point \eqref{eq:interior} is $y^\ast=0$, so
there is no interior equilibrium and Regime~2 applies (Section~\ref{subsec:degenerate}).
\emph{(iii)}~inserting into \eqref{eq:s0-dyn}, $J(0,0)$ is the zero matrix
(not hyperbolic) while $J(1,1)=\operatorname{diag}(-\gamma,-\gamma)=\operatorname{diag}(-2.4,-2.4)$
is a stable node. Because $f_U^{C}-f_U^{D}=2.4\,y>0$ and $f_E^{C}-f_E^{D}=2.4\,x>0$ on the interior, every interior
trajectory flows to $(1,1)$. \emph{(iv)}~hence $(1,1)$ attracts the whole interior
whenever $\gamma=2.4>0$.

\paragraph{Scenarios III and IV, funding only ($\theta>0,\,s=0$): bistable, smaller basin of mutual abstention.}
\emph{(i)}~\eqref{eq:effcoef} gives $\gamma=\gamma^{0}+\Phi$ and $\kappa=c=0.5$, that is
$\gamma=3.9$ under ex ante funding (III) and $\gamma=3.6$ under ex post funding (IV).
\emph{(ii)}~the interior point moves toward the origin, to
$y^\ast=0.5/3.9=0.128$ (III) and $y^\ast=0.5/3.6=0.139$ (IV). Both lie below the
baseline value $0.172$. \emph{(iii)}~Regime~1 gives $J(0,0)=\operatorname{diag}(-0.5,-0.5)$
and $J(1,1)=\operatorname{diag}(0.5-\gamma,\,0.5-\gamma)$, which is
$\operatorname{diag}(-3.4,-3.4)$ (III) and $\operatorname{diag}(-3.1,-3.1)$ (IV).
\emph{(iv)}~still \textbf{bistable}, but $(1,1)$ is more strongly attracting and its basin is
larger than in the baseline. The increase is larger under ex ante funding.

\paragraph{Scenario V, mixed intervention ($\theta>0,\,s=1$): no interior equilibrium.}
\emph{(i)}~\eqref{eq:effcoef} gives $\gamma=\gamma^{0}+\Phi-c=3.4$ (with $\sigma=1$), $\kappa=0$.
\emph{(ii)} and \emph{(iii)}~with $\kappa=0$ this is Regime~2 exactly as in Scenario~II.
\emph{(iv)}~hence $(1,1)$ attracts the whole interior, and $\gamma>0$ holds up to
the same critical risk as under ex ante funding (III), the largest of the five
scenarios (Section~\ref{app:critical}).

\subsection{Critical risks in closed form}
\label{app:critical}

For funding with guaranteed fraction $\sigma$, inserting the expected
payoff \eqref{eq:Pi} into \eqref{eq:intcond-prim} gives the stability condition
\begin{equation}
  (1-P_r)\,r b+\theta q\,[1-P_r(1-\sigma)]+\eta\sigma\theta q > b+(1+\eta)c'.
  \label{eq:sigma-star}
\end{equation}

The formulas below concern symmetric parties. With an uneven split, the party
with the smaller fund share loses stability first, so $q$ below is the fund share
of that party, $\min(\alpha,1-\alpha)$. For asymmetric parties,
apply the stability condition separately to each party using its own
parameters and fund share, and take the smaller critical risk.

\paragraph{$\gamma$ as a function of risk.} Inserting \eqref{eq:Pi} with
$\Phi=\theta q[1-P_r(1-\sigma)]$ into \eqref{eq:effcoef},
\begin{align}
  \gamma(P_r)&=(1-P_r)rb-b-(1+\eta)c'+\eta\sigma\theta q+c+\theta q\big[1-P_r(1-\sigma)\big]-sc \notag\\
                      &=\big[rb-b-(1+\eta)c'+c-sc+\theta q(1+\eta\sigma)\big]-\big[rb+\theta q(1-\sigma)\big]P_r ,
  \label{eq:affine}
\end{align}
while $\kappa=(1-s)c$ contains no $P_r$. Since $rb+\theta q(1-\sigma)>0$, $\gamma(P_r)$
is strictly decreasing in $P_r$, so $\gamma(P_r)>\kappa$ holds exactly for $P_r$ below
the value at which the two are equal. Subtracting $\kappa$ from the first bracket,
the terms in $c$ cancel and this value is \eqref{eq:threshold-generic}.

\paragraph{The critical risks of the five scenarios.} The critical risk of each scenario
is the value of $P_r$ at which $(1,1)$ loses stability, that is, where
$\gamma(P_r)$ meets $\kappa$. We apply \eqref{eq:threshold-generic} with $\theta q=0$
in the unfunded scenarios. In the funded scenarios, the coefficient
$rb+\theta q(1-\sigma)$ equals $rb$ under ex ante funding ($\sigma=1$) and
$rb+\theta q$ under ex post funding ($\sigma=0$). The table collects the results for
zero financing costs. A positive financing cost replaces $c'$ by $(1+\eta)c'$ in every
row and adds $\eta\theta q$ to the numerator of the ex ante and mixed rows.
\begin{center}
\small
\begin{tabular}{clcc}
  \toprule
   & Scenario & $\kappa$ & critical risk \\
  \midrule
  I   & No state (baseline)   & $c$ & $\big(rb-b-c'\big)/rb$ \\
  II  & Policy support only   & $0$ & $\big(rb-b-c'\big)/rb$ \\
  III & Funding only, ex ante & $c$ & $\big(rb-b-c'+\theta q\big)/rb$ \\
  IV  & Funding only, ex post & $c$ & $\big(rb-b-c'+\theta q\big)/\big(rb+\theta q\big)$ \\
  V   & Mixed intervention    & $0$ & $\big(rb-b-c'+\theta q\big)/rb$ \\
  \bottomrule
\end{tabular}
\end{center}
The search cost $c$ cancels from every row. For a general guaranteed fraction $\sigma$ the funded scenarios
share one critical risk,
\begin{equation}
  P^{\mathrm{base}}=P^{\mathrm{pol}}=1-\frac{b+(1+\eta)c'}{rb},\qquad
  P^{\mathrm{fund}}=P^{\mathrm{mix}}=\frac{rb-b-(1+\eta)c'+\theta q(1+\eta\sigma)}{rb+\theta q(1-\sigma)},
  \label{eq:four-thresholds}
\end{equation}
which is the root in $P_r$ of \eqref{eq:sigma-star}. Scenarios III and V take its
$\sigma=1$ value, and Scenario IV takes its $\sigma=0$ value. The search cost
therefore does not move the critical risk. Scenarios I and II coincide, and so do
the funded scenarios with and without policy support. The search cost acts on the
basin rather than on the critical risk. Funding always tolerates more risk than the
unfunded scenarios,
\begin{equation}
  P^{\mathrm{fund}}>P^{\mathrm{pol}}
  \iff \theta q\big[\sigma(1+\eta)\,rb+(1-\sigma)\big(b+(1+\eta)c'\big)\big]>0 ,
  \label{eq:crossing}
\end{equation}
which follows from multiplying out the two fractions in \eqref{eq:four-thresholds}.
This condition holds for every $\theta q>0$.

\paragraph{The design derivatives.} The remaining results of this subsection concern
zero financing costs ($\eta=0$), at which \eqref{eq:four-thresholds} reduces to
$P^{\mathrm{fund}}=(rb-b-c'+\theta q)/[rb+\theta q(1-\sigma)]$.
Section~\ref{subsec:timing} treats positive financing costs.
Differentiating $P^{\mathrm{fund}}$ with respect to $\sigma$ and to $q$,
\begin{equation}
  \frac{\partial P^{\mathrm{fund}}}{\partial\sigma}
    =\frac{\theta q\,\big(rb-b-c'+\theta q\big)}{\big[rb+\theta q(1-\sigma)\big]^{2}},
  \qquad
  \frac{\partial P^{\mathrm{fund}}}{\partial q}
    =\frac{\theta\big[\sigma\,rb+(1-\sigma)(b+c')\big]}{\big[rb+\theta q(1-\sigma)\big]^{2}} .
  \label{eq:design-derivs}
\end{equation}
For $\theta>0$ and $q>0$, both are strictly positive whenever $rb>b+c'$, that is, whenever collaboration
is advantageous at zero risk, and the same holds for $P^{\mathrm{mix}}$. Since
$q=\min(\alpha,1-\alpha)\le\tfrac12$ with equality only at $\alpha=\tfrac12$,
monotonicity in $q$ makes the even split the unique maximiser. The difference
between the ex ante and the ex post critical risk,
\begin{equation}
  P^{\mathrm{fund}}\big|_{\sigma=1}-P^{\mathrm{fund}}\big|_{\sigma=0}
   =\frac{\theta q\,\big(rb-b-c'+\theta q\big)}{rb\,\big(rb+\theta q\big)},
  \label{eq:timing-gap}
\end{equation}
is the width of the range of risk in which only ex ante funding sustains
collaboration. It is positive for every $\theta q>0$ when $rb>b+c'$ and
increases with $\theta q$. At $\theta q=1$, it equals $7/156\approx0.045$.

\paragraph{The excess promotion band.} Under symmetry and $\lambda=1$, the welfare threshold is
$P^{W}=1-(b+c')/rb$ (Section~\ref{app:welfare}), which already equals
$P^{\mathrm{pol}}$. Policy support alone therefore stops exactly at the welfare threshold. For the
funded scenarios,
\begin{equation}
  P^{\mathrm{fund}}-P^{W}
   =\frac{\theta q\big[\sigma\,rb+(1-\sigma)(b+c')\big]}{rb\,\big[rb+\theta q(1-\sigma)\big]},
  \label{eq:overpromotion}
\end{equation}
strictly positive for every $\theta q>0$. Under ex ante funding ($\sigma=1$), the
band is $\theta q/rb$. Under ex post funding ($\sigma=0$), it is
$\theta q(b+c')/[rb(rb+\theta q)]$.

\paragraph{Numerical check.} At $rb=12$, $b=4$, $c'=2$, $c=0.5$, $\theta=2$ and
$\alpha=0.5$ ($\theta q=1$), the table gives $1-6/12=1/2$ for Scenarios I and II,
$7/12\approx0.583$ for Scenarios III and V, and $7/13\approx0.538$ for Scenario IV.
The excess promotion band \eqref{eq:overpromotion} is $1/12\approx0.083$ under ex ante
funding and $6/(12\times13)=1/26\approx0.038$ under ex post funding.

\subsection{Split of the fund between parties that differ}
\label{subsec:split}

This subsection derives the split of the fund that gives the highest critical risk when
the two parties differ. Applying the stability condition \eqref{eq:sigma-star} to party
$X\in\{U,E\}$ with its own parameters and its own fund share $q_X$ ($q_E=\alpha$ and
$q_U=1-\alpha$) gives the critical risk of that party,
\begin{equation}
  P_X(q_X)=\frac{r_Xb_X-b_X-(1+\eta_X)c_X'+\theta q_X(1+\eta_X\sigma)}{r_Xb_X+\theta q_X(1-\sigma)} .
  \label{eq:party-risk}
\end{equation}

\emph{Step 1: each critical risk rises with the share of its party.} Differentiating
\eqref{eq:party-risk} with respect to $q_X$ gives
\begin{equation}
  \frac{\partial P_X}{\partial q_X}
  =\frac{\theta\big[\sigma(1+\eta_X)\,r_Xb_X+(1-\sigma)\big(b_X+(1+\eta_X)c_X'\big)\big]}
        {\big[r_Xb_X+\theta q_X(1-\sigma)\big]^{2}} ,
\end{equation}
which is positive for every $\theta>0$. As $\alpha$ rises, $P_E(\alpha)$ therefore
increases and $P_U(1-\alpha)$ decreases.

\emph{Step 2: the best split equalises the two critical risks.} Mutual collaboration is
stable when both parties meet their stability conditions, so the critical risk of the
game is $\min\{P_U(1-\alpha),\,P_E(\alpha)\}$. By Step 1, this minimum is largest at the
split $\alpha^\ast$ at which the two critical risks are equal, provided such a split
exists in $[0,1]$. Otherwise the best split is $\alpha^\ast=0$ or $\alpha^\ast=1$,
whichever gives the larger minimum.

\emph{Step 3: closed form under ex ante funding.} At $\sigma=1$ the denominators of
\eqref{eq:party-risk} equal $r_Xb_X$, so
$P_X=P_X^{0}+w_X\theta q_X$, where $P_X^{0}=1-[b_X+(1+\eta_X)c_X']/(r_Xb_X)$ is the
critical risk of party $X$ without the state and $w_X=(1+\eta_X)/(r_Xb_X)$ is the rise
in its critical risk per unit of transfer. Setting
$P_U^{0}+w_U\theta(1-\alpha)=P_E^{0}+w_E\theta\alpha$ and solving for $\alpha$ gives
\begin{equation}
  \alpha^\ast=\frac{P_U^{0}-P_E^{0}+w_U\theta}{\theta\,(w_U+w_E)},
  \qquad
  P^\ast=\frac{w_EP_U^{0}+w_UP_E^{0}+\theta w_Uw_E}{w_U+w_E},
  \label{eq:alpha-star}
\end{equation}
where $P^\ast$ is the critical risk at this split. For identical parties
$\alpha^\ast=1/2$. In general, $\alpha^\ast>1/2$ exactly when
$P_E(1/2)<P_U(1/2)$, that is, when the enterprise loses its stability condition first
under an even split. The fund therefore moves towards the party whose stability
condition fails at the lower risk. For $\sigma<1$, the condition
$P_U(1-\alpha)=P_E(\alpha)$ becomes a quadratic equation in $\alpha$, and Step 2 shows
that it has at most one root in $[0,1]$.

\emph{Numerical example.} Let universities have the lower return as in
Figure~\ref{fig:phase} ($r_U=2.5$, $c_U=0.3$), with $\theta=2$, $\sigma=1$ and zero
financing costs. Then $P_U^{0}=0.4$, $P_E^{0}=0.5$, $w_U=0.1$ and $w_E=1/12$, so
\eqref{eq:alpha-star} gives $\alpha^\ast=3/11\approx0.27$ and $P^\ast=6/11\approx0.545$.
Universities thus receive about three quarters of the fund. An even split gives the
critical risk $0.500$, set by universities, so moving funding towards the party with the
lower return raises the critical risk by about $0.045$.

\subsection{Payment timing at a fixed expected expenditure}
\label{subsec:timing}

The comparisons above hold the committed amount $\theta$ fixed, so a larger guaranteed
fraction also raises the expected expenditure \eqref{eq:expenditure}. This subsection
holds the expected expenditure $E$ fixed instead. The committed amount is then
$\theta=E/[1-P_r(1-\sigma)]$, and we write
\begin{equation}
  a(\sigma)=\frac{\sigma\theta}{E}=\frac{\sigma}{1-P_r(1-\sigma)}
  \label{eq:adv-share}
\end{equation}
for the share of the expected expenditure that is paid in advance. It equals $0$ under
ex post funding and $1$ under ex ante funding.

\begin{proposition}
\label{prop:timing}
Fix the expected expenditure $E$ per formed collaboration and the split $\alpha$.
\begin{enumerate}
\item[(i)] The expected payoff of party $X$ in a formed collaboration is
\begin{equation}
  \Pi_X=(1-P_r)r_Xb_X-(1+\eta_X)c_X'+q_XE\big[1+\eta_X\,a(\sigma)\big].
  \label{eq:Pi-E}
\end{equation}
\item[(ii)] If $\eta_U=\eta_E=0$, the replicator dynamics and the stochastic dynamics
in finite populations do not depend on the guaranteed fraction $\sigma$.
\item[(iii)] If $\eta_X>0$ and $P_r<1$, then $\Pi_X$ rises strictly with $\sigma$. For two
sides with the same parameter values, the critical risk under ex ante funding exceeds
that under ex post funding by $\eta qE/rb$.
\end{enumerate}
\end{proposition}

\noindent\textit{Proof.} \emph{(i)} By \eqref{eq:Phi}, $\Phi_X=q_XE$. By
\eqref{eq:adv-share}, the advance part of the transfer to party $X$ is
$\sigma q_X\theta=q_XE\,a(\sigma)$. Inserting both into \eqref{eq:Pi} gives
\begin{equation}
  \Pi_X=(1-P_r)r_Xb_X+q_XE-c_X'-\eta_X\big[c_X'-q_XE\,a(\sigma)\big],
\end{equation}
and collecting the terms in $c_X'$ and in $q_XE$ gives \eqref{eq:Pi-E}.

\emph{(ii)} With $\eta_X=0$, \eqref{eq:Pi-E} contains no $\sigma$. The replicator
dynamics \eqref{eq:Fx} and \eqref{eq:Hy} depend on funding only through $\Pi_U$ and
$\Pi_E$. The transition probabilities of Section~\ref{subsec:fin-trans} depend on the
same fitness differences. Neither therefore depends on $\sigma$.

\emph{(iii)} Differentiating \eqref{eq:adv-share} with respect to $\sigma$,
\begin{equation}
  a'(\sigma)=\frac{\big[1-P_r(1-\sigma)\big]-\sigma P_r}{\big[1-P_r(1-\sigma)\big]^2}
  =\frac{1-P_r}{\big[1-P_r(1-\sigma)\big]^2}>0
\end{equation}
for $P_r<1$. Since $\eta_Xq_XE>0$, \eqref{eq:Pi-E} rises strictly with $\sigma$. For the
critical risks, set $\Pi=b$ in \eqref{eq:Pi-E}. Under ex ante funding, $a=1$ and
\begin{equation}
  (1-P_r)rb=b+(1+\eta)c'-qE(1+\eta)
  \quad\Longleftrightarrow\quad
  P_r=\frac{rb-b-(1+\eta)c'+qE(1+\eta)}{rb}.
\end{equation}
Under ex post funding, $a=0$ and the same steps give
$P_r=[rb-b-(1+\eta)c'+qE]/rb$. Subtracting the second value from the first gives
$\eta qE/rb$. $\square$

Proposition~\ref{prop:timing} explains Figure~\ref{fig:timing}(A). At $E=2$ and
$q=1/2$, the difference between ex ante and ex post funding is $\eta/12$, that is $0$,
$0.017$ and $0.042$ for the three financing costs. For intermediate guaranteed fractions,
the share $a(\sigma)$ depends on $P_r$, and we compute the critical risk as the root in
$P_r$ of $\Pi=b$ numerically.

\paragraph{The two effects at a fixed committed amount.} At a fixed committed amount
$\theta$, the critical risks of ex ante and ex post funding follow from
\eqref{eq:four-thresholds}. We write $N=rb-b-(1+\eta)c'$. Adding and subtracting
$(N+\theta q)/rb$, their difference splits into two parts,
\begin{equation}
  \frac{N+\theta q(1+\eta)}{rb}-\frac{N+\theta q}{rb+\theta q}
  =\underbrace{\frac{\eta\theta q}{rb}}_{\text{financing}}
  +\underbrace{\frac{\theta q\,(N+\theta q)}{rb\,(rb+\theta q)}}_{\text{expenditure}} .
  \label{eq:timing-split}
\end{equation}
The first part is the difference of Proposition~\ref{prop:timing} at $E=\theta$. It comes
from the financing cost saved by the advance. The second part is
\eqref{eq:timing-gap} with $c'$ replaced by $(1+\eta)c'$. It comes from the larger
expected expenditure of ex ante funding. At $\theta=2$, $q=1/2$ and $\eta=0.5$, the two
parts are $0.042$ and $0.038$, which together give the gap of
Figure~\ref{fig:timing}(B).

\section{Welfare derivation}
\label{app:welfare}

We derive the expected welfare in \eqref{eq:welfare-closed} and the
threshold used in Section~\ref{sec:res-welfare}.

\subsection{Total payoff and state expenditure}
\label{subsec:welfare-terms}

Under random matching, the four action pairs (university, enterprise) occur
with probabilities
\begin{equation}
 \begin{aligned}
 (C,C)&\colon\ xy, & (C,D)&\colon\ x(1-y),\\
 (D,C)&\colon\ (1-x)y, & (D,D)&\colon\ (1-x)(1-y).
 \end{aligned}
 \label{eq:cellprob}
\end{equation}
With $B$ and $G$ as in Section~\ref{sec:equilibria}, a collaborating pair
receives the expected transfer $\Phi_E+\Phi_U=\theta[1-P_r(1-\sigma)]$ in total.
Summing the parties' expected payoffs in Table~\ref{tab:payoff} gives
\begin{align}
 T(x,y)&=B(1-xy)+xy\big[\Phi_E+\Phi_U+G\big]\notag\\
 &\quad-(1-s)c_Ey(1-x)-(1-s)c_Ux(1-y).
 \label{eq:Tterm}
\end{align}
The state pays the expected fund transfer to collaborating pairs and the operating cost
of policy support, which lowers the search cost of an unanswered approach from $c$ to
$(1-s)c$:
\begin{equation}
 K(x,y)=xy(\Phi_E+\Phi_U)+ms.
 \label{eq:Kterm}
\end{equation}
Setting $s=0$ removes the operating cost of support, but does not remove funding.

\subsection{The reduced welfare}
\label{subsec:welfare-reduced}

Here, $G$ is the combined payoff of a collaborating pair before transfers.
The operating cost $ms$ is paid to run the support service, so it is a cost to society
and not a transfer to the parties. Inserting the preceding terms into $W=T-\lambda K$ yields
\begin{equation}
 W(x,y)=B+xy\big[G-B+(1-\lambda)(\Phi_E+\Phi_U)\big]
 -(1-s)\big[c_Ey(1-x)+c_Ux(1-y)\big]-\lambda ms.
 \label{eq:welfare-lambda}
\end{equation}
At $\lambda=1$, transfers cancel and this reduces to
\eqref{eq:welfare-closed}. Funding affects welfare only through the population state
reached. Policy support also lowers the search cost lost on unanswered approaches, and its
operating cost is a real cost. At $\lambda>1$, welfare at each state is
lower by $(\lambda-1)K$ than when a unit of public funding costs one unit.

\paragraph{Positive financing costs.} With $\eta_X>0$, a formed collaboration also bears
the financing cost $\eta_X(c_X'-\sigma q_X\theta)$ of each party. If the state itself
finances its advance at no extra cost, the term $\eta_X\sigma q_X\theta$ is a saving for
society, and $G$ rises by $\sigma\theta[\alpha\eta_E+(1-\alpha)\eta_U]$ while falling by
$\eta_Ec_E'+\eta_Uc_U'$. Advance payment then raises the welfare of a formed
collaboration as well as its stability. The main text sets $\eta_X=0$ in the welfare
analysis so that funding remains a pure transfer.

\subsection{Symmetric worked example}
\label{subsec:welfare-num}

With \eqref{eq:params}, $\lambda=1$ and no policy support, $B=8$, $G=24(1-P_r)-4$, and
\begin{equation}
 W(x,y)=8+12(1-2P_r)xy-0.5\big[y(1-x)+x(1-y)\big].
 \label{eq:welfare-num}
\end{equation}
The corner values are
\begin{equation}
 W(0,0)=8,\quad W(1,1)=20-24P_r,\quad W(1,0)=W(0,1)=7.5.
 \label{eq:welfare-corners}
\end{equation}
Since welfare is bilinear, its maximum on the square occurs at a corner.
Mutual collaboration is the unique optimum below $P_r=1/2$, while
mutual abstention is the unique optimum above it. The two tie at the
threshold. Their difference is $W(1,1)-W(0,0)=12(1-2P_r)$.

More generally, at $\lambda=1$, collaboration yields higher welfare than
abstention exactly when $G>B$. Under symmetry this becomes
$(1-P_r)rb>b+c'$, the baseline stability condition. Hence
$P^W=1-(b+c')/rb=P^{\mathrm{base}}$.
Section~\ref{app:critical} derives the difference between this welfare
threshold and the funded critical risk.

\section{Stochastic dynamics in finite populations}
\label{app:finite}

This section gives the finite population model of Section~\ref{sec:finite-method}
in full. It derives the transition probabilities, explains how the stationary
distribution and the escape times are computed and proves the condition for long run
selection. It then reports the numerical checks and the additional results cited in
Section~\ref{sec:finite}.

\subsection{Transition probabilities}
\label{subsec:fin-trans}

We write $\Delta_U(j)$ for the fitness difference \eqref{eq:gapU} of a university
evaluated at $y=j/Z_E$, and $\Delta_E(i)$ for \eqref{eq:gapE} evaluated at
$x=i/Z_U$. In the notation of \eqref{eq:effcoef},
\begin{equation}
  \Delta_U(j)=\gamma_U\,\frac{j}{Z_E}-\kappa_U,\qquad
  \Delta_E(i)=\gamma_E\,\frac{i}{Z_U}-\kappa_E .
  \label{eq:fin-gaps}
\end{equation}
The imitation probability \eqref{eq:fermi} is $\mathcal{F}(z)=[1+e^{-\beta z}]^{-1}$,
where $z$ is the fitness of the model minus that of the focal organisation. It
satisfies $\mathcal{F}(z)+\mathcal{F}(-z)=1$ and
$\mathcal{F}(z)/\mathcal{F}(-z)=e^{\beta z}$.

The number of cooperative universities rises from $i$ to $i+1$ in two ways, and both
require that the university population is chosen, which happens with probability
$1/2$. An imitation event occurs with probability $1-\mu$ and raises $i$ when three
things happen:
\begin{itemize}
  \item the focal university plays $D$ (probability $(Z_U-i)/Z_U$);
  \item the model plays $C$ (probability $i/(Z_U-1)$);
  \item the focal university switches (probability $\mathcal{F}(\Delta_U(j))$).
\end{itemize}
An exploration event occurs with probability $\mu$ and raises $i$ when the chosen
university plays $D$ (probability $(Z_U-i)/Z_U$). Multiplying along each branch and
adding the two branches gives
\begin{equation}
  T_U^{+}(i,j)=\frac12\left[(1-\mu)\,\frac{Z_U-i}{Z_U}\,\frac{i}{Z_U-1}\,
  \mathcal{F}\big(\Delta_U(j)\big)+\mu\,\frac{Z_U-i}{Z_U}\right].
  \label{eq:Tplus}
\end{equation}
For a decrease, a cooperative focal university imitates a model playing $D$, or a
cooperative university explores. The same argument then gives
\begin{equation}
  T_U^{-}(i,j)=\frac12\left[(1-\mu)\,\frac{i}{Z_U}\,\frac{Z_U-i}{Z_U-1}\,
  \mathcal{F}\big(-\Delta_U(j)\big)+\mu\,\frac{i}{Z_U}\right].
  \label{eq:Tminus}
\end{equation}
The probabilities $T_E^{\pm}(i,j)$ for enterprises follow by replacing $i$, $Z_U$ and
$\Delta_U(j)$ with $j$, $Z_E$ and $\Delta_E(i)$. The system stays in
$(i,j)$ with the remaining probability $1-T_U^{+}-T_U^{-}-T_E^{+}-T_E^{-}$. Each state
therefore moves only to its four neighbours $(i\pm1,j)$ and $(i,j\pm1)$. At the four
corners no organisation can be imitated, so the system leaves a corner only through
exploration.

The gradient of selection shown in Figure~\ref{fig:finite-examples} is the expected
change in the numbers of cooperators in one step,
\begin{equation}
  G(i,j)=\big(T_U^{+}(i,j)-T_U^{-}(i,j),\;T_E^{+}(i,j)-T_E^{-}(i,j)\big).
  \label{eq:gradient}
\end{equation}
It gives the most likely direction of change from each state.

\subsection{Stationary distribution and its computation}
\label{subsec:fin-stat}

We index the states by $k=i(Z_E+1)+j$ and collect the transition probabilities in a
matrix $\mathbf{T}$ of size $(Z_U+1)(Z_E+1)$. Because $\mu>0$, every state can be
reached from every other one, and the probability of staying in a state is positive.
The chain is therefore irreducible and aperiodic, and it has a unique stationary
distribution $\pi$, defined by $\pi\mathbf{T}=\pi$ and $\sum_k\pi_k=1$. The long run
fraction of time near mutual collaboration is the sum of $\pi(i,j)$ over the states
with $i/Z_U>1/2$ and $j/Z_E>1/2$. The long run welfare is the sum of
$\pi(i,j)\,W(i/Z_U,j/Z_E)$ with $W$ given by \eqref{eq:welfare-closed}.

The entries of $\pi$ differ by many orders of magnitude when $\beta Z$ is large
(Proposition~\ref{prop:longrun}). A standard sparse solver for $\pi\mathbf{T}=\pi$
then loses accuracy, and we observed that it fails once $\beta Z c$ reaches about
$80$. We therefore compute $\pi$ with the algorithm of Grassmann, Taksar and Heyman
cited in Section~\ref{sec:finite-method}. This algorithm
eliminates states one at a time without subtractions and keeps every entry accurate
relative to its own size. Because each state is connected only to its neighbours,
all nonzero entries of $\mathbf{T}$ lie within $Z_E+1$ of the diagonal, and the
elimination only touches this band.

\subsection{\texorpdfstring{Long run selection under rare exploration}{Long run selection under rare exploration}}
\label{subsec:fin-select}
\label{subsec:fin-rare}

This subsection derives the condition under which mutual collaboration is selected
in the long run when exploration is rare. In this limit the result is exact for parties
that differ as well as for identical ones. Section~\ref{subsec:fin-moderate} then turns
to moderate exploration in large populations.

\begin{figure}[!htb]
  \centering
  \includegraphics[width=\linewidth,alt={Three transition diagrams with four states each. Without the state and under ex ante funding, almost all probability lies at mutual abstention. Under the mixed intervention it lies at mutual collaboration, and leaving this state is extremely unlikely.}]{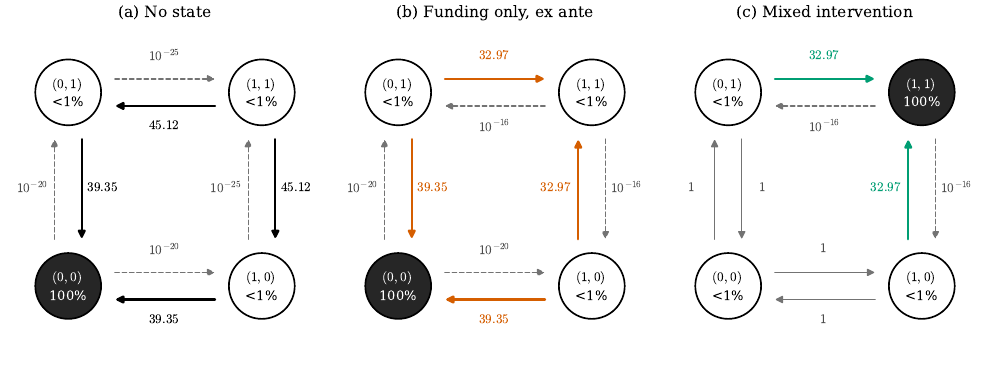}
  \caption{\textbf{With rare exploration, the populations end in mutual abstention without the state and under ex ante funding, and in mutual collaboration under the mixed intervention.} Markov chain between the four states in which each population is homogeneous, at $P_r=0.55$, with states labelled by the shares of cooperators. Each state shows its stationary probability, and darker circles carry more probability. Arrows show the transitions, labelled with the fixation probability \eqref{eq:fixation} in units of the neutral value $1/Z$. Solid coloured arrows: transitions more likely than neutral; dashed arrows: less likely than neutral; solid grey arrows: neutral. Parameters: $Z_U=Z_E=100$, $\beta=1$; $b=4$, $c=0.5$, $c'=2$ and $r=3$ for both parties; $\theta=2$ and $\alpha=0.5$ in the funded scenarios.}
  \label{fig:finite-chain}
\end{figure}

When exploration is rare, a mutant either takes over its population or disappears
before the next mutant appears. The populations then spend almost all of their time
in the four states $(0,0)$, $(Z_U,0)$, $(Z_U,Z_E)$ and $(0,Z_E)$, in which each population is
homogeneous. The dynamics reduce to a Markov chain between these states.
Figure~\ref{fig:finite-chain} shows this chain for three scenarios at $P_r=0.55$.

A single mutant in a population of size $Z$ whose payoff advantage over the residents
is constant and equal to $\Delta$ takes over with the probability
\begin{equation}
  \rho(\Delta)=\frac{1-e^{-\beta\Delta}}{1-e^{-\beta Z\Delta}},
  \label{eq:fixation}
\end{equation}
which equals the neutral value $1/Z$ when $\Delta=0$. The advantage is constant
because a member of one population meets only the other population, whose
composition does not change while the mutant spreads. By \eqref{eq:fin-gaps}, a cooperative mutant university
in the state $(0,0)$ has the advantage $\Delta_U(0)=-\kappa_U$.
A cooperative mutant enterprise in the state $(Z_U,0)$ has the advantage
$\Delta_E(Z_U)=\gamma_E-\kappa_E$, the gain of a formed collaboration for an enterprise. The reverse moves have the opposite advantages. Each
population is chosen with probability one half, so the transition probability from
one homogeneous state to a neighbouring one is $\rho/2$. Here $\rho$ is evaluated for
the population that changes.

\begin{proposition}
\label{prop:longrun}
Let exploration be rare, and let $\gamma_X>\kappa_X>0$ for $X\in\{U,E\}$, so that mutual
abstention and mutual collaboration are both stable.
\begin{enumerate}
\item[(i)] The chain between the four homogeneous states is reversible exactly when
$(Z_U-1)\gamma_U=(Z_E-1)\gamma_E$. For two sides with the same parameter values and
$Z_U=Z_E=Z$,
\begin{equation}
  \ln\frac{\pi(Z,Z)}{\pi(0,0)}=\beta(Z-1)(\gamma-2\kappa),
  \label{eq:rare-ratio}
\end{equation}
so mutual collaboration is selected in the long run exactly when $\gamma-\kappa>\kappa$,
that is, when the gain of a formed collaboration exceeds the search cost of a lone
cooperator.
\item[(ii)] For parties that differ, as $Z_U$ and $Z_E$ grow at a fixed ratio,
\begin{equation}
  \ln\frac{\pi(Z_U,Z_E)}{\pi(0,0)}
  =\beta\Big[\min_{X}\,(Z_X-1)(\gamma_X-\kappa_X)-\min_{X}\,(Z_X-1)\kappa_X\Big]+O(1).
  \label{eq:pi-ratio}
\end{equation}
Mutual collaboration is therefore selected in large populations when
$\min_X(Z_X-1)(\gamma_X-\kappa_X)>\min_X(Z_X-1)\kappa_X$. In populations of equal size,
the smaller of the two gains of a formed collaboration must exceed the smaller of the two
search costs.
\end{enumerate}
\end{proposition}

\noindent\textit{Proof.} We label the states $1=(0,0)$, $2=(Z_U,0)$, $3=(Z_U,Z_E)$ and
$4=(0,Z_E)$, which form the cycle $1\to2\to3\to4\to1$. We write $p_k$ for the probability
of the move from state $k$ to the next state of the cycle and $p_k'$ for the reverse move.
Leaving out the common factor $1/2$, the advantages above give
\begin{equation*}
\begin{aligned}
  p_1&=\rho_U(-\kappa_U), & p_2&=\rho_E(\gamma_E-\kappa_E), & p_3&=\rho_U(\kappa_U-\gamma_U), & p_4&=\rho_E(\kappa_E),\\
  p_1'&=\rho_U(\kappa_U), & p_2'&=\rho_E(\kappa_E-\gamma_E), & p_3'&=\rho_U(\gamma_U-\kappa_U), & p_4'&=\rho_E(-\kappa_E),
\end{aligned}
\end{equation*}
where $\rho_X$ is \eqref{eq:fixation} with $Z=Z_X$.

\emph{Step 1: reversibility.} By \eqref{eq:fixation},
$\rho_X(\Delta)/\rho_X(-\Delta)=e^{\beta(Z_X-1)\Delta}$. The product of the forward over the
backward probabilities around the cycle is therefore
\begin{equation}
\begin{aligned}
  \frac{p_1p_2p_3p_4}{p_1'p_2'p_3'p_4'}
  &=\exp\Big\{\beta\big[-(Z_U-1)\kappa_U+(Z_E-1)(\gamma_E-\kappa_E)-(Z_U-1)(\gamma_U-\kappa_U)+(Z_E-1)\kappa_E\big]\Big\}\\
  &=\exp\Big\{\beta\big[(Z_E-1)\gamma_E-(Z_U-1)\gamma_U\big]\Big\}.
\end{aligned}
\end{equation}
By Kolmogorov's criterion, the chain is reversible exactly when this product equals one.
The ratio of two stationary probabilities is then the product of the one step ratios
along any path between the two states. Along the path through $(Z_U,0)$,
\begin{equation*}
  \frac{\pi(Z_U,Z_E)}{\pi(0,0)}=\frac{p_1p_2}{p_1'p_2'}
  =\exp\Big\{\beta\big[(Z_E-1)(\gamma_E-\kappa_E)-(Z_U-1)\kappa_U\big]\Big\}.
\end{equation*}
For two sides with the same parameter values and $Z_U=Z_E=Z$, the exponent equals
$\beta(Z-1)(\gamma-2\kappa)$, which gives \eqref{eq:rare-ratio} and proves (i).

\emph{Step 2: the general stationary distribution.} When the chain is not reversible,
we use the Markov chain tree theorem. The stationary probability of a state is
proportional to a sum over all spanning trees directed towards that state. Each term of
the sum is the product of the transition probabilities on the edges of one tree. A cycle
of four states has four spanning trees. Each of them is obtained by deleting one edge of
the cycle. For the states
$(Z_U,Z_E)$ and $(0,0)$ this gives
\begin{equation*}
\begin{aligned}
  \pi(Z_U,Z_E)&\propto p_4p_1p_2+p_3'p_1p_2+p_3'p_4'p_2+p_3'p_4'p_1',\\
  \pi(0,0)&\propto p_2p_3p_4+p_1'p_3p_4+p_1'p_2'p_4+p_1'p_2'p_3',
\end{aligned}
\end{equation*}
with the same constant of proportionality.

\emph{Step 3: large populations.} By \eqref{eq:fixation}, $\ln\rho_X(\Delta)$ stays
bounded as $Z_X$ grows when $\Delta>0$, whereas $\ln\rho_X(-a)=-\beta(Z_X-1)a+O(1)$ when
$a>0$. Each product in the sum for $(Z_U,Z_E)$ contains exactly one move against
selection, which is $p_1$ or $p_4'$, the first move of the universities or of the
enterprises out of $(0,0)$. Each product in the sum for $(0,0)$ contains exactly one
move against selection, which is $p_3$ or $p_2'$, the first move out of
$(Z_U,Z_E)$. The largest product therefore sets the order of each sum, so that
\begin{equation*}
  \ln\pi(Z_U,Z_E)-\ln\pi(0,0)
  =-\beta\min_X\,(Z_X-1)\kappa_X+\beta\min_X\,(Z_X-1)(\gamma_X-\kappa_X)+O(1),
\end{equation*}
which is \eqref{eq:pi-ratio}. $\square$

In game theoretic terms, $\gamma_X-\kappa_X$ is the loss of an organisation that leaves
mutual collaboration, and $\kappa_X$ is the loss of an organisation that leaves mutual
abstention. For identical parties, the condition $\gamma-\kappa>\kappa$ is therefore risk dominance in the
sense of Harsanyi and Selten. Its selection by the stochastic dynamics is the
stochastic stability of Kandori, Mailath and Rob and of Young. All three works are cited in
Section~\ref{sec:finite-method}. For parties that differ, risk dominance compares
the products $(\gamma_U-\kappa_U)(\gamma_E-\kappa_E)$ and $\kappa_U\kappa_E$ of these
losses. Condition (ii) compares instead the smaller losses, because rare exploration
moves the populations out of an outcome through the population that is easier to
switch. The two conditions agree for identical parties and differ otherwise.

\paragraph{Long run critical risk.} We now write the condition in terms of the
parameters. Inserting \eqref{eq:effcoef} and \eqref{eq:Pi} with
$\Phi=\theta q[1-P_r(1-\sigma)]$, the condition $\gamma-2\kappa>0$ reads
\begin{equation}
  (1-P_r)rb+\theta q[1-P_r(1-\sigma)]+\eta\sigma\theta q-b-(1+\eta)c'-(1-s)c>0 .
\end{equation}
Collecting the terms in $P_r$ gives
\begin{equation}
  rb+\theta q(1+\eta\sigma)-b-(1+\eta)c'-(1-s)c>P_r\,\big[rb+\theta q(1-\sigma)\big].
\end{equation}
Dividing by the positive quantity $rb+\theta q(1-\sigma)$ keeps the direction of the
inequality, so mutual collaboration is selected in the long run when $P_r$ lies
below \eqref{eq:threshold-longrun}. Subtracting \eqref{eq:threshold-longrun} from the
critical risk \eqref{eq:threshold-generic} gives the difference
$(1-s)c/[rb+\theta q(1-\sigma)]$, which is positive without full policy support and zero
with it. Funding enlarges the denominator, so it narrows this difference but cannot
remove it. With \eqref{eq:params}, $\theta=2$ and $\alpha=1/2$, the long run critical
risk is $0.458$ without the state, $0.542$ under ex ante funding and $0.500$ under
ex post funding. Under policy support it equals the critical risk.

\begin{figure}[!htb]
  \centering
  \includegraphics[width=0.92\textwidth,alt={Six phase portraits combined with the stationary distribution. At low risk, probability gathers at mutual collaboration in all three scenarios. At high risk, it gathers at mutual abstention without the state and under ex ante funding, and at mutual collaboration under the mixed intervention.}]{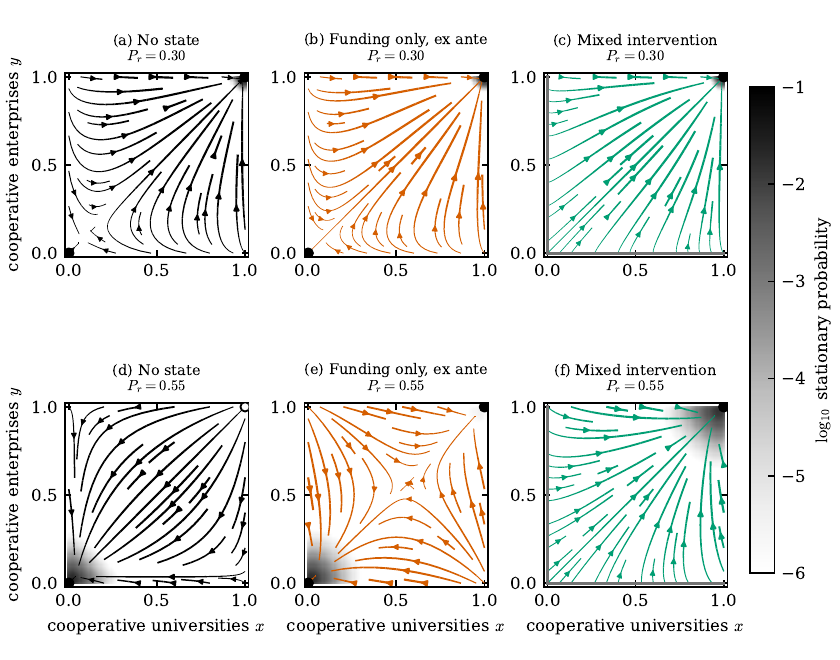}
  \caption{\textbf{At high risk, ex ante funding keeps mutual collaboration stable, but the populations spend their time near mutual abstention.} Stationary distribution over the population states (grey scale, logarithmic) and gradient of selection (arrows) for three scenarios at a low risk (top row) and a high risk (bottom row). Filled dots: stable equilibria of the replicator dynamics; open dot: unstable equilibrium; grey segments: lines of equilibria under policy support. Parameters: $Z_U=Z_E=100$, $\beta=1$, $\mu=0.01$; $b=4$, $c=0.5$, $c'=2$ and $r=3$ for both parties; $\theta=2$ and $\alpha=0.5$ in the funded scenarios.}
  \label{fig:finite-examples}
\end{figure}

Figure~\ref{fig:finite-chain} confirms that the chain selects
the same outcomes as the stationary distribution with $\mu=0.01$ in
Figure~\ref{fig:finite-examples}. The next subsection asks whether the condition
of Proposition~\ref{prop:longrun} also holds when exploration is not rare.

\subsection{Moderate exploration in large populations}
\label{subsec:fin-moderate}

This subsection gives the heuristic behind the exponential times of
Section~\ref{subsec:fin-escape} and tests whether long run selection depends on the rate
of exploration. When exploration is moderate, the populations can cross the interior of
the square without one of them first switching completely. Ignoring exploration inside
the square, we compare the probability of moving up from $i$ with that of moving down
from $i+1$. By \eqref{eq:Tplus} and \eqref{eq:Tminus}, and using
$\mathcal{F}(z)/\mathcal{F}(-z)=e^{\beta z}$,
\begin{equation}
  \frac{T_U^{+}(i,j)}{T_U^{-}(i+1,j)}
  =\frac{(Z_U-i)\,i}{(i+1)\,(Z_U-i-1)}\cdot\frac{\mathcal{F}(\Delta_U(j))}{\mathcal{F}(-\Delta_U(j))}
  =\frac{(Z_U-i)\,i}{(i+1)\,(Z_U-i-1)}\,e^{\beta\Delta_U(j)} .
  \label{eq:one-step}
\end{equation}
Around the elementary cycle $(i,j)\to(i+1,j)\to(i+1,j+1)\to(i,j+1)\to(i,j)$, the
combinatorial factors of \eqref{eq:one-step} cancel. Inserting \eqref{eq:fin-gaps}, the
product of the ratios of forward to backward probabilities is
\begin{equation}
  \exp\Big\{\beta\big[\Delta_U(j)-\Delta_U(j+1)+\Delta_E(i+1)-\Delta_E(i)\big]\Big\}
  =\exp\Big\{\beta\Big[\frac{\gamma_E}{Z_U}-\frac{\gamma_U}{Z_E}\Big]\Big\}.
  \label{eq:cycle-interior}
\end{equation}
This product equals one for two sides with the same parameter values and $Z_U=Z_E$,
and it tends to one as the populations grow. In large populations the stationary
probability of a state relative to $\pi(0,0)$ then behaves as $e^{-V}$, where $V$ is the
least sum of the exponents of \eqref{eq:one-step} over the moves against selection
along a path from $(0,0)$ to that state.

To leave mutual abstention, the populations must reach the interior saddle
$(x^\ast,y^\ast)=(\kappa_E/\gamma_E,\,\kappa_U/\gamma_U)$. Below and to the left of the
saddle, raising the share of cooperative universities by $dx$ costs
$\beta Z_U(\kappa_U-\gamma_Uy)\,dx$, and raising that of cooperative enterprises by $dy$
costs $\beta Z_E(\kappa_E-\gamma_Ex)\,dy$. By \eqref{eq:cycle-interior}, the costs of two
paths differ by an amount proportional to the area between them, so the least cost is
reached along one of the two paths that raise one share at a time. Raising $x$ to
$x^\ast$ first costs $\beta Z_U\kappa_U\kappa_E/\gamma_E$, after which raising $y$ costs
nothing, because enterprises are indifferent at $x^\ast$. Raising $y$ first costs
$\beta Z_E\kappa_E\kappa_U/\gamma_U$. Hence
\begin{equation}
  V_{0}=\beta\,\kappa_U\kappa_E\,\min\Big\{\frac{Z_U}{\gamma_E},\,\frac{Z_E}{\gamma_U}\Big\}.
  \label{eq:height-asym}
\end{equation}
The same argument from mutual collaboration gives the height
$V_{1}=\beta(\gamma_U-\kappa_U)(\gamma_E-\kappa_E)\min\{Z_U/\gamma_E,\,Z_E/\gamma_U\}$, and
therefore
\begin{equation}
  \ln\frac{\pi(Z_U,Z_E)}{\pi(0,0)}\approx V_{1}-V_{0}
  =\beta\min\Big\{\frac{Z_U}{\gamma_E},\,\frac{Z_E}{\gamma_U}\Big\}
   \big[(\gamma_U-\kappa_U)(\gamma_E-\kappa_E)-\kappa_U\kappa_E\big].
  \label{eq:pi-ratio-moderate}
\end{equation}
For two sides with the same parameter values and $Z_U=Z_E=Z$, \eqref{eq:pi-ratio-moderate}
equals $\beta Z(\gamma-2\kappa)$, the leading order of \eqref{eq:rare-ratio}. For parties
that differ, its sign is that of risk dominance. This argument is a heuristic, because
it neglects exploration near the edges of the square and the small departure from
reversibility in \eqref{eq:cycle-interior}.

Table~\ref{tab:fin-asym} tests the two conditions in the asymmetric example of
Figure~\ref{fig:phase}, without the state. Mutual collaboration loses its stability at
$P_r=0.400$. Proposition~\ref{prop:longrun}(ii) places the switch of the long run outcome
at $P_r=0.370$, whereas risk dominance places it at $P_r=0.389$. We observe that the
computed switch lies between the two. At the exploration rates used in the main text it
is close to the risk dominant value, and it moves towards the value of
Proposition~\ref{prop:longrun}(ii) as exploration becomes rarer. The four state chain of
the proof gives $0.370$, and populations of unequal size behave in the same way. For
parties that differ, the long run outcome therefore depends on the rate of exploration.
Under symmetry the two conditions coincide, so the long run critical risk
\eqref{eq:threshold-longrun} applies at every rate of exploration.

\begin{table}[!htb]
  \centering
  \caption{For parties that differ, the switch of the long run outcome lies between the
rare exploration condition and risk dominance. Risk at which the long run time near
mutual collaboration falls below one half, without the state, for the asymmetric example
of Figure~\ref{fig:phase} with universities having the lower return ($r_U=2.5$,
$c_U=0.3$; $r_E=3$, $c_E=0.5$; $b=4$ and $c'=2$ for both), at $\beta=1$. Last rows:
predictions.}
  \label{tab:fin-asym}
  \small
  \begin{tabular}{ccc c}
    \toprule
    $Z_U$ & $Z_E$ & $\mu$ & switch \\
    \midrule
    100 & 100 & 0.05 & 0.391 \\
    100 & 100 & 0.01 & 0.389 \\
    100 & 100 & $10^{-3}$ & 0.384 \\
    100 & 100 & $10^{-4}$ & 0.383 \\
    100 & 100 & $10^{-5}$ & 0.381 \\
    50  & 50  & 0.01 & 0.388 \\
    200 & 200 & 0.01 & 0.389 \\
    60  & 140 & 0.01 & 0.387 \\
    60  & 140 & $10^{-5}$ & 0.373 \\
    100 & 100 & rare & 0.370 \\
    \midrule
    \multicolumn{3}{l}{Proposition~\ref{prop:longrun}(ii)} & 0.370 \\
    \multicolumn{3}{l}{risk dominance} & 0.389 \\
    \multicolumn{3}{l}{critical risk} & 0.400 \\
    \bottomrule
  \end{tabular}
\end{table}

\subsection{Time to leave mutual abstention}
\label{subsec:fin-escape}

Let $A$ be the set of states with $i/Z_U>1/2$ and $j/Z_E>1/2$. Let $h(k)$ be the
expected number of steps needed to reach $A$ for the first time from state $k$. For
$k\in A$, $h(k)=0$. For $k\notin A$, after one step the system is in state $\ell$
with probability $T_{k\ell}$, so
\begin{equation}
  h(k)=1+\sum_{\ell\notin A}T_{k\ell}\,h(\ell)
  \quad\Longleftrightarrow\quad
  (\mathbf{I}-\mathbf{Q})\,h=\mathbf{1},
  \label{eq:hitting}
\end{equation}
where $\mathbf{Q}$ is the restriction of $\mathbf{T}$ to the states outside $A$. We
solve this sparse linear system and divide $h(0,0)$ by $Z_U+Z_E$ to obtain
generations. Above about $10^{12}$ generations, rounding errors become as large as
the solution, so such values are not reported. The time to leave mutual
collaboration is computed in the same way. It starts from $(Z_U,Z_E)$ and ends at the
first state with $i/Z_U<1/2$ and $j/Z_E<1/2$.

The heuristic of Section~\ref{subsec:fin-moderate} also explains why these times grow
exponentially. For identical parties, along the diagonal, the stationary probability relative to
$\pi(0,0)$ behaves as $e^{-V(y)}$ with
\begin{equation}
  V(y)=-2\beta Z\int_0^y(\gamma u-\kappa)\,du=\beta Z\,(2\kappa y-\gamma y^2).
\end{equation}
Starting from $y=0$, $V$ increases up to the interior coordinate
$y^\ast=\kappa/\gamma$ of \eqref{eq:interior} and decreases afterwards. Its maximum
is
\begin{equation}
  V(y^\ast)=\beta Z\,\frac{\kappa^2}{\gamma},
  \label{eq:escape-height}
\end{equation}
so the time to leave mutual abstention grows like $e^{\beta Z\kappa^2/\gamma}$ in large
populations at a fixed rate of exploration. For parties that differ, the height is \eqref{eq:height-asym}. In this limit, the population size and the intensity of
selection enter only through their product $\beta Z$. This maximum vanishes under
policy support ($\kappa=0$), and it rises as the gain of a formed collaboration falls,
that is, as project risk rises.

\begin{figure}[!htb]
  \centering
  \includegraphics[width=\textwidth,alt={Four line graphs. The time near collaboration drops from one to zero around a risk of 0.46, more sharply for larger populations and stronger selection. The time to leave abstention grows fastest without the state and falls slightly under policy support.}]{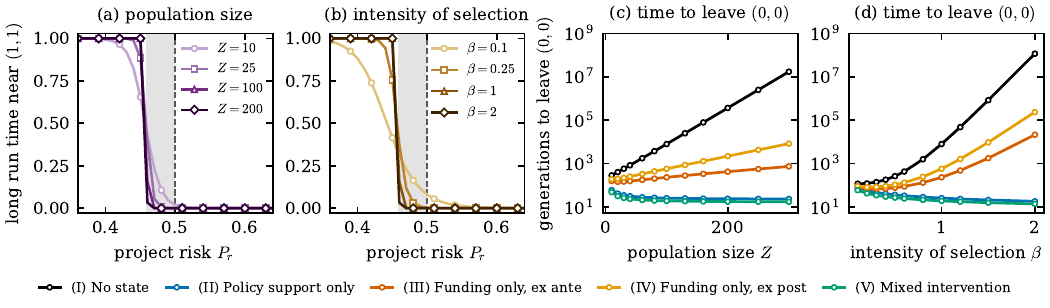}
  \caption{\textbf{Population size and intensity of selection leave the long run switch in place, but without policy support they make leaving mutual abstention exponentially slower.} (a,b)~Long run fraction of time near mutual collaboration without the state, for several population sizes $Z=Z_U=Z_E$ at $\beta=1$ (a) and several intensities of selection at $Z=100$ (b). Grey band and dashed line as in Figure~\ref{fig:finite-risk}. (c,d)~Expected number of generations needed to reach mutual collaboration from mutual abstention at $P_r=0.40$, against $Z$ at $\beta=1$ (c) and against $\beta$ at $Z=100$ (d), for the five scenarios. Values above $10^{12}$ generations exceed the numerical precision and are not shown. Other parameters as in Figure~\ref{fig:finite-risk}.}
  \label{fig:finite-zbeta}
\end{figure}

At the exploration rate of Figure~\ref{fig:finite-zbeta}, the computed times grow more
slowly than this estimate. Exploration moves the share of cooperators towards one
half at a rate proportional to $\mu$, which carries the populations part of the way
up the rise of $V$. This effect matters most where the maximum of $V$ is low, as
under funding, so there the time grows only slowly with $Z$. A larger $\beta$ strengthens
selection relative to exploration, whereas a larger $Z$ only reduces the random
fluctuations, so the intensity of selection lengthens the time more than population
size does.

\subsection{Long run public expenditure and the combination at the lowest expenditure}
\label{subsec:fin-cost}

This subsection defines the long run public expenditure used in
Section~\ref{sec:res-design} and derives the combination of the two
mechanisms. At the population state $(i,j)$, with $x=i/Z_U$ and $y=j/Z_E$, the expected
public expenditure per interaction is $K(x,y)$ of \eqref{eq:Kterm}. With $E$ from
\eqref{eq:expenditure}, the expected transfer to a formed collaboration is
$\Phi_E+\Phi_U=E$. The long run public expenditure is the average of $K$ over the
stationary distribution,
\begin{equation}
  \bar K=\sum_{i,j}\pi(i,j)\,K\big(i/Z_U,\,j/Z_E\big).
  \label{eq:Kbar}
\end{equation}
When exploration is rare, the populations spend almost all of their time in the four
homogeneous states. No organisation is a lone cooperator in $(0,0)$ or in $(Z,Z)$, so
by \eqref{eq:Kterm}
\begin{equation}
  K(0,0)=ms,\qquad K(1,1)=E+ms .
  \label{eq:K-corners}
\end{equation}
The long run expenditure is therefore $E$ times the long run share of formed
collaborations, plus the operating cost $ms$.

\begin{proposition}
\label{prop:design}
Let the two sides have the same parameter values and an equal split ($q=1/2$), let
$Z_U=Z_E=Z$, and let exploration be rare and $\beta Z$ large. Write
$g_0=(1-P_r)rb-b-(1+\eta)c'$ for the gain of a formed collaboration without the state,
and suppose that $g_0<c$, so that collaboration is not selected in the long run without
the state. Among all combinations of an expected expenditure $E\ge0$, a guaranteed
fraction $\sigma$ and a level of support $s\in[0,1]$ under which mutual collaboration
is selected in the long run, the infimum of the long run public expenditure is reached
as follows.
\begin{enumerate}
\item[(i)] Funding is paid in advance ($\sigma=1$).
\item[(ii)] If $m<c/[q(1+\eta)]$, the level of support is $s^\ast=\min\{1,(c-g_0)/c\}$
and the expected expenditure is $E^\ast=\max\{0,-g_0\}/[q(1+\eta)]$. Funding is then
used only up to the level that makes collaboration stable.
\item[(iii)] If $m>c/[q(1+\eta)]$, there is no support ($s^\ast=0$) and
$E^\ast=(c-g_0)/[q(1+\eta)]$.
\end{enumerate}
\end{proposition}

\noindent\textit{Proof.} \emph{(i)} By Proposition~\ref{prop:timing}(i), for a given
$E$ the gain $g=\Pi-b$ is largest at $a=1$, that is at $\sigma=1$. Any combination
with $\sigma<1$ can therefore be replaced by one with $\sigma=1$, the same $E$ and the
same $s$, which still selects collaboration and costs the same. With $\sigma=1$,
\eqref{eq:Pi-E} gives $g=g_0+q(1+\eta)E$.

\emph{(ii) and (iii)} By Proposition~\ref{prop:graded}(iii), collaboration is selected
in the long run when $g>(1-s)c$, that is when
\begin{equation}
  q(1+\eta)E+cs>c-g_0 .
  \label{eq:design-constraint}
\end{equation}
When collaboration is selected, the populations spend almost all of their time in
$(Z,Z)$, so by \eqref{eq:K-corners} the long run expenditure tends to $E+ms$. We write
$u=q(1+\eta)E\ge0$ and $v=cs\in[0,c]$ for the parts of the right hand side of
\eqref{eq:design-constraint} that funding and support provide. The expenditure becomes
\begin{equation}
  E+ms=\frac{u}{q(1+\eta)}+\frac{m}{c}\,v ,
\end{equation}
which is linear in $(u,v)$. A unit of $u$ costs $1/[q(1+\eta)]$ and a unit of $v$
costs $m/c$. The infimum over $u+v>c-g_0$ is therefore reached by using the less costly
part first, up to its bound. If $m/c<1/[q(1+\eta)]$, that is
$m<c/[q(1+\eta)]$, support costs less, so $v=\min\{c,\,c-g_0\}$ and
$u=\max\{0,\,-g_0\}$. Dividing by $c$ and by $q(1+\eta)$ gives (ii). The remaining
funding $u=-g_0$ when $g_0<0$ is exactly the amount that makes $g$ positive, that is
the amount needed for stability. If $m>c/[q(1+\eta)]$, funding costs less, so $v=0$ and
$u=c-g_0$, which gives (iii). $\square$

The threshold $c/[q(1+\eta)]$ is the expected expenditure that raises the gain of each
party by the search cost $c$. The combination with the lowest expenditure is therefore decided by
comparing the operating cost of full support with the funding that would compensate a
party for its whole search cost. With \eqref{eq:params}, $P_r=0.55$ and $\eta=0$,
$g_0=-0.6$ and the threshold is $1$. Funding alone needs $E^\ast=2.2$, whereas funding
with full support needs $E^\ast=1.2$ and the operating cost $m$. These are the circle
and the diamond in Figure~\ref{fig:design}. Both values are infima, so collaboration is selected at any slightly larger expected
expenditure.

\subsection{Infrastructure or reimbursement}
\label{subsec:reimb}

This subsection compares two ways of delivering the same level of support $s$. Under
infrastructure, the form used in the main text, the state pays a building cost $F$ once and
the operating cost $ms$ in every interaction, and a lone cooperator bears the reduced
search cost $(1-s)c$. Under reimbursement, the state builds nothing. A lone cooperator
bears the full search cost $c$, and the state returns the part $sc$ to it. Both forms give
a lone cooperator the payoff $b-(1-s)c$, so the dynamics and the stationary distribution
are the same. The total payoff $T$ of the parties in \eqref{eq:Tterm} is also the same,
and only the expenditure of the state differs.

We write
\begin{equation}
  U(x,y)=c_E\,y(1-x)+c_U\,x(1-y)
  \label{eq:unanswered}
\end{equation}
for the search cost that unanswered approaches lose per interaction without support.
Apart from the building cost, the expenditure per interaction is $K$ of \eqref{eq:Kterm}
under infrastructure and $K+s\,U-ms$ under reimbursement. By \eqref{eq:welfare-def}, the
welfare under reimbursement is therefore lower by $\lambda s(U-m)$ at every population
state. Over $N$ interactions at the stationary distribution, building the infrastructure
lowers the public expenditure exactly when
\begin{equation}
  F<N\,s\,(\bar U-m),\qquad
  \bar U=\sum_{i,j}\pi(i,j)\,U\big(i/Z_U,\,j/Z_E\big).
  \label{eq:build}
\end{equation}
It raises welfare under the same condition for every $\lambda$, because the two forms
differ only in public money. Building the infrastructure can therefore lower the public expenditure only when its
operating cost per unit of support is below $\bar U$. The savings then cover the building
cost after $N^\ast=F/[s(\bar U-m)]$ interactions.

Table~\ref{tab:ubar} gives $\bar U$ for the two scenarios with full support. No approach
goes unanswered at mutual collaboration or at mutual abstention. Where support brings the
populations to mutual collaboration, unanswered approaches therefore arise mainly from
exploration, and $\bar U$ falls with the rate of exploration. Close to the critical risk
(Scenario V at $P_r=0.55$), the gain of a formed collaboration is small, so frequent
exploration keeps many organisations away from it. Where full support fails to sustain
collaboration, $\bar U$ lies between $0.15$ and $0.27$ at every rate of exploration. A lone
cooperator then loses nothing, so the states in which one population seeks partners and
the other does not are joined to mutual abstention by neutral moves
(Section~\ref{subsec:fin-more}). The populations drift among these states, and many
approaches go unanswered. Reimbursement then pays for all of them, whereas infrastructure
has already removed most of their cost.

\begin{table}[!htb]
  \centering
  \caption{Where full support fails to sustain collaboration, unanswered approaches lose a
large share of the search cost. Long run search cost lost on unanswered approaches per
interaction, $\bar U$ in \eqref{eq:build}, for the scenarios with full support at
exploration rate $\mu$. Last column: whether mutual collaboration is selected in the long
run. Parameters as in Figure~\ref{fig:finite-risk} ($c=0.5$).}
  \label{tab:ubar}
  \small
  \begin{tabular}{cc ccc c}
    \toprule
    Scenario & $P_r$ & $\mu=0.05$ & $\mu=0.01$ & $\mu=0.001$ & collaboration \\
    \midrule
    II & 0.30 & 0.057 & 0.012 & 0.001 & selected \\
    II & 0.55 & 0.222 & 0.190 & 0.266 & not selected \\
    II & 0.65 & 0.178 & 0.151 & 0.251 & not selected \\
    V  & 0.30 & 0.051 & 0.011 & 0.001 & selected \\
    V  & 0.55 & 0.184 & 0.049 & 0.005 & selected \\
    V  & 0.65 & 0.212 & 0.180 & 0.262 & not selected \\
    \bottomrule
  \end{tabular}
\end{table}

\subsection{Numerical checks}
\label{subsec:fin-checks}

Table~\ref{tab:fin-checks} lists the checks of the transition probabilities, of
the computed stationary distribution and of the escape times. Every computed
quantity agrees with an independent calculation or with agent based simulations of
the same update rules.

\begin{table}[!htb]
  \centering
  \caption{Checks of the finite population computations.}
  \label{tab:fin-checks}
  \small
  \begin{tabular}{>{\raggedright\arraybackslash}p{7.4cm} >{\raggedright\arraybackslash}p{7.2cm}}
    \toprule
    Check & Result \\
    \midrule
    Transition probabilities \eqref{eq:Tplus} and \eqref{eq:Tminus} against an enumeration of every imitation and exploration event ($Z_U=6$, $Z_E=5$, all scenarios) & largest difference $8\times10^{-17}$ \\
    Algorithm of Grassmann, Taksar and Heyman against power iteration ($Z=30$) & largest difference $4\times10^{-15}$ \\
    Elimination restricted to the band against elimination on the full matrix ($Z=40$) & relative difference about $10^{-15}$ \\
    Neutral imitation ($\beta=0$) & the stationary distribution is the product of two independent distributions with mean share $0.5$ \\
    Agent based simulation, no state, $P_r=0.40$, $\mu=0.05$, $Z=100$, $3\times10^6$ steps & mean share of cooperative universities $0.8999$ against $0.9003$ \\
    Long run critical risk \eqref{eq:threshold-longrun} against the risk at which the computed time near $(1,1)$ falls below one half ($Z=100$, $\beta=1$, $\mu=0.01$) & no state $0.458$ against $0.458$; ex ante funding $0.542$ against $0.542$; ex post funding $0.500$ against $0.500$ \\
    Expected generations to leave $(0,0)$, solution of \eqref{eq:hitting} against simulation & policy support, $P_r=0.40$: $25.3$ against $25.9\pm0.5$; ex ante funding, $P_r=0.40$: $229$ against $244\pm16$; no state, $P_r=0.30$: $166$ against $163\pm10$ \\
    \bottomrule
  \end{tabular}
\end{table}

\subsection{Additional results}
\label{subsec:fin-more}
\setlength{\intextsep}{8pt plus 2pt minus 2pt}

Table~\ref{tab:fin-sens} shows the risk at which the long run outcome switches from
collaboration to abstention. Without policy support (Scenarios I, III and IV), this
risk follows the long run critical risk for every population size, intensity of selection
and exploration rate considered. It moves to a lower risk only when exploration is frequent
and selection is weak ($\mu=0.05$ and $\beta=0.5$), because noise then spreads the stationary distribution over both outcomes.

In contrast, under full policy support (Scenarios II and V), the switch lies slightly
below the long run critical risk in every row. The reason is that a lone cooperator then
earns as much as a defector ($\kappa=0$). The moves that join $(0,0)$, $(Z,0)$ and
$(0,Z)$ along the two axes are therefore neutral, and selection favours none of these
three states. Each of them then carries the stationary weight of $(0,0)$ in the chain of
Section~\ref{subsec:fin-rare}. The populations therefore spend half of their time in
$(Z,Z)$ only when $\pi(Z,Z)/\pi(0,0)=3$. By \eqref{eq:rare-ratio} with $\kappa=0$, this
requires the gain of a formed collaboration to equal $\ln3/[\beta(Z-1)]$ rather than
zero, which places the switch below the long run critical risk. At $Z=100$, $\beta=1$
and rare exploration, this argument gives $0.499$ for Scenario II and $0.582$ for
Scenario V, against $0.498$ and $0.582$ at $\mu=0.001$ in Table~\ref{tab:fin-sens}. The
required gain shrinks as $\beta Z$ grows, so the switch approaches the long run critical
risk as the population size or the intensity of selection rises. More frequent
exploration spreads the populations further along the neutral axes and moves the switch
lower still.

\begin{table}[!htb]
  \centering
  \caption{Risk at which the long run time near mutual collaboration falls below one
half, for population size $Z=Z_U=Z_E$, intensity of selection $\beta$ and exploration
rate $\mu$. The bold row gives the values of Figure~\ref{fig:finite-risk}. Parameters
as in Figure~\ref{fig:finite-risk}.}
  \label{tab:fin-sens}
  \small
  \begin{tabular}{cccccccc}
    \toprule
    $Z$ & $\beta$ & $\mu$ & I & II & III & IV & V \\
    \midrule
    50  & 0.5 & 0.01 & 0.458 & 0.491 & 0.541 & 0.499 & 0.575 \\
    50  & 1   & 0.01 & 0.458 & 0.495 & 0.541 & 0.500 & 0.578 \\
    50  & 2   & 0.01 & 0.458 & 0.497 & 0.541 & 0.500 & 0.581 \\
    100 & 0.5 & 0.001 & 0.458 & 0.497 & 0.541 & 0.500 & 0.581 \\
    100 & 0.5 & 0.01 & 0.458 & 0.493 & 0.541 & 0.500 & 0.577 \\
    100 & 0.5 & 0.05 & 0.451 & 0.483 & 0.534 & 0.493 & 0.567 \\
    100 & 1   & 0.001 & 0.458 & 0.498 & 0.541 & 0.500 & 0.582 \\
    \textbf{100} & \textbf{1} & \textbf{0.01} & \textbf{0.458} & \textbf{0.496} & \textbf{0.541} & \textbf{0.500} & \textbf{0.580} \\
    100 & 1   & 0.05 & 0.457 & 0.492 & 0.541 & 0.499 & 0.575 \\
    100 & 2   & 0.01 & 0.458 & 0.498 & 0.541 & 0.500 & 0.581 \\
    200 & 1   & 0.01 & 0.458 & 0.497 & 0.541 & 0.500 & 0.581 \\
    \midrule
    \multicolumn{3}{l}{long run critical risk} & 0.458 & 0.500 & 0.542 & 0.500 & 0.583 \\
    \multicolumn{3}{l}{critical risk} & 0.500 & 0.500 & 0.583 & 0.538 & 0.583 \\
    \bottomrule
  \end{tabular}
\end{table}

\begin{figure}[!htb]
  \centering
  \includegraphics[width=0.55\linewidth,alt={Line graph of welfare against project risk. All scenarios first follow the falling line of mutual collaboration and later join the flat line of mutual abstention. The scenario without the state joins it first, and the mixed intervention joins it last after dipping below it.}]{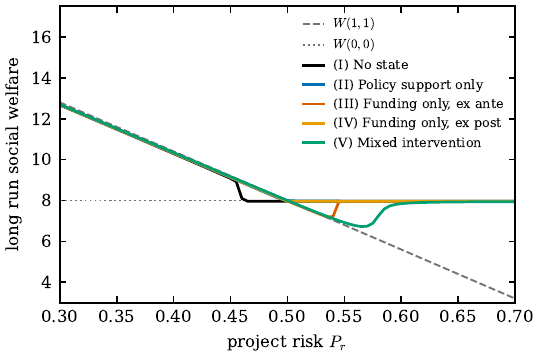}
  \caption{\textbf{Without the state, long run welfare falls below that of mutual
collaboration over a range of risk in which collaboration is stable and efficient.}
Long run welfare, the stationary average of \eqref{eq:welfare-closed}, as a function of
project risk for the five scenarios; dashed and dotted lines: welfare of mutual
collaboration and of mutual abstention. Parameters as in
Figure~\ref{fig:finite-risk}, with $\lambda=1$.}
  \label{fig:finite-welfare}
\end{figure}

Figure~\ref{fig:finite-welfare} shows the long run welfare of the five scenarios as
a function of project risk. We observe that, without the state, long run welfare falls
to that of mutual abstention from the long run critical risk on. Mutual
collaboration, however, gives higher welfare up to the welfare threshold. Ex ante funding
without policy support keeps collaboration beyond the welfare threshold over a
narrower range of risk than in the replicator analysis. Ex post funding no longer
does so. Both changes arise because funding without policy support loses collaboration at its long run critical risk. As in the
replicator analysis, the mixed intervention keeps collaboration up to its critical
risk. Beyond the welfare threshold, the long run welfare of these funded
scenarios lies below that of mutual abstention.

\begin{figure}[!htb]
  \centering
  \includegraphics[width=0.74\linewidth,alt={Two line graphs with a logarithmic vertical axis. The time before the populations leave mutual collaboration rises steadily with population size and with intensity of selection. It is always longer under the mixed intervention than under ex ante funding.}]{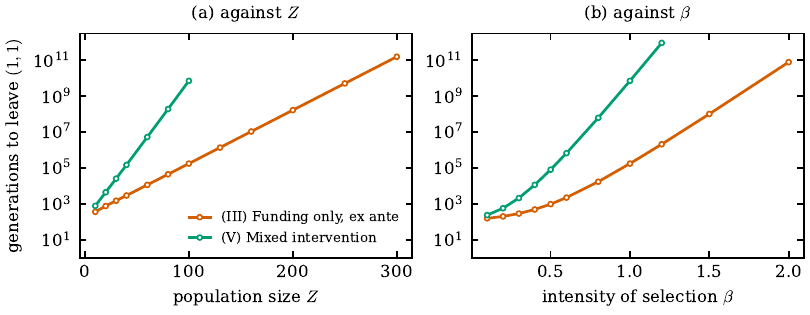}
  \caption{\textbf{Once reached, a stable collaboration persists for a time that grows
exponentially with population size and intensity of selection, even when it is not
selected in the long run.} Expected number of generations needed to reach the states in
which fewer than half of each population cooperate, starting from mutual
collaboration, at $P_r=0.55$, against $Z=Z_U=Z_E$ at $\beta=1$ (a) and against $\beta$
at $Z=100$ (b). Values above $10^{12}$ generations are not shown. Other parameters as
in Figure~\ref{fig:finite-risk}.}
  \label{fig:finite-stay}
\end{figure}

Figure~\ref{fig:finite-stay} shows the expected number of generations needed to leave
mutual collaboration at $P_r=0.55$, where ex ante funding keeps it stable without its
being selected in the long run. We observe that this time grows exponentially with
population size and with the intensity of selection under ex ante funding. It
is far longer still under the mixed intervention, which selects collaboration in
the long run. The outcome reached first therefore persists for a long time in large
populations, as Section~\ref{sec:res-zbeta} states.

\section{Further results}
\label{app:more}

This section collects figures and a table that complement Sections~\ref{sec:results-top} and~\ref{sec:finite} of the main text, in the order in which the main text cites them. Each caption states its conclusion, and Table~\ref{tab:fig-values} gives the parameter values.

\begin{table}[!htb]
  \centering
  \caption{Critical risk $P^{\mathrm{fund}}$ under funding ($\theta=2$), given by Equation~\eqref{eq:four-thresholds}. Without the state, the critical risk is $P^{\mathrm{base}}=0.500$. The skewed splits $\alpha=0.3$ and $\alpha=0.7$ give the same smaller share ($q=0.3$).}
  \label{tab:sensitivity}
  \small
  \begin{tabular}{ccc}
    \toprule
    & \multicolumn{2}{c}{guaranteed fraction $\sigma$} \\
    \cmidrule(lr){2-3}
    Split $\alpha$ & $0$ (ex post, IV) & $1$ (ex ante, III) \\
    \midrule
    $0.5$          & $0.538$ & $0.583$ \\
    $0.3$ or $0.7$ & $0.524$ & $0.550$ \\
    \bottomrule
  \end{tabular}
\end{table}

\begin{figure}[!htb]
  \centering
  \includegraphics[width=0.5\linewidth,alt={Contour map over the enterprise share and the guaranteed fraction, symmetric about the equal split. Critical risk rises towards equal shares and towards larger guaranteed fractions. It falls to about 0.50 when one party receives the whole fund.}]{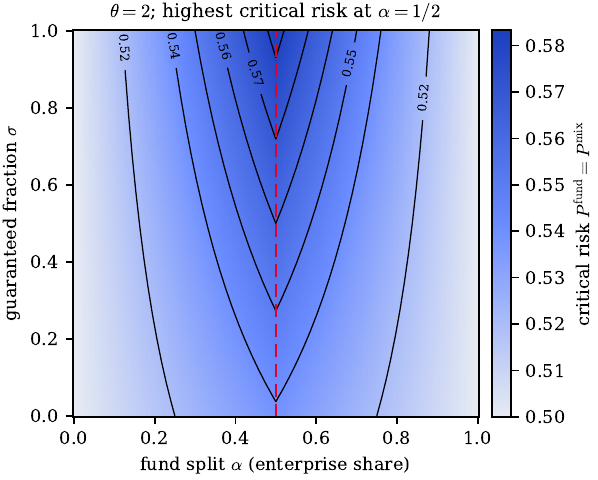}
  \caption{\textbf{An even split of the fund gives the highest critical risk.} Critical risk under funding against the share $\alpha$ of the enterprise and the guaranteed fraction $\sigma$. Contours give the critical risk from Equation~\eqref{eq:four-thresholds}, and the dashed line marks an equal split. The same critical risk applies with and without policy support. Parameters: $\theta=2$; $b=4$, $c=0.5$, $c'=2$ and $r=3$ for both parties.}
  \label{fig:alpha-sigma}
\end{figure}

\begin{thebibliography}{83}
\providecommand{\natexlab}[1]{#1}
\providecommand{\url}[1]{\texttt{#1}}
\expandafter\ifx\csname urlstyle\endcsname\relax
  \providecommand{\doi}[1]{doi: #1}\else
  \providecommand{\doi}{doi: \begingroup \urlstyle{rm}\Url}\fi

\bibitem[Etzkowitz and Leydesdorff(2000)]{etzkowitz2000}
Henry Etzkowitz and Loet Leydesdorff.
\newblock The dynamics of innovation: from {National} {Systems} and ``{Mode} 2'' to a {Triple} {Helix} of university-industry-government relations.
\newblock \emph{Research Policy}, 29\penalty0 (2):\penalty0 109--123, 2000.
\newblock \doi{10.1016/S0048-7333(99)00055-4}.

\bibitem[Perkmann et~al.(2021)Perkmann, Salandra, Tartari, McKelvey, and Hughes]{perkmann2021academic}
Markus Perkmann, Rossella Salandra, Valentina Tartari, Maureen McKelvey, and Alan Hughes.
\newblock Academic engagement: a review of the literature 2011--2019.
\newblock \emph{Research Policy}, 50\penalty0 (1):\penalty0 104114, 2021.
\newblock \doi{10.1016/j.respol.2020.104114}.

\bibitem[Ankrah and Al-Tabbaa(2015)]{ankrah2015}
Samuel Ankrah and Omar Al-Tabbaa.
\newblock Universities-industry collaboration: a systematic review.
\newblock \emph{Scandinavian Journal of Management}, 31\penalty0 (3):\penalty0 387--408, 2015.
\newblock \doi{10.1016/j.scaman.2015.02.003}.

\bibitem[Rybnicek and K{\"o}nigsgruber(2019)]{rybnicek2019what}
Robert Rybnicek and Roland K{\"o}nigsgruber.
\newblock What makes industry--university collaboration succeed? {A} systematic review of the literature.
\newblock \emph{Journal of Business Economics}, 89\penalty0 (2):\penalty0 221--250, 2019.
\newblock \doi{10.1007/s11573-018-0916-6}.

\bibitem[Tartari et~al.(2012)Tartari, Salter, and D'Este]{tartari2012crossing}
Valentina Tartari, Ammon Salter, and Pablo D'Este.
\newblock Crossing the {R}ubicon: exploring the factors that shape academics' perceptions of the barriers to working with industry.
\newblock \emph{Cambridge Journal of Economics}, 36\penalty0 (3):\penalty0 655--677, 2012.
\newblock \doi{10.1093/cje/bes007}.

\bibitem[Hall et~al.(2001)Hall, Link, and Scott]{hall2001barriers}
Bronwyn~H. Hall, Albert~N. Link, and John~T. Scott.
\newblock Barriers inhibiting industry from partnering with universities: evidence from the {A}dvanced {T}echnology {P}rogram.
\newblock \emph{The Journal of Technology Transfer}, 26\penalty0 (1--2):\penalty0 87--98, 2001.
\newblock \doi{10.1023/A:1007888312792}.

\bibitem[Perkmann et~al.(2013)Perkmann, Tartari, McKelvey, Autio, Brostr{\"o}m, D'Este, Fini, Geuna, Grimaldi, Hughes, Krabel, Kitson, Llerena, Lissoni, Salter, and Sobrero]{perkmann2013}
Markus Perkmann, Valentina Tartari, Maureen McKelvey, Erkko Autio, Anders Brostr{\"o}m, Pablo D'Este, Riccardo Fini, Aldo Geuna, Rosa Grimaldi, Alan Hughes, Stefan Krabel, Michael Kitson, Patrick Llerena, Francesco Lissoni, Ammon Salter, and Maurizio Sobrero.
\newblock Academic engagement and commercialisation: a review of the literature on university-industry relations.
\newblock \emph{Research Policy}, 42\penalty0 (2):\penalty0 423--442, 2013.
\newblock \doi{10.1016/j.respol.2012.09.007}.

\bibitem[Banal-Esta{\~n}ol et~al.(2015)Banal-Esta{\~n}ol, Jofre-Bonet, and Lawson]{banal2015double}
Albert Banal-Esta{\~n}ol, Mireia Jofre-Bonet, and Cornelia Lawson.
\newblock The double-edged sword of industry collaboration: evidence from engineering academics in the {UK}.
\newblock \emph{Research Policy}, 44\penalty0 (6):\penalty0 1160--1175, 2015.
\newblock \doi{10.1016/j.respol.2015.02.006}.

\bibitem[Bruneel et~al.(2010)Bruneel, D'Este, and Salter]{bruneel2010}
Johan Bruneel, Pablo D'Este, and Ammon Salter.
\newblock Investigating the factors that diminish the barriers to university-industry collaboration.
\newblock \emph{Research Policy}, 39\penalty0 (7):\penalty0 858--868, 2010.
\newblock \doi{10.1016/j.respol.2010.03.006}.

\bibitem[Bodas~Freitas et~al.(2013)Bodas~Freitas, Geuna, and Rossi]{bodas2013finding}
Isabel~Maria Bodas~Freitas, Aldo Geuna, and Federica Rossi.
\newblock Finding the right partners: institutional and personal modes of governance of university--industry interactions.
\newblock \emph{Research Policy}, 42\penalty0 (1):\penalty0 50--62, 2013.
\newblock \doi{10.1016/j.respol.2012.06.007}.

\bibitem[Mindruta(2013)]{mindruta2013value}
Denisa Mindruta.
\newblock Value creation in university--firm research collaborations: a matching approach.
\newblock \emph{Strategic Management Journal}, 34\penalty0 (6):\penalty0 644--665, 2013.
\newblock \doi{10.1002/smj.2036}.

\bibitem[Kim and Netessine(2013)]{kim2013collaborative}
Sang-Hyun Kim and Serguei Netessine.
\newblock Collaborative cost reduction and component procurement under information asymmetry.
\newblock \emph{Management Science}, 59\penalty0 (1):\penalty0 189--206, 2013.
\newblock \doi{10.1287/mnsc.1120.1573}.

\bibitem[Han et~al.(2013)Han, Pereira, Santos, and Lenaerts]{han2013}
The~Anh Han, Luis~Moniz Pereira, Francisco~C. Santos, and Tom Lenaerts.
\newblock Good agreements make good friends.
\newblock \emph{Scientific Reports}, 3:\penalty0 2695, 2013.
\newblock \doi{10.1038/srep02695}.

\bibitem[Cooper(1999)]{cooper1999coordination}
Russell Cooper.
\newblock \emph{Coordination Games: Complementarities and Macroeconomics}.
\newblock Cambridge University Press, Cambridge, 1999.
\newblock \doi{10.1017/CBO9780511609428}.

\bibitem[Harsanyi and Selten(1988)]{harsanyi1988}
John~C. Harsanyi and Reinhard Selten.
\newblock \emph{A General Theory of Equilibrium Selection in Games}.
\newblock MIT Press, Cambridge, MA, 1988.
\newblock ISBN 9780262081733.

\bibitem[Ogbo et~al.(2022)Ogbo, Elragig, and Han]{ogbo2022}
Ndidi~Bianca Ogbo, Aiman Elragig, and The~Anh Han.
\newblock Evolution of coordination in pairwise and multi-player interactions via prior commitments.
\newblock \emph{Adaptive Behavior}, 30\penalty0 (3):\penalty0 257--277, 2022.
\newblock \doi{10.1177/1059712321993166}.

\bibitem[Kandori et~al.(1993)Kandori, Mailath, and Rob]{kandori1993}
Michihiro Kandori, George~J. Mailath, and Rafael Rob.
\newblock Learning, mutation, and long run equilibria in games.
\newblock \emph{Econometrica}, 61\penalty0 (1):\penalty0 29--56, 1993.
\newblock \doi{10.2307/2951777}.

\bibitem[Young(1993)]{young1993}
H.~Peyton Young.
\newblock The evolution of conventions.
\newblock \emph{Econometrica}, 61\penalty0 (1):\penalty0 57--84, 1993.
\newblock \doi{10.2307/2951778}.

\bibitem[Su et~al.(2021)Su, Shi, Zhu, and Xin]{su2021}
Nina Su, Zhuqin Shi, Xianqi Zhu, and Yunsheng Xin.
\newblock An evolutionary game model of collaborative innovation between enterprises and colleges under government participation of {China}.
\newblock \emph{SAGE Open}, 11\penalty0 (1), 2021.
\newblock \doi{10.1177/2158244021994854}.

\bibitem[Hou et~al.(2023)Hou, Gao, Yin, and Li]{hou2023}
Xiaona Hou, Xiangxiao Gao, Shi Yin, and Jianmin Li.
\newblock A three evolutionary game model for driving mechanism of industry-university-research collaborative innovation in agricultural innovation ecosystems.
\newblock \emph{PLOS ONE}, 18\penalty0 (8):\penalty0 e0289408, 2023.
\newblock \doi{10.1371/journal.pone.0289408}.

\bibitem[Zhang(2024)]{zhang2024}
Shuangzhi Zhang.
\newblock Educational cooperation in the perspective of tripartite evolutionary game among government, enterprises and universities.
\newblock \emph{PLOS ONE}, 19\penalty0 (1):\penalty0 e0294742, 2024.
\newblock \doi{10.1371/journal.pone.0294742}.

\bibitem[Hottenrott and Lopes-Bento(2014)]{hottenrott2014international}
Hanna Hottenrott and Cindy Lopes-Bento.
\newblock ({I}nternational) {R}\&{D} collaboration and {SME}s: the effectiveness of targeted public {R}\&{D} support schemes.
\newblock \emph{Research Policy}, 43\penalty0 (6):\penalty0 1055--1066, 2014.
\newblock \doi{10.1016/j.respol.2014.01.004}.

\bibitem[Siegel et~al.(2003)Siegel, Waldman, Atwater, and Link]{siegel2003commercial}
Donald~S. Siegel, David~A. Waldman, Leanne~E. Atwater, and Albert~N. Link.
\newblock Commercial knowledge transfers from universities to firms: improving the effectiveness of university--industry collaboration.
\newblock \emph{The Journal of High Technology Management Research}, 14\penalty0 (1):\penalty0 111--133, 2003.
\newblock \doi{10.1016/S1047-8310(03)00007-5}.

\bibitem[Howells(2006)]{howells2006intermediation}
Jeremy Howells.
\newblock Intermediation and the role of intermediaries in innovation.
\newblock \emph{Research Policy}, 35\penalty0 (5):\penalty0 715--728, 2006.
\newblock \doi{10.1016/j.respol.2006.03.005}.

\bibitem[Villani et~al.(2017)Villani, Rasmussen, and Grimaldi]{villani2017how}
Elisa Villani, Einar Rasmussen, and Rosa Grimaldi.
\newblock How intermediary organizations facilitate university--industry technology transfer: a proximity approach.
\newblock \emph{Technological Forecasting and Social Change}, 114:\penalty0 86--102, 2017.
\newblock \doi{10.1016/j.techfore.2016.06.004}.

\bibitem[Kremer et~al.(2020)Kremer, Levin, and Snyder]{kremer2020}
Michael Kremer, Jonathan Levin, and Christopher~M. Snyder.
\newblock Advance market commitments: insights from theory and experience.
\newblock \emph{AEA Papers and Proceedings}, 110:\penalty0 269--273, 2020.
\newblock \doi{10.1257/pandp.20201017}.

\bibitem[Hall and Lerner(2010)]{hall2010}
Bronwyn~H. Hall and Josh Lerner.
\newblock The financing of {R\&D} and innovation.
\newblock In Bronwyn~H. Hall and Nathan Rosenberg, editors, \emph{Handbook of the Economics of Innovation}, volume~1, pages 609--639. Elsevier, Amsterdam, 2010.
\newblock \doi{10.1016/S0169-7218(10)01014-2}.

\bibitem[Hall(2002)]{hall2002financing}
Bronwyn~H. Hall.
\newblock The financing of research and development.
\newblock \emph{Oxford Review of Economic Policy}, 18\penalty0 (1):\penalty0 35--51, 2002.
\newblock \doi{10.1093/oxrep/18.1.35}.

\bibitem[Wright(1983)]{wright1983}
Brian~D. Wright.
\newblock The economics of invention incentives: patents, prizes, and research contracts.
\newblock \emph{American Economic Review}, 73\penalty0 (4):\penalty0 691--707, 1983.

\bibitem[David et~al.(2000)David, Hall, and Toole]{david2000}
Paul~A. David, Bronwyn~H. Hall, and Andrew~A. Toole.
\newblock Is public {R\&D} a complement or substitute for private {R\&D}? {A} review of the econometric evidence.
\newblock \emph{Research Policy}, 29\penalty0 (4-5):\penalty0 497--529, 2000.
\newblock \doi{10.1016/S0048-7333(99)00087-6}.

\bibitem[Z{\'u}{\~n}iga-Vicente et~al.(2014)Z{\'u}{\~n}iga-Vicente, Alonso-Borrego, Forcadell, and Gal{\'a}n]{zuniga2014assessing}
Jos{\'e}~{\'A}ngel Z{\'u}{\~n}iga-Vicente, C{\'e}sar Alonso-Borrego, Francisco~J. Forcadell, and Jos{\'e}~I. Gal{\'a}n.
\newblock Assessing the effect of public subsidies on firm {R}\&{D} investment: a survey.
\newblock \emph{Journal of Economic Surveys}, 28\penalty0 (1):\penalty0 36--67, 2014.
\newblock \doi{10.1111/j.1467-6419.2012.00738.x}.

\bibitem[Aghion and Tirole(1994)]{aghion1994management}
Philippe Aghion and Jean Tirole.
\newblock The management of innovation.
\newblock \emph{The Quarterly Journal of Economics}, 109\penalty0 (4):\penalty0 1185--1209, 1994.
\newblock \doi{10.2307/2118360}.

\bibitem[Hua and Liu(2024)]{hua2024coevolutionary}
Shijia Hua and Linjie Liu.
\newblock Coevolutionary dynamics of population and institutional rewards in public goods games.
\newblock \emph{Expert systems with applications}, 237:\penalty0 121579, 2024.

\bibitem[Wang et~al.(2019)Wang, Chen, and Szolnoki]{wang2019}
Shengxian Wang, Xiaojie Chen, and Attila Szolnoki.
\newblock Exploring optimal institutional incentives for public cooperation.
\newblock \emph{Communications in Nonlinear Science and Numerical Simulation}, 79:\penalty0 104914, 2019.
\newblock \doi{10.1016/j.cnsns.2019.104914}.

\bibitem[Jia and Wu(2023)]{jia2024}
Kaiwei Jia and Xia Wu.
\newblock Tripartite evolutionary game of government-industry-university in seasonal transportation of freight enterprises under the background of carbon-peaking and carbon-neutrality goals.
\newblock In \emph{Proceedings of the 2023 4th International Conference on Management Science and Engineering Management (ICMSEM 2023)}, Advances in Economics, Business and Management Research, pages 489--504. Atlantis Press, 2023.
\newblock \doi{10.2991/978-94-6463-256-9_50}.

\bibitem[Tu and Chen(2025)]{tu2025}
Xiaoqiang Tu and Hailian Chen.
\newblock Evolutionary game analysis of strategic organizational knowledge synergy in collaborative innovation.
\newblock \emph{Scientific Reports}, 16:\penalty0 345, 2025.
\newblock \doi{10.1038/s41598-025-29700-0}.

\bibitem[Nowak et~al.(2004)Nowak, Sasaki, Taylor, and Fudenberg]{nowak2004}
Martin~A. Nowak, Akira Sasaki, Christine Taylor, and Drew Fudenberg.
\newblock Emergence of cooperation and evolutionary stability in finite populations.
\newblock \emph{Nature}, 428\penalty0 (6983):\penalty0 646--650, 2004.
\newblock \doi{10.1038/nature02414}.

\bibitem[Traulsen et~al.(2006)Traulsen, Nowak, and Pacheco]{traulsen2006}
Arne Traulsen, Martin~A. Nowak, and Jorge~M. Pacheco.
\newblock Stochastic dynamics of invasion and fixation.
\newblock \emph{Physical Review E}, 74\penalty0 (1):\penalty0 011909, 2006.
\newblock \doi{10.1103/PhysRevE.74.011909}.

\bibitem[Pacheco et~al.(2026)Pacheco, Garrido, and Fern{\'a}ndez~Domingos]{pacheco2026revenue}
Jorge~M. Pacheco, Carlos~M. Garrido, and Elias Fern{\'a}ndez~Domingos.
\newblock Revenue-feedback and the institutional governance of global risky commons.
\newblock \emph{Journal of the Royal Society Interface}, 23\penalty0 (241):\penalty0 20260508, 2026.
\newblock \doi{10.1098/rsif.2026.0508}.

\bibitem[Ellison(1993)]{ellison1993}
Glenn Ellison.
\newblock Learning, local interaction, and coordination.
\newblock \emph{Econometrica}, 61\penalty0 (5):\penalty0 1047--1071, 1993.
\newblock \doi{10.2307/2951493}.

\bibitem[Chen et~al.(2015)Chen, Sasaki, Br{\"a}nnstr{\"o}m, and Dieckmann]{chen2015first}
Xiaojie Chen, Tatsuya Sasaki, {\AA}ke Br{\"a}nnstr{\"o}m, and Ulf Dieckmann.
\newblock First carrot, then stick: how the adaptive hybridization of incentives promotes cooperation.
\newblock \emph{Journal of the Royal Society Interface}, 12\penalty0 (102):\penalty0 20140935, 2015.
\newblock \doi{10.1098/rsif.2014.0935}.

\bibitem[G{\'o}is et~al.(2019)G{\'o}is, Santos, Pacheco, and Santos]{gois2019reward}
Ant{\'o}nio~R. G{\'o}is, Fernando~P. Santos, Jorge~M. Pacheco, and Francisco~C. Santos.
\newblock Reward and punishment in climate change dilemmas.
\newblock \emph{Scientific Reports}, 9\penalty0 (1):\penalty0 16193, 2019.
\newblock \doi{10.1038/s41598-019-52524-8}.

\bibitem[Sigmund et~al.(2010)Sigmund, De~Silva, Traulsen, and Hauert]{sigmund2010}
Karl Sigmund, Hannelore De~Silva, Arne Traulsen, and Christoph Hauert.
\newblock Social learning promotes institutions for governing the commons.
\newblock \emph{Nature}, 466\penalty0 (7308):\penalty0 861--863, 2010.
\newblock \doi{10.1038/nature09203}.

\bibitem[Han(2022)]{han2022}
The~Anh Han.
\newblock Institutional incentives for the evolution of committed cooperation: ensuring participation is as important as enhancing compliance.
\newblock \emph{Journal of the Royal Society Interface}, 19\penalty0 (188):\penalty0 20220036, 2022.
\newblock \doi{10.1098/rsif.2022.0036}.

\bibitem[D'Este and Patel(2007)]{deste2007university}
Pablo D'Este and Parimal Patel.
\newblock University--industry linkages in the {UK}: what are the factors underlying the variety of interactions with industry?
\newblock \emph{Research Policy}, 36\penalty0 (9):\penalty0 1295--1313, 2007.
\newblock \doi{10.1016/j.respol.2007.05.002}.

\bibitem[Laursen and Salter(2004)]{laursen2004searching}
Keld Laursen and Ammon Salter.
\newblock Searching high and low: what types of firms use universities as a source of innovation?
\newblock \emph{Research Policy}, 33\penalty0 (8):\penalty0 1201--1215, 2004.
\newblock \doi{10.1016/j.respol.2004.07.004}.

\bibitem[Taylor(1979)]{taylor1979evolutionarily}
Peter~D Taylor.
\newblock Evolutionarily {S}table {S}trategies with {T}wo {T}ypes of {P}layer.
\newblock \emph{Journal of applied probability}, 16\penalty0 (1):\penalty0 76--83, 1979.

\bibitem[Hofbauer and Sigmund(1998)]{hofbauer1998evolutionary}
Josef Hofbauer and Karl Sigmund.
\newblock \emph{Evolutionary Games and Population Dynamics}.
\newblock Cambridge University Press, Cambridge, 1998.
\newblock \doi{10.1017/CBO9781139173179}.

\bibitem[Cressman and Tao(2014)]{cressman2014}
Ross Cressman and Yi~Tao.
\newblock The replicator equation and other game dynamics.
\newblock \emph{Proceedings of the National Academy of Sciences}, 111\penalty0 (supplement 3):\penalty0 10810--10817, 2014.
\newblock \doi{10.1073/pnas.1400823111}.

\bibitem[Bashir et~al.(2026)Bashir, Shamszaman, Song, and Han]{bashir2026co}
Adeela Bashir, Zia~Ush Shamszaman, Zhao Song, and The~Anh Han.
\newblock Co-evolutionary dynamics of attack and defence in cybersecurity.
\newblock \emph{Knowledge-Based Systems}, page 115750, 2026.

\bibitem[Traulsen et~al.(2005)Traulsen, Claussen, and Hauert]{traulsen2005coevolutionary}
Arne Traulsen, Jens~Christian Claussen, and Christoph Hauert.
\newblock Coevolutionary dynamics: from finite to infinite populations.
\newblock \emph{Physical Review Letters}, 95\penalty0 (23):\penalty0 238701, 2005.
\newblock \doi{10.1103/PhysRevLett.95.238701}.

\bibitem[Selten(1980)]{selten1980}
Reinhard Selten.
\newblock A note on evolutionarily stable strategies in asymmetric animal conflicts.
\newblock \emph{Journal of Theoretical Biology}, 84\penalty0 (1):\penalty0 93--101, 1980.
\newblock \doi{10.1016/S0022-5193(80)81038-1}.

\bibitem[Hofbauer and Sigmund(2003)]{hofbauer2003evolutionary}
Josef Hofbauer and Karl Sigmund.
\newblock Evolutionary game dynamics.
\newblock \emph{Bulletin of the American Mathematical Society}, 40\penalty0 (4):\penalty0 479--519, 2003.
\newblock \doi{10.1090/S0273-0979-03-00988-1}.

\bibitem[Han et~al.(2024)Han, Duong, and Perc]{han2024evolutionary}
The~Anh Han, Manh~Hong Duong, and Matja{\v{z}} Perc.
\newblock Evolutionary mechanisms that promote cooperation may not promote social welfare.
\newblock \emph{Journal of the Royal Society Interface}, 21:\penalty0 20240547, 2024.
\newblock \doi{10.1098/rsif.2024.0547}.

\bibitem[Sun et~al.(2021)Sun, Liu, Chen, Szolnoki, and Vasconcelos]{sun2021}
Weiwei Sun, Linjie Liu, Xiaojie Chen, Attila Szolnoki, and Vitor~V. Vasconcelos.
\newblock Combination of institutional incentives for cooperative governance of risky commons.
\newblock \emph{iScience}, 24\penalty0 (8):\penalty0 102844, 2021.
\newblock \doi{10.1016/j.isci.2021.102844}.

\bibitem[Duong et~al.(2023)Duong, Durbac, and Han]{duong2023}
Manh~Hong Duong, Calina~M. Durbac, and The~Anh Han.
\newblock Cost optimisation of hybrid institutional incentives for promoting cooperation in finite populations.
\newblock \emph{Journal of Mathematical Biology}, 87\penalty0 (5):\penalty0 77, 2023.
\newblock \doi{10.1007/s00285-023-02011-6}.
\newblock Preprint: arXiv:2212.08823.

\bibitem[Vasconcelos et~al.(2013)Vasconcelos, Santos, and Pacheco]{vasconcelos2013}
Vitor~V. Vasconcelos, Francisco~C. Santos, and Jorge~M. Pacheco.
\newblock A bottom-up institutional approach to cooperative governance of risky commons.
\newblock \emph{Nature Climate Change}, 3:\penalty0 797--801, 2013.
\newblock \doi{10.1038/nclimate1927}.

\bibitem[Fang et~al.(2020)Fang, Shi, Wang, Li, Xu, and Guo]{fang2020incentive}
Liang Fang, Guozhen Shi, Lianhai Wang, Yongjun Li, Shujiang Xu, and Yunchuan Guo.
\newblock Incentive mechanism for cooperative authentication: An evolutionary game approach.
\newblock \emph{Information Sciences}, 527:\penalty0 369--381, 2020.

\bibitem[Bauer et~al.(2019)Bauer, Broom, and Alonso]{bauer2019stabilization}
Johann Bauer, Mark Broom, and Eduardo Alonso.
\newblock The {S}tabilization of {E}quilibria in {E}volutionary {G}ame {D}ynamics {T}hrough {M}utation: {M}utation {L}imits in {E}volutionary {G}ames.
\newblock \emph{Proceedings of the Royal Society A}, 475\penalty0 (2231):\penalty0 20190355, 2019.

\bibitem[Alalawi et~al.(2026)Alalawi, Bova, Cimpeanu, Di~Stefano, Duong, Fern{\'a}ndez~Domingos, Han, Krellner, Ogbo, Powers, and Zimmaro]{alalawi2026trust}
Zainab Alalawi, Paolo Bova, Theodor Cimpeanu, Alessandro Di~Stefano, Manh~Hong Duong, Elias Fern{\'a}ndez~Domingos, The~Anh Han, Marcus Krellner, Ndidi~Bianca Ogbo, Simon~T. Powers, and Filippo Zimmaro.
\newblock Trust {AI} regulation? {D}iscerning users are vital to build trust and effective {AI} regulation.
\newblock \emph{Applied Mathematics and Computation}, 508:\penalty0 129627, 2026.
\newblock \doi{10.1016/j.amc.2025.129627}.

\bibitem[Grassmann et~al.(1985)Grassmann, Taksar, and Heyman]{grassmann1985}
Winfried~K. Grassmann, Michael~I. Taksar, and Daniel~P. Heyman.
\newblock Regenerative analysis and steady state distributions for {M}arkov chains.
\newblock \emph{Operations Research}, 33\penalty0 (5):\penalty0 1107--1116, 1985.
\newblock \doi{10.1287/opre.33.5.1107}.

\bibitem[Cooper and John(1988)]{cooper1988coordinating}
Russell Cooper and Andrew John.
\newblock Coordinating coordination failures in {K}eynesian models.
\newblock \emph{The Quarterly Journal of Economics}, 103\penalty0 (3):\penalty0 441--463, 1988.
\newblock \doi{10.2307/1885539}.

\bibitem[Flores and Han(2024)]{flores2024evolution}
Lucas~S Flores and The~Anh Han.
\newblock Evolution of commitment in the spatial public goods game through institutional incentives.
\newblock \emph{Applied Mathematics and Computation}, 473:\penalty0 128646, 2024.

\bibitem[Carlsson and van Damme(1993)]{carlsson1993global}
Hans Carlsson and Eric van Damme.
\newblock Global games and equilibrium selection.
\newblock \emph{Econometrica}, 61\penalty0 (5):\penalty0 989--1018, 1993.
\newblock \doi{10.2307/2951491}.

\bibitem[Hirshleifer(1983)]{hirshleifer1983}
Jack Hirshleifer.
\newblock From weakest-link to best-shot: The voluntary provision of public goods.
\newblock \emph{Public Choice}, 41\penalty0 (3):\penalty0 371--386, 1983.
\newblock \doi{10.1007/BF00141070}.

\bibitem[{Politburo of the Communist Party of Vietnam}(2024)]{nq57}
{Politburo of the Communist Party of Vietnam}.
\newblock Resolution on breakthroughs in the development of science, technology, innovation and national digital transformation.
\newblock Resolution No. 57-NQ/TW of 22 December 2024, 2024.
\newblock URL \url{https://tulieuvankien.dangcongsan.vn/he-thong-van-ban/van-ban-cua-dang/nghi-quyet-so-57-nqtw-ngay-22122024-cua-bo-chinh-tri-ve-dot-pha-phat-trien-khoa-hoc-cong-nghe-doi-moi-sang-tao-va-chuyen-11162}.
\newblock Accessed: 2026-12-16.

\bibitem[{National Assembly of Vietnam}(2025)]{law93}
{National Assembly of Vietnam}.
\newblock Law on science, technology and innovation.
\newblock Law No. 93/2025/QH15, adopted 27 June 2025, in force 1 October 2025. Official Gazette of Vietnam, 2025.
\newblock URL \url{https://congbao.chinhphu.vn/tai-ve-van-ban-so-93-2025-qh15-45589-57763}.
\newblock Accessed: 2026-12-16.

\bibitem[Ballard and Fullerton(1992)]{ballard1992distortionary}
Charles~L. Ballard and Don Fullerton.
\newblock Distortionary taxes and the provision of public goods.
\newblock \emph{Journal of Economic Perspectives}, 6\penalty0 (3):\penalty0 117--131, 1992.
\newblock \doi{10.1257/jep.6.3.117}.

\bibitem[Chiba-Okabe and Plotkin(2024)]{chiba2024can}
Hiroaki Chiba-Okabe and Joshua~B. Plotkin.
\newblock Can institutions foster cooperation by wealth redistribution?
\newblock \emph{Journal of the Royal Society Interface}, 21\penalty0 (212):\penalty0 20230698, 2024.
\newblock \doi{10.1098/rsif.2023.0698}.

\bibitem[Powers et~al.(2023)Powers, Perret, and Currie]{powers2023playing}
Simon~T. Powers, Cedric Perret, and Thomas~E. Currie.
\newblock Playing the political game: the coevolution of institutions with group size and political inequality.
\newblock \emph{Philosophical Transactions of the Royal Society B: Biological Sciences}, 378\penalty0 (1883):\penalty0 20220303, 2023.
\newblock \doi{10.1098/rstb.2022.0303}.

\bibitem[Balabanova et~al.(2026)Balabanova, Bashir, Bova, Buscemi, Cimpeanu, da~Fonseca, Di~Stefano, Duong, Fern{\'a}ndez~Domingos, Fernandes, Han, Krellner, Ogbo, Powers, Proverbio, Santos, Shamszaman, and Song]{balabanova2025media}
Nataliya Balabanova, Adeela Bashir, Paolo Bova, Alessio Buscemi, Theodor Cimpeanu, Henrique~Correia da~Fonseca, Alessandro Di~Stefano, Manh~Hong Duong, Elias Fern{\'a}ndez~Domingos, Ant{\'o}nio~M. Fernandes, The~Anh Han, Marcus Krellner, Ndidi~Bianca Ogbo, Simon~T. Powers, Daniele Proverbio, Fernando~P. Santos, Zia~Ush Shamszaman, and Zhao Song.
\newblock Media and responsible {AI} governance: a game-theoretic and {LLM} analysis.
\newblock \emph{Philosophical Transactions of the Royal Society A}, 2026.
\newblock Accepted/In press.

\bibitem[Borkar et~al.(1999)Borkar, Jain, and Rangarajan]{borkar1999}
Vivek~S. Borkar, Sanjay Jain, and Govindan Rangarajan.
\newblock Evolutionary games with two timescales.
\newblock \emph{Physica D: Nonlinear Phenomena}, 125\penalty0 (1-2):\penalty0 155--166, 1999.
\newblock \doi{10.1016/S0167-2789(98)00239-5}.

\bibitem[Hua and Liu(2026)]{hua2026governing}
Shijia Hua and Linjie Liu.
\newblock Governing the commons via adaptive incentive control with real-time feedback.
\newblock \emph{Science China Information Sciences}, 69\penalty0 (10):\penalty0 209202, 2026.
\newblock \doi{10.1007/s11432-025-4939-8}.

\bibitem[Liu et~al.(2026)Liu, Li, and Hua]{liu2026tripartite}
Linjie Liu, Yike Li, and Shijia Hua.
\newblock Tripartite system dynamics of cooperation ecological resources and adaptive regulation.
\newblock \emph{arXiv preprint arXiv:2609.37333}, 2026.
\newblock \doi{10.48550/arXiv.2609.37333}.

\bibitem[Perc et~al.(2013)Perc, G{\'o}mez-Garde{\~n}es, Szolnoki, Flor{\'\i}a, and Moreno]{perc2013evolutionary}
Matja{\v{z}} Perc, Jes{\'u}s G{\'o}mez-Garde{\~n}es, Attila Szolnoki, Luis~M. Flor{\'\i}a, and Yamir Moreno.
\newblock Evolutionary dynamics of group interactions on structured populations: a review.
\newblock \emph{Journal of the Royal Society Interface}, 10\penalty0 (80):\penalty0 20120997, 2013.
\newblock \doi{10.1098/rsif.2012.0997}.

\bibitem[Cimpeanu et~al.(2023)Cimpeanu, Santos, and Han]{cimpeanu2023does}
Theodor Cimpeanu, Francisco~C. Santos, and The~Anh Han.
\newblock Does spending more always ensure higher cooperation? {A}n analysis of institutional incentives on heterogeneous networks.
\newblock \emph{Dynamic Games and Applications}, 13\penalty0 (4):\penalty0 1236--1255, 2023.
\newblock \doi{10.1007/s13235-023-00502-1}.

\bibitem[Szolnoki and Perc(2010)]{szolnoki2010reward}
Attila Szolnoki and Matja{\v{z}} Perc.
\newblock Reward and cooperation in the spatial public goods game.
\newblock \emph{EPL (Europhysics Letters)}, 92\penalty0 (3):\penalty0 38003, 2010.
\newblock \doi{10.1209/0295-5075/92/38003}.

\bibitem[Liu and Chen(2022)]{liu2022conditional}
Linjie Liu and Xiaojie Chen.
\newblock Conditional investment strategy in evolutionary trust games with repeated group interactions.
\newblock \emph{Information Sciences}, 609:\penalty0 1694--1705, 2022.

\bibitem[Perc et~al.(2017)Perc, Jordan, Rand, Wang, Boccaletti, and Szolnoki]{perc2017statistical}
Matja{\v{z}} Perc, Jillian~J Jordan, David~G Rand, Zhen Wang, Stefano Boccaletti, and Attila Szolnoki.
\newblock Statistical physics of human cooperation.
\newblock \emph{Physics Reports}, 687:\penalty0 1--51, 2017.

\bibitem[Han et~al.(2025)Han, Song, Cimpeanu, Duong, Krellner, Capraro, and Perc]{han2025cooperation}
The~Anh Han, Zhao Song, Theodor Cimpeanu, Manh~Hong Duong, Marcus Krellner, Valerio Capraro, and Matjaz Perc.
\newblock Cooperation versus social welfare.
\newblock \emph{Physics of life reviews}, 2025.

\bibitem[Cimpeanu et~al.(2022)Cimpeanu, Santos, Pereira, Lenaerts, and Han]{cimpeanu2022}
Theodor Cimpeanu, Francisco~C. Santos, Luis~Moniz Pereira, Tom Lenaerts, and The~Anh Han.
\newblock Artificial intelligence development races in heterogeneous settings.
\newblock \emph{Scientific Reports}, 12:\penalty0 1723, 2022.
\newblock \doi{10.1038/s41598-022-05729-3}.

\bibitem[Cimpeanu et~al.(2021)Cimpeanu, Perret, and Han]{cimpeanu2021cost}
Theodor Cimpeanu, Cedric Perret, and The~Anh Han.
\newblock Cost-efficient interventions for promoting fairness in the ultimatum game.
\newblock \emph{Knowledge-Based Systems}, 233:\penalty0 107545, 2021.

\bibitem[Hua et~al.(2023)Hua, Hui, and Liu]{hua2023evolution}
Shijia Hua, Zitong Hui, and Linjie Liu.
\newblock Evolution of conditional cooperation in collective-risk social dilemma with repeated group interactions.
\newblock \emph{Proceedings of the Royal Society B: Biological Sciences}, 290\penalty0 (2006):\penalty0 20230949, 2023.
\newblock \doi{10.1098/rspb.2023.0949}.

\end{thebibliography}
\end{document}